\documentclass[11pt]{article}

\usepackage{amsmath,amssymb,amsthm}
\usepackage[margin=1in]{geometry}
\usepackage[hidelinks,bookmarksnumbered]{hyperref}
\usepackage{enumitem}

\newcommand{\email}[1]{\href{mailto:#1}{#1}}
\newcommand{\R}{\mathbb R}
\newcommand{\T}{\mathbb T}
\newcommand{\Z}{\mathbb Z}
\newcommand{\N}{\mathbb N}
\newcommand{\E}{\mathbb E}
\newcommand{\PP}{\mathbb P}
\newcommand{\cB}{\mathcal B}
\newcommand{\cC}{\mathcal C}
\newcommand{\cF}{\mathcal F}
\newcommand{\cA}{\mathcal A}
\newcommand{\cR}{\mathcal R}
\newcommand{\cP}{\mathcal P}
\newcommand{\uZ}{\underline{Z}}
\newcommand{\dd}{\,\mathrm{d}}

\hypersetup{pdftitle={Random Attractor and Pathwise Structure of the Phi4\_2 Measure for the 2D Conservative Stochastic Cahn-Hilliard Equation}}
\numberwithin{equation}{section}

\newtheorem{theorem}{Theorem}[section]
\newtheorem{proposition}[theorem]{Proposition}
\newtheorem{lemma}[theorem]{Lemma}

\theoremstyle{definition}
\newtheorem{definition}[theorem]{Definition}
\theoremstyle{remark}
\newtheorem{remark}{Remark}[section]

\title{Random Attractor and Pathwise Structure of the \(\Phi^4_2\) Measure\\
for the 2D Conservative Stochastic Cahn--Hilliard Equation}
\author{ Hang Zeng\thanks{Academy of Mathematics and Systems Science, Chinese Academy of Sciences and Beijing Institute of Mathematical Sciences and Applications, Beijing, 101408, China. Email: \email{zenghang@bimsa.cn} }  \and Shuyuan Fan\thanks{School of Science, Great Bay University, Guangdong, 523000, China. Email: \email{233621002@stu.gbu.edu.cn}} \and Qi Zhang\thanks{Beijing Institute of Mathematical Sciences and Applications, Beijing, 101408, China. Email: \email{qzhang@bimsa.cn} (Corresponding author)} }
\date{December 2, 2026}

\begin{document}
\maketitle

\begin{abstract}

We construct a continuous random dynamical system on the mean-zero space \(H^{-1}_0(\T^2)\) for the renormalized conservative stochastic Cahn--Hilliard equation on \(\T^2\) and characterize its pathwise long-time behavior.
Using \(H^{-1}\) energy estimates and a coming-down-from-infinity bound, we construct a compact random pullback attractor in \(H^{-1}_0(\T^2)\) that uniformly attracts the entire phase space. Through fractional \(H^{-s}\) energy estimates and biharmonic semigroup smoothing, we prove that after subtracting the stationary stochastic convolution, the attractor is compact and uniformly attracting in \(\cC^\gamma_0(\T^2)\) for every \(\gamma\in(0,2)\), and hence in \(\cC^{-\beta}_0(\T^2)\) for every \(\beta>0\) without translation. 
Finally, we disintegrate the canonical \(\Phi^4_2\) Gibbs measure into sample measures supported on the attractor and construct a stationary coupling with the Gaussian free field whose difference lies almost surely in \(\bigcap_{\gamma\in(0,2)}\cC^\gamma_0(\T^2)\).

\end{abstract}

\section{Introduction}\label{sec:intro}

\subsection{Background and motivation}

We study the long-time pathwise dynamics of the conservative stochastic Cahn--Hilliard equation on the two-dimensional torus \(\T^2=(\R/2\pi\Z)^2\):
\begin{equation}\label{eq:intro-spde}
  \partial_t\phi
  = -\frac{1}{2}\Delta^2\phi
    +\frac{1}{2}\Delta\bigl({:}\phi^3{:}-a{:}\phi^2{:}-b\phi+\lambda\bigr)
    +\operatorname{div}\xi,
  \qquad (t,x)\in\R\times\T^2.
\end{equation}
Here \(a,b\in\R\) are given constants, \(\lambda\in H^1(\T^2)\) is a deterministic, time-independent external chemical potential, and \(\xi=(\xi_1,\xi_2)\) denotes a two-component space-time white noise on \(\R\times\T^2\). In the absence of noise and renormalization, \eqref{eq:intro-spde} reduces to the deterministic Cahn--Hilliard equation introduced by Cahn and Hilliard \cite{CH58} as a continuum model of spinodal decomposition and phase separation in binary alloys; mathematically, it is the \(H^{-1}\)-gradient flow of a Ginzburg--Landau free energy functional, in contrast to the non-conservative Allen--Cahn equation \cite{AC79}, which is an \(L^2\)-gradient flow. To incorporate thermal fluctuations while preserving the total mass of the order parameter, Cook \cite{Coo70} introduced conservative divergence-form Gaussian noise, leading to the stochastic Cahn--Hilliard equation, known as dynamic Model~B in the classification of critical phenomena by Hohenberg and Halperin \cite{HH77}. Since both the Laplacian \(\Delta\) and the divergence operator map into distributions with vanishing spatial average, the spatial mean is formally conserved by \eqref{eq:intro-spde}. Throughout this work we restrict attention to the mean-zero phase space \(H^{-1}_0(\T^2):=\{f\in H^{-1}(\T^2) : \langle f,1\rangle = 0\}\).

When the driving noise is sufficiently smooth in space, or in spatial dimension one with space-time white noise (or its spatial derivative), the solution of the stochastic Cahn--Hilliard equation is function-valued and its well-posedness and ergodic theory are classical; see, e.g., Funaki \cite{Fun89}, Da Prato and Debussche \cite{DPD96}, and Cardon-Weber \cite{CW01}. However, if the stochastic Cahn--Hilliard equation is driven by the divergence of space-time white noise, then equation \eqref{eq:intro-spde} enters the realm of singular stochastic partial differential equations (SPDEs) \cite{DD}: at every fixed time the solution is distribution-valued rather than function-valued, taking values only in negative H\"older--Besov spaces \(\cC^{-\kappa}_0(\T^2)\) for every \(\kappa>0\). As a result, the cubic and quadratic powers in \eqref{eq:intro-spde} are ill-defined without Wick renormalization, indicated by \({:}\phi^3{:}\) and \({:}\phi^2{:}\).

Modern well-posedness theories for singular SPDEs began with the Da Prato--Debussche decomposition \cite{DD} for the two-dimensional stochastic quantization (\(\Phi^4_2\)) model \cite{PW81} and culminated in Hairer's theory of regularity structures \cite{Hai14} and the paracontrolled calculus of Gubinelli, Imkeller, and Perkowski \cite{GIP15}; see also Mourrat and Weber \cite{MW}. For the two-dimensional conservative Model~B equation \eqref{eq:intro-spde}, R\"ockner, Yang, and Zhu \cite{RYZ} constructed the Wick powers of the stochastic convolution and proved global existence and pathwise uniqueness of solutions in the \(H^{-1}_0\) energy class via compactness and monotonicity arguments for the shifted equation. Moreover, \eqref{eq:intro-spde} is formally the Langevin dynamics associated with the canonical (mean-zero) \(\Phi^4_2\) Gibbs measure
\begin{equation}\label{eq:intro-gibbs}
  \nu(\dd\phi) := \frac{1}{\mathcal{Z}} \exp\left(-\int_{\T^2}\Bigl(\frac{1}{4}{:}\phi^4{:} - \frac{a}{3}{:}\phi^3{:} - \frac{b}{2}{:}\phi^2{:} + \lambda\phi\Bigr)\dd x\right)\mu(\dd\phi),
\end{equation}
where \(\mu=\mathcal{N}(0,(-\Delta)^{-1})\) denotes the mean-zero Gaussian free field (GFF) on \(\T^2\) (supported on \(H^{-1}_0(\T^2)\)) and \(\mathcal{Z}\) is the normalization constant. In the symmetric case \(a=b=0\) and \(\lambda=0\), R\"ockner, Yang, and Zhu \cite{RYZ} also established the ergodicity and reversibility of \(\nu\) for \eqref{eq:intro-spde} by connecting the SPDE to the associated Dirichlet form; in the present work we treat general \((a,b,\lambda)\).

While ergodic theory describes the asymptotic behavior of the law of solutions, a complementary pathwise description of long-time dynamics is provided by the theory of random dynamical systems (RDS) and random pullback attractors, pioneered by Crauel and Flandoli \cite{CF94}, Crauel, Debussche, and Flandoli \cite{CDF97}, and Arnold \cite{Arn98}. A random pullback attractor \(\cA(\omega)\) is a compact, strictly invariant random subset of the phase space that attracts trajectories initialized in the distant past \(-t\) as \(t\to\infty\) for a fixed realization \(\omega\) of the noise. Establishing random attractors and uniform pathwise bounds for singular SPDEs poses substantial analytical difficulties beyond well-posedness: one must construct a continuous cocycle simultaneously for all initial states on a single shift-invariant full-measure set, obtain dissipative bounds that are uniform in the pullback time, and prove asymptotic compactness despite the roughness of the noise. For the non-conservative \(\Phi^4_2\) and \(\Phi^4_3\) equations, initial-data-independent ``coming down from infinity'' bounds were established by Mourrat and Weber \cite{MW17} and Tsatsoulis and Weber \cite{TW18}, and applied by Gess and Tsatsoulis \cite{GT20} to construct random attractors and prove synchronization by noise using comparison and order-preserving properties of second-order parabolic equations. For the fourth-order conservative equation \eqref{eq:intro-spde}, however, neither a maximum principle nor an order-preserving structure is available, so one must rely entirely on conservative energy dissipation and biharmonic semigroup smoothing to establish both the existence and the spatial regularity of a global random pullback attractor \(\cA(\omega)\).

Beyond the qualitative measure equivalence between the canonical \(\Phi^4_2\) Gibbs measure \(\nu\) and the mean-zero Gaussian free field \(\mu\), the random pullback attractor yields a sharper pathwise characterization of \(\nu\): conditioning on the past noise disintegrates \(\nu\) into sample measures concentrated on \(\cA(\omega)\) and produces a stationary coupling with \(\mu\) whose nonlinear remainder belongs to \(\cC^{2-}_0(\T^2):=\bigcap_{\gamma\in(0,2)}\cC^\gamma_0(\T^2)\).

\subsection{Stationary Wick renormalization and the RDS framework}

To formulate \eqref{eq:intro-spde} as an autonomous random dynamical system, the choice of Wick renormalization covariance plays a decisive role. The mean-zero Gaussian free field \(\mu=\mathcal{N}(0,(-\Delta)^{-1})\) is invariant for the linearized conservative dynamics \(\partial_t Z=-\frac{1}{2}\Delta^2 Z+\operatorname{div}\xi\). Given a smooth radial spatial mollifier \(\rho_\varepsilon\) on \(\T^2\), let
\begin{equation}\label{eq:intro-c-eps}
  c_\varepsilon := \E\bigl[(\rho_\varepsilon * g)(y)^2\bigr],
  \qquad g\sim\mu =\mathcal{N}(0,(-\Delta)^{-1}),
\end{equation}
which is finite and independent of \(y\in\T^2\) by spatial translation invariance (and manifestly independent of time). At regularization scale \(\varepsilon>0\), the Wick powers of a regularized field \(\phi_\varepsilon\) correspond to the Hermite polynomials
\[
  H_2(\phi_\varepsilon; c_\varepsilon) = \phi_\varepsilon^2 - c_\varepsilon,
  \qquad
  H_3(\phi_\varepsilon; c_\varepsilon) = \phi_\varepsilon^3 - 3c_\varepsilon\phi_\varepsilon.
\]
Using this fixed, time-independent counterterm \(c_\varepsilon\) (rather than the time-dependent variance of a stochastic convolution started from zero, as in \cite{RYZ}) ensures that the regularized dynamics are autonomous and commute with time shifts---a prerequisite for the cocycle property---while simultaneously matching the reference covariance of \(\mu\) underlying the canonical \(\Phi^4_2\) Gibbs measure \eqref{eq:intro-gibbs}.

More precisely, let \(W=(W_t)_{t\in\R}\) be a two-sided cylindrical Wiener process on the space \(L^2_0(\T^2;\R^2)\) of mean-zero vector fields, realized on a canonical probability space \((\Omega,\cF,\PP)\) endowed with the Wiener shift group \((\theta_t)_{t\in\R}\) given by \(W_s(\theta_t\omega)=W_{t+s}(\omega)-W_t(\omega)\). Denoting by \(T_t:=e^{-\frac{1}{2}t\Delta^2}\) (\(t\ge 0\)) the biharmonic semigroup, the stationary Ornstein--Uhlenbeck process (stochastic convolution) is formally given by
\begin{equation}\label{eq:intro-Z}
  Z(t) := \int_{-\infty}^t T_{t-u}\operatorname{div}\dd W_u,
  \qquad t\in\R.
\end{equation}
At each time \(t\in\R\), the Gaussian field \(Z(t)\) has law \(\mu=\mathcal{N}(0,(-\Delta)^{-1})\), so the variance of \(\rho_\varepsilon * Z(t)\) matches \(c_\varepsilon\) in \eqref{eq:intro-c-eps}. Following the Da Prato--Debussche decomposition \cite{DD,MW,RYZ}, we write \(\phi = Y + Z\). By the binomial identity for Hermite polynomials with common variance \(c_\varepsilon\), passing to the limit \(\varepsilon\downarrow 0\) yields the shifted PDE for \(Y\) driven by the stationary Wick triple \(\uZ=(Z,{:}Z^2{:},{:}Z^3{:})\) (see \eqref{eq:shifted-pde} in Section~\ref{sec:rds}), which can be analyzed pathwise for each fixed realization \(\omega\) of the noise. Moreover, \(Z\) and its Wick powers transform covariantly under the Wiener shift \((\theta_h)_{h\in\R}\), in the sense that \({:}Z^k{:}(t,\theta_h\omega)={:}Z^k{:}(t+h,\omega)\) for \(k=1,2,3\). Consequently, we may subtract the same singular field \(Z(s,\omega)\) from every trajectory at time \(s\) regardless of its starting time; in particular, at time \(0\), all pullback trajectories \(\varphi(t,\theta_{-t}\omega)\phi_0\) share the common rough part \(Z(0,\omega)\). This shift-covariant formulation sets the stage for the main results stated in the next subsection (the abstract RDS definitions and the Crauel--Flandoli existence criterion \cite[Theorem~3.11]{CF94} are recalled in Subsection~\ref{subsec:rds-criterion}).

\subsection{Main results}

Our first main result establishes that the conservative stochastic Cahn--Hilliard equation \eqref{eq:intro-spde} generates a continuous random dynamical system on \(H^{-1}_0(\T^2)\) possessing a random pullback attractor that attracts the \emph{entire} phase space \(H^{-1}_0(\T^2)\) uniformly.

\begin{theorem}[Random pullback attractor]\label{thm:random-attractor}
Let \(a,b\in\R\) and let \(\lambda\in H^1(\T^2)\) be deterministic and independent of time. Renormalized with respect to the stationary covariance \eqref{eq:intro-c-eps}, equation \eqref{eq:intro-spde} defines a continuous random dynamical system \(\varphi\) on \(H^{-1}_0(\T^2)\) over the canonical Wiener space \((\Omega,\cF,\PP,(\theta_t)_{t\in\R})\). Moreover, there exist a \(\theta\)-invariant set \(\Omega_*\in\cF\) with \(\PP(\Omega_*)=1\) and a random compact set \(\cA=(\cA(\omega))_{\omega\in\Omega}\) in \(H^{-1}_0(\T^2)\) such that the following properties hold for every \(\omega\in\Omega_*\):
\begin{enumerate}[label=\textup{(\roman*)}]
\item For all \(\phi_0\in H^{-1}_0(\T^2)\) and \(s,t\ge 0\),
  \[
    \varphi(0,\omega)\phi_0 = \phi_0, \qquad
    \varphi(t+s,\omega)\phi_0 = \varphi(t,\theta_s\omega)\bigl(\varphi(s,\omega)\phi_0\bigr).
  \]
\item The set \(\cA(\omega)\subset H^{-1}_0(\T^2)\) is strictly invariant,
  \[
    \varphi(t,\omega)\cA(\omega) = \cA(\theta_t\omega) \qquad \text{for all } t\ge 0,
  \]
  and pullback attracts the entire phase space \(H^{-1}_0(\T^2)\) uniformly:
  \begin{equation}\label{eq:global-pullback-attraction}
    \lim_{t\to\infty}\sup_{\phi_0\in H^{-1}_0}\inf_{v\in\cA(\omega)}
      \bigl\|\varphi(t,\theta_{-t}\omega)\phi_0 - v\bigr\|_{H^{-1}} = 0.
  \end{equation}
\end{enumerate}
\end{theorem}

\begin{remark}\label{rem:main-theorem-meaning}
Whereas abstract random attractor theory \cite{CF94,CDF97} requires pullback attraction only on bounded subsets of \(H^{-1}_0(\T^2)\), property \eqref{eq:global-pullback-attraction} holds uniformly over the entire unbounded phase space, reflecting the superlinear cubic dissipation (``coming down from infinity''; cf.\ \cite{MW17,TW18,RYZ}) and uniquely identifying \(\cA(\omega)\) as the maximal invariant random compact set in \(H^{-1}_0(\T^2)\). Notably, Theorem~\ref{thm:random-attractor} is proved in Section~\ref{sec:attractor} purely from the conservative \(H^{-1}_0\) energy dissipation, Fatou's lemma, and the compact embedding \(H^1_0(\T^2)\Subset H^{-1}_0(\T^2)\), without requiring higher-order Besov estimates.
\end{remark}

In the symmetric case (\(a=b=0\), \(\lambda=0\)), positive-time \(\cC^\beta\) regularity of the remainder was shown by R\"ockner, Yang, and Zhu \cite[Theorem~5.9]{RYZ} for quasi-every initial state in \(\cC^{-\alpha}_0(\T^2)\) (\(0<\alpha<1/3\), \(\beta<2-\alpha\)). Our second main result establishes uniform regularity in \(\cC^{2-}_0(\T^2)\) simultaneously for all pullback trajectories starting from arbitrary states in \(H^{-1}_0(\T^2)\), and upgrades both the compactness of the translated attractor and the pullback attraction to \(\cC^\gamma_0(\T^2)\) for every \(\gamma\in(0,2)\).

\begin{theorem}[Regularity of the translated attractor]\label{thm:translated-regularity}
Under the assumptions of Theorem~\ref{thm:random-attractor}, for every \(\gamma\in(0,2)\), there exists an \(\cF\)-measurable random variable \(R_\gamma:\Omega\to(0,\infty)\) such that, for every \(\omega\in\Omega_*\),
\begin{equation}\label{eq:new-shifted-bound}
  \sup_{t\ge 3}\sup_{\phi_0\in H^{-1}_0}
    \bigl\|\varphi(t,\theta_{-t}\omega)\phi_0 - Z(0,\omega)\bigr\|_{\cC^\gamma}
  \le R_\gamma(\omega).
\end{equation}
Consequently, the translated attractor \(\cA(\omega)-Z(0,\omega)\) is compact in \(\cC^\gamma_0(\T^2)\) for every \(\gamma\in(0,2)\), and \(\cA(\omega)\) itself is compact in \(\cC^{-\beta}_0(\T^2)\) for every \(\beta>0\). Moreover, since the common rough part \(Z(0,\omega)\) cancels in differences (so that \(\varphi(t,\theta_{-t}\omega)\phi_0 - v \in \cC^\gamma_0(\T^2)\)), the uniform pullback attraction \eqref{eq:global-pullback-attraction} strengthens to
\begin{equation}\label{eq:holder-pullback-attraction}
  \lim_{t\to\infty}\sup_{\phi_0\in H^{-1}_0}\inf_{v\in\cA(\omega)}
    \bigl\|\varphi(t,\theta_{-t}\omega)\phi_0 - v\bigr\|_{\cC^\gamma} = 0
\end{equation}
for every \(\gamma\in(0,2)\), and hence also \(\lim_{t\to\infty}\sup_{\phi_0\in H^{-1}_0}\inf_{v\in\cA(\omega)}\|\varphi(t,\theta_{-t}\omega)\phi_0 - v\|_{\cC^{-\beta}} = 0\) for every \(\beta>0\).
\end{theorem}

\begin{remark}\label{rem:translated-meaning}
Although \(Z(0,\omega)\in\bigcap_{\beta>0}\cC^{-\beta}_0(\T^2)\setminus L^2(\T^2)\) precludes positive regularity of \(\cA(\omega)\) itself, Theorem~\ref{thm:translated-regularity} shows that the roughness of every state on the attractor is captured to leading order by \(Z(0,\omega)\), while the nonlinear remainder \(\cA(\omega)-Z(0,\omega)\) is compact in \(\cC^\gamma_0(\T^2)\) for every \(\gamma\in(0,2)\).
\end{remark}

Our third main result applies Theorems~\ref{thm:random-attractor} and~\ref{thm:translated-regularity} to characterize the pathwise structure of the canonical \(\Phi^4_2\) Gibbs measure \(\nu\) in \eqref{eq:intro-gibbs}. Writing \(\cP_t f(\phi):=\E[f(\varphi(t,\cdot)\phi)]\) for the Feller semigroup of \eqref{eq:intro-spde} on \(H^{-1}_0(\T^2)\) and \(\cF_{\le 0}\) for the \(\PP\)-completed past Wiener \(\sigma\)-field, we summarize the main structural consequences proved in Section~\ref{sec:gibbs} (see Proposition~\ref{prop:gibbs-invariance} and Theorems~\ref{thm:sample-measures}--\ref{thm:gff-coupling}).

\begin{theorem}[Pathwise structure of the \(\Phi^4_2\) measure]\label{thm:gibbs-structure}
Under the assumptions of Theorem~\ref{thm:random-attractor}, the following assertions hold:
\begin{enumerate}[label=\textup{(\roman*)}]
\item The canonical \(\Phi^4_2\) Gibbs measure \(\nu\) in \eqref{eq:intro-gibbs} is a reversible invariant probability measure for the semigroup \((\cP_t)_{t\ge 0}\) on \(H^{-1}_0(\T^2)\).
\item The measure \(\nu\) admits a unique \(\cF_{\le 0}\)-measurable cocycle-invariant disintegration \(\nu=\int_\Omega\nu_\omega\,\PP(\dd\omega)\) into sample measures \(\nu_\omega\) satisfying \(\operatorname{supp}(\nu_\omega)\subseteq\cA(\omega)\) \(\PP\)-a.s.\ (indeed, every cocycle-invariant random probability measure is supported on \(\cA(\omega)\)).
\item Under the joint law \(\mathbf{Q}(\dd\omega,\dd\phi):=\PP(\dd\omega)\,\nu_\omega(\dd\phi)\) on \(\Omega\times H^{-1}_0(\T^2)\), the pair \((\Phi,\Psi_0)(\omega,\phi):=(\phi,Z(0,\omega))\) defines a stationary coupling between \(\Phi\sim\nu\) and \(\Psi_0\sim\mu\) such that \(\Phi-\Psi_0\in\cC^{2-}_0(\T^2)\) with \(\|\Phi(\omega,\phi)-\Psi_0(\omega,\phi)\|_{\cC^\gamma}\le R_\gamma(\omega)\) for every \(\gamma\in(0,2)\) and \(\mathbf{Q}\)-almost every \((\omega,\phi)\).
\end{enumerate}
\end{theorem}

The remainder of the paper is organized as follows. Section~\ref{sec:prelim} recalls the RDS and compact absorption criterion, periodic Besov spaces, paraproducts, and biharmonic semigroup estimates, and constructs the shift-covariant stationary Wick triple \(\uZ\) on a canonical two-sided Wiener space. Section~\ref{sec:rds} establishes pathwise global well-posedness of the shifted PDE in \(H^{-1}_0(\T^2)\), constructs the continuous cocycle \(\varphi\), and connects it to the formulation of \cite{RYZ}. Section~\ref{sec:attractor} derives the uniform coming-down-from-infinity bound in \(H^{-1}_0(\T^2)\), proves compact absorption via Fatou's lemma, and constructs the global random pullback attractor in Theorem~\ref{thm:random-attractor}. Section~\ref{sec:regularity} develops the fractional \(H^{-s}\) Stroock--Varopoulos estimate and a linear--nonlinear decomposition and regularity bootstrap to prove Theorem~\ref{thm:translated-regularity}. Finally, Section~\ref{sec:gibbs} establishes the sample-measure disintegration on \(\cA(\omega)\) and the stationary \(\cC^{2-}\) coupling with the Gaussian free field in Theorem~\ref{thm:gibbs-structure}, while the spectral Galerkin proof of invariance of \(\nu\) for general \((a,b,\lambda)\) is deferred to Appendix~\ref{app:gibbs-proof}.

\paragraph{Notation.}
On \(\T^2=(\R/2\pi\Z)^2\) with Lebesgue measure \(\dd x\) (\(|\T^2|=(2\pi)^2\)), we write \(\langle f,g\rangle:=\int_{\T^2}f g\dd x\) for the \(L^2\) inner product and its dual extensions, and \(\widehat{f}(k):=\langle f,e^{-\mathrm{i}k\cdot}\rangle\) (\(k\in\Z^2\)) for Fourier coefficients. Following \cite[Section~2]{RYZ}, for \(r\in\R\) we equip \(H^r(\T^2)\) with the norm \(\|f\|_{H^r}^2:=(2\pi)^{-2}|\widehat{f}(0)|^2+(2\pi)^{-2}\sum_{k\neq 0}|k|^{2r}|\widehat{f}(k)|^2\); as above, the subscript \(0\) on function spaces over \(\T^2\) (such as \(H^r_0\), \(L^2_0\), \(C^\infty_0\), and \(\cC^\alpha_0\)) denotes zero spatial mean, and we abbreviate \(\cC^{2-}:=\bigcap_{\gamma\in(0,2)}\cC^\gamma\) and \(\cC^{2-}_0:=\bigcap_{\gamma\in(0,2)}\cC^\gamma_0\). Writing \(\Lambda:=(-\Delta)^{1/2}\), every \(f\in H^r_0(\T^2)\) satisfies \(\|f\|_{H^r}^2=\|\Lambda^r f\|_{L^2}^2=\langle f,(-\Delta)^r f\rangle\) (so \(\|f\|_{H^{-1}}^2=\langle f,(-\Delta)^{-1}f\rangle\), \(\|f\|_{H^1}=\|\nabla f\|_{L^2}\), and \(\|f\|_{H^{r_1}}\le\|f\|_{H^{r_2}}\) for \(r_1\le r_2\)). We use \(C(I;E)\) and \(L^p(I;E)\) for standard path and Bochner spaces on \(I=[r,R]\), abbreviate \(L^p(\T^2),H^r(\T^2),\cB^\alpha_{p,q}(\T^2),\cC^\alpha(\T^2)\) when \(\T^2\) is clear from context, write \(a_1\vee a_2:=\max\{a_1,a_2\}\) and \(a_1\wedge a_2:=\min\{a_1,a_2\}\), and let \(C,c>0\) denote generic deterministic constants that may vary from line to line.

\section{Preliminaries}\label{sec:prelim}

In this section we recall the abstract compact absorption criterion for random pullback attractors, review the Besov space calculus and biharmonic semigroup bounds needed for the nonlinear PDE analysis, and construct the shift-covariant stationary Wick powers on the canonical two-sided Wiener space.

\subsection{Random dynamical systems and compact absorption criterion}\label{subsec:rds-criterion}

We recall the standard definitions of a continuous random dynamical system, random absorbing sets, and random pullback attractors on a separable Banach space \((E,\|\cdot\|_E)\); see \cite{CF94,CDF97,Arn98} for a comprehensive treatment. 

\begin{definition}\label{def:rds-attractor}
Let \((\Omega,\cF,\PP,(\theta_t)_{t\in\R})\) be a metric dynamical system, that is, a probability space \((\Omega,\cF,\PP)\) together with a group of measure-preserving transformations \(\theta_t:\Omega\to\Omega\) such that \((t,\omega)\mapsto\theta_t\omega\) is \((\mathcal{B}(\R)\otimes\cF,\cF)\)-measurable.
\begin{enumerate}[label=\textup{(\alph*)}]
\item A \emph{continuous random dynamical system} (or \emph{continuous cocycle}) on \(E\) over \((\theta_t)_{t\in\R}\) is a map \(\varphi:[0,\infty)\times\Omega\times E\to E\), measurable from \(\mathcal{B}([0,\infty))\otimes\cF\otimes\mathcal{B}(E)\) to \(\mathcal{B}(E)\), such that for every \(\omega\in\Omega\):
  \begin{enumerate}[label=\textup{(\roman*)}]
  \item \((t,x)\mapsto\varphi(t,\omega)x\) is continuous on \([0,\infty)\times E\);
  \item \(\varphi(0,\omega)=\mathrm{id}_E\), and \(\varphi(t+s,\omega)=\varphi(t,\theta_s\omega)\circ\varphi(s,\omega)\) for all \(s,t\ge 0\).
  \end{enumerate}
\item A family \(\cA=(\cA(\omega))_{\omega\in\Omega}\) of nonempty compact subsets of \(E\) is called a \emph{random compact set} if for every \(y\in E\), the distance function \(\omega\mapsto\inf_{v\in\cA(\omega)}\|y-v\|_E\) is \(\cF\)-measurable.
\item A family \(K=(K(\omega))_{\omega\in\Omega}\) of nonempty subsets of \(E\) is called a \emph{random pullback absorbing set} for \(\varphi\) if there exists a \(\theta\)-invariant set \(\Omega_*\in\cF\) with \(\PP(\Omega_*)=1\) such that for every bounded set \(B\subset E\) and every \(\omega\in\Omega_*\), there is a random absorption time \(t_B(\omega)\ge 0\) satisfying \(\varphi(t,\theta_{-t}\omega)B\subset K(\omega)\) for all \(t\ge t_B(\omega)\). If in addition \(K\) is a random compact set, it is called a \emph{compact random absorbing set}.
\item A random compact set \(\cA=(\cA(\omega))_{\omega\in\Omega}\) in \(E\) is called a \emph{random pullback attractor} for \(\varphi\) if there exists a \(\theta\)-invariant set \(\Omega_*\in\cF\) of full \(\PP\)-measure such that for every \(\omega\in\Omega_*\):
  \begin{enumerate}[label=\textup{(\roman*)}]
  \item \emph{(Strict invariance)} \(\varphi(t,\omega)\cA(\omega)=\cA(\theta_t\omega)\) for every \(t\ge 0\);
  \item \emph{(Pullback attraction)} for every bounded subset \(B\subset E\),
    \[
      \lim_{t\to\infty}d_E\bigl(\varphi(t,\theta_{-t}\omega)B,\cA(\omega)\bigr)
      := \lim_{t\to\infty}\sup_{x\in B}\inf_{v\in\cA(\omega)}\bigl\|\varphi(t,\theta_{-t}\omega)x - v\bigr\|_E = 0,
    \]
    where \(d_E(B,A):=\sup_{x\in B}\inf_{v\in A}\|x-v\|_E\) denotes the one-sided Hausdorff semidistance.
  \end{enumerate}
\end{enumerate}
\end{definition}

Since \(E\) is separable and has a countable base of open balls \(B_E(y,r)\), the event \(\{\omega:\cA(\omega)\cap B_E(y,r)\neq\emptyset\}=\{\omega:\inf_{v\in\cA(\omega)}\|y-v\|_E<r\}\) shows that the distance measurability in Definition~\ref{def:rds-attractor}\textup{(b)} is equivalent to \(\cF\)-measurability of \(\{\omega:\cA(\omega)\cap U\neq\emptyset\}\) for every open set \(U\subset E\).
Now we recall the Crauel--Flandoli compact absorption criterion {\cite[Theorem~3.11]{CF94}}.

\begin{theorem}\label{thm:cf-criterion}
Suppose that a continuous random dynamical system \(\varphi\) on a separable Banach space \(E\) admits a compact random absorbing set \(K\). Then there exists a strictly invariant family \(\cA_{\mathrm{CF}}=(\cA_{\mathrm{CF}}(\omega))_{\omega\in\Omega}\) of nonempty compact subsets of \(E\) that pullback attracts every deterministic bounded set \(B\subset E\) almost surely. In continuous time, \(\cA_{\mathrm{CF}}\) is measurable with respect to the \(\PP\)-completion of \(\cF\).
\end{theorem}

In Theorem~\ref{thm:cf-criterion} (see also \cite{CDF97}), the attractor is constructed via the union of pullback \(\Omega\)-limit sets \(\cA_{\mathrm{CF}}(\omega)=\overline{\bigcup_{B\subset E\text{ bounded}}\Lambda_B(\omega)}\), where \(\Lambda_B(\omega):=\bigcap_{s\ge 0}\overline{\bigcup_{t\ge s}\varphi(t,\theta_{-t}\omega)B}\). While our construction fits within this compact-absorbing-set framework, the superlinear cubic dissipation of \eqref{eq:intro-spde} yields a substantially stronger absorption structure: the entire unbounded phase space \(H^{-1}_0(\T^2)\) is absorbed into a compact random set \(K_3(\omega):=\overline{\varphi(3,\theta_{-3}\omega)H^{-1}_0}^{\,H^{-1}_0}\) at the \emph{fixed deterministic time} \(t_0=3\), independent of both the initial set \(B\) and \(\omega\). This bypasses the union over bounded sets (along with completion subtleties in measurability) and allows us to realize \(\cA(\omega)\) directly as the nested intersection of compact sets \(\bigcap_{n=3}^\infty\overline{\varphi(n,\theta_{-n}\omega)H^{-1}_0}^{\,H^{-1}_0}\), yielding uniform pullback attraction of the entire phase space, strict \(\cF\)-measurability without completion, an almost sure identification \(\cA(\omega)=\cA_{\mathrm{CF}}(\omega)\) via Poincar\'e recurrence, and support on \(\cA(\omega)\) for every cocycle-invariant random probability measure. From the PDE perspective, we establish compactness of \(K_3(\omega)\) in \(H^{-1}_0(\T^2)\) directly via Fatou's lemma and \(H^1_0(\T^2)\Subset H^{-1}_0(\T^2)\) (Section~\ref{sec:attractor}), and then go well beyond the abstract Crauel--Flandoli criterion by combining a nonlocal fractional \(H^{-s}\) Stroock--Varopoulos estimate with a linear--nonlinear decomposition that upgrades compactness of the translated attractor \(\cA(\omega)-Z(0,\omega)\) to each space \(\cC^\gamma_0(\T^2)\) (\(\gamma\in(0,2)\), Section~\ref{sec:regularity}).

\subsection{Littlewood--Paley theory, Besov spaces, and biharmonic semigroup estimates}

Following \cite[Section~3.1]{MW} and \cite[Chapter~2]{BCD}, let \((\chi_j)_{j\ge -1}\) be a smooth radial inhomogeneous dyadic partition of unity on \(\R^2\): specifically, \(\chi_{-1}\in C^\infty_c(\R^2)\) is supported in \(\{|\xi|\le 4/3\}\), \(\chi_0\in C^\infty_c(\R^2)\) is supported in the annulus \(\{3/4\le |\xi|\le 8/3\}\), \(\chi_j(\xi):=\chi_0(2^{-j}\xi)\) for \(j\ge 1\), and \(\sum_{j\ge -1}\chi_j(\xi)=1\) for all \(\xi\in\R^2\). For \(f\in\mathcal{D}'(\T^2)\), the Littlewood--Paley blocks and low-frequency partial sums are defined by
\[
  \Delta_j f(x) := \frac{1}{(2\pi)^2}\sum_{k\in\Z^2}\chi_j(k)\widehat{f}(k)e^{\mathrm{i}k\cdot x},
  \qquad
  S_L f := \sum_{-1\le j < L} \Delta_j f,
  \qquad j\ge -1,\ L\in\Z.
\]
Here \(S_L f:=0\) for \(L\le -1\). Each \(\Delta_j\) and \(S_L\) is a symmetric convolution operator on \(\T^2\) that commutes with derivatives and \((-\Delta)^r\), maps \(\mathcal{D}'(\T^2)\) into trigonometric polynomials, and satisfies \(\sup_{L\ge 0}\|S_L f\|_{L^p}\le C\|f\|_{L^p}\) for every \(p\in[1,\infty]\).

For \(\alpha\in\R\) and \(p,q\in[1,\infty]\), we define the Besov norm
\[
  \|f\|_{\cB^\alpha_{p,q}}
  := \Bigl\|\bigl(2^{j\alpha}\|\Delta_j f\|_{L^p}\bigr)_{j\ge -1}\Bigr\|_{\ell^q}.
\]
As in \cite{MW,RYZ}, we define \(\cB^\alpha_{p,q}=\cB^\alpha_{p,q}(\T^2)\) as the completion of \(C^\infty(\T^2)\) with respect to \(\|\cdot\|_{\cB^\alpha_{p,q}}\), so that \(\cB^\alpha_{p,q}\) is a separable Banach space even when \(p=\infty\) or \(q=\infty\). Any distribution \(f\) with \(\|f\|_{\cB^{\alpha'}_{p,q}}<\infty\) for some \(\alpha'>\alpha\) satisfies \(\|S_L f - f\|_{\cB^\alpha_{p,q}}\le C 2^{-L(\alpha'-\alpha)}\|f\|_{\cB^{\alpha'}_{p,q}}\to 0\) as \(L\to\infty\), and therefore belongs to the separable space \(\cB^\alpha_{p,q}\). Following \cite[Section~6]{MW}, we use the shorthand \(\cB^\alpha_p := \cB^\alpha_{p,\infty}\) and \(\cC^\alpha := \cB^\alpha_{\infty,\infty}\), and denote by \(\cC^\alpha_0\) the closed mean-zero subspace of \(\cC^\alpha\). Up to equivalent norms, \(H^r = \cB^r_{2,2}\) for all \(r\in\R\).

We summarize the standard embeddings and duality properties of periodic Besov spaces; see \cite[Chapter~2]{BCD}, \cite[Section~3]{MW}, and \cite[Section~2]{RYZ}.

\begin{lemma}[Besov and Sobolev embeddings]\label{lem:prelim-embeddings}
Let \(\alpha,\alpha_0,\alpha_1\in\R\). The following continuous embeddings hold on \(\T^2\):
\begin{align}
  \cB^{\alpha_1}_{p,q_1} &\hookrightarrow \cB^{\alpha_0}_{p,q_0},
  && \alpha_1>\alpha_0,\quad p,q_0,q_1\in[1,\infty], \label{eq:prelim-smooth-embed}\\
  \cB^{\alpha+2(\frac{1}{p}-\frac{1}{r})}_{p,q} &\hookrightarrow \cB^\alpha_{r,q},
  && 1\le p\le r\le\infty,\quad q\in[1,\infty], \label{eq:prelim-besov-embed}\\
  \cB^0_{p,1} &\hookrightarrow L^p \hookrightarrow \cB^0_p,
  && 1\le p<\infty. \label{eq:prelim-Lp-Besov}
\end{align}
The first inclusion in \eqref{eq:prelim-Lp-Besov} also holds for \(p=\infty\). In particular, \(H^s(\T^2)\hookrightarrow L^{2/(1-s)}(\T^2)\) for \(s\in(0,1)\), \(H^1(\T^2)\hookrightarrow L^p(\T^2)\) for every \(p\in[1,\infty)\), \(H^1(\T^2)=\cB^1_{2,2}(\T^2)\hookrightarrow\cB^0_{\infty,2}(\T^2)\hookrightarrow\cC^{-\delta}(\T^2)\) for every \(\delta\ge 0\), \(H^2(\T^2)\hookrightarrow L^\infty(\T^2)\), and for every \(\varrho>\kappa\) and \(p,q\in[1,\infty]\), $\cC^{-\kappa}(\T^2) \hookrightarrow \cB^{-\varrho}_{p,q}(\T^2)$.
Furthermore, whenever \(\alpha_1>\alpha_0\) and \(p,q\in[1,\infty]\), every norm-bounded subset of \(\cB^{\alpha_1}_{p,q}(\T^2)\) is precompact in \(\cB^{\alpha_0}_{p,q}(\T^2)\); in particular, the embedding \(\cB^{\alpha_1}_{p,q}(\T^2)\hookrightarrow\cB^{\alpha_0}_{p,q}(\T^2)\) is compact.
\end{lemma}

\begin{lemma}[Besov duality]\label{lem:prelim-duality}
Let \(\alpha\in\R\), \(p,q\in[1,\infty]\), and let \(p',q'\in[1,\infty]\) be the conjugate exponents satisfying \(1/p+1/p'=1\) and \(1/q+1/q'=1\). The \(L^2(\T^2)\) inner product \(\langle f,g\rangle\) extends uniquely from \(C^\infty(\T^2)\times C^\infty(\T^2)\) to a continuous bilinear pairing on \(\cB^\alpha_{p,q}(\T^2)\times\cB^{-\alpha}_{p',q'}(\T^2)\) satisfying
\begin{equation}\label{eq:prelim-duality}
  |\langle f,g\rangle| \le C\|f\|_{\cB^\alpha_{p,q}}\|g\|_{\cB^{-\alpha}_{p',q'}}.
\end{equation}
\end{lemma}

To multiply distributions of positive and negative regularities, we recall Bony's paraproduct decomposition \cite{BCD,GIP15,MW}. For \(f,g\in C^\infty(\T^2)\), write
\[
  fg = f\prec g + f\circ g + f\succ g,
\]
where the paraproducts and the resonant product are defined by
\[
  f\prec g := \sum_{j\ge -1} S_{j-1}f\,\Delta_j g,
  \qquad
  f\circ g := \sum_{|i-j|\le 1}\Delta_i f\,\Delta_j g,
  \qquad
  f\succ g := g\prec f.
\]

Now we recall the paraproduct and multiplication estimates, see e.g. {\cite[Chapter~2]{BCD}, \cite[Corollaries~1 and~2]{MW}}. 

\begin{lemma}\label{lem:prelim-paraproduct}
Let \(p,p_1,p_2,q,q_1,q_2\in[1,\infty]\) satisfy \(\frac{1}{p}=\frac{1}{p_1}+\frac{1}{p_2}\) and \(\frac{1}{q}\le\frac{1}{q_1}+\frac{1}{q_2}\).
\begin{enumerate}[label=\textup{(\roman*)}]
\item For every \(s\in\R\),
  \begin{equation}\label{eq:para-low-high}
    \|f\prec g\|_{\cB^s_{p,q}} \le C\|f\|_{L^{p_1}}\|g\|_{\cB^s_{p_2,q}}.
  \end{equation}
  If \(s_1<0\) and \(s_2\in\R\), then
  \begin{equation}\label{eq:para-neg-low}
    \|f\prec g\|_{\cB^{s_1+s_2}_{p,q}} \le C\|f\|_{\cB^{s_1}_{p_1,q_1}}\|g\|_{\cB^{s_2}_{p_2,q_2}}.
  \end{equation}
\item If \(s_1,s_2\in\R\) satisfy \(s_1+s_2>0\), then
  \begin{equation}\label{eq:para-res}
    \|f\circ g\|_{\cB^{s_1+s_2}_{p,q}} \le C\|f\|_{\cB^{s_1}_{p_1,q_1}}\|g\|_{\cB^{s_2}_{p_2,q_2}}.
  \end{equation}
\item If \(s_1+s_2>0\) and \(s_1 s_2\neq 0\), the product \((f,g)\mapsto fg\) extends to a continuous bilinear map with
  \begin{equation}\label{eq:multiplication}
    \|fg\|_{\cB^{s_1\wedge s_2}_{p,q}} \le C\|f\|_{\cB^{s_1}_{p_1,q}}\|g\|_{\cB^{s_2}_{p_2,q}}.
  \end{equation}
  Moreover, if \(0<\zeta<\gamma\), then multiplication by \(f\in\cC^\gamma(\T^2)\) is bounded on \(H^\zeta(\T^2)\):
  \begin{equation}\label{eq:holder-on-sobolev}
    \|fg\|_{H^\zeta} \le C\|f\|_{\cC^\gamma}\|g\|_{H^\zeta}.
  \end{equation}
\end{enumerate}
\end{lemma}

We also collect a differentiation and multiplicative \(\cB^\alpha_{1,1}\) interpolation bound from \cite[Propositions~3 and~8]{MW}, together with the fractional Leibniz rule and two-dimensional Agmon inequality.

\begin{lemma}\label{lem:prelim-diff}
The following estimates hold on \(\T^2\):
\begin{enumerate}[label=\textup{(\roman*)}]
\item For every \(\alpha\in\R\), \(p,q\in[1,\infty]\), and every multi-index \(k=(k_1,k_2)\in\N_0^2\),
  \begin{equation}\label{eq:prelim-derivative-bound}
    \|\partial^k f\|_{\cB^{\alpha-|k|}_{p,q}} \le C\|f\|_{\cB^\alpha_{p,q}}.
  \end{equation}
\item If \(\alpha\in(0,1)\), then for every \(f\in W^{1,1}(\T^2)\),
  \begin{equation}\label{eq:prelim-B11-interpolation}
    \|f\|_{\cB^\alpha_{1,1}}
    \le C\|f\|_{L^1}^{1-\alpha}\|\nabla f\|_{L^1}^\alpha + C\|f\|_{L^1}
    \le C\bigl(\|\nabla f\|_{L^1}+\|f\|_{L^1}\bigr).
  \end{equation}
\item \emph{(Fractional Leibniz rule)} For every \(\zeta\in(0,1)\) and \(f,g\in H^\zeta(\T^2)\cap L^\infty(\T^2)\),
  \begin{equation}\label{eq:fractional-polynomial-bound}
    \|fg\|_{H^\zeta}
    \le C\bigl(\|f\|_{L^\infty}\|g\|_{H^\zeta} + \|g\|_{L^\infty}\|f\|_{H^\zeta}\bigr).
  \end{equation}
\item \emph{(Two-dimensional Agmon inequality)} For every \(f\in H^2(\T^2)\),
  \begin{equation}\label{eq:agmon-2d}
    \|f\|_{L^\infty} \le C\|f\|_{L^2}^{1/2}\|f\|_{H^2}^{1/2}.
  \end{equation}
\end{enumerate}
\end{lemma}

\begin{proof}
Bounds \eqref{eq:prelim-derivative-bound} and \eqref{eq:prelim-B11-interpolation} are proved in \cite[Propositions~3 and~8]{MW}, and \eqref{eq:fractional-polynomial-bound} follows immediately from Bony's decomposition via \eqref{eq:para-low-high} and \eqref{eq:para-res}. For \eqref{eq:agmon-2d}, if \(f=0\) the bound is trivial; otherwise, splitting the Fourier series at any threshold \(M\ge 1\) via Cauchy--Schwarz gives
\[
  \|f\|_{L^\infty}
  \le \frac{1}{(2\pi)^2}\sum_{|k|\le M}|\widehat{f}(k)| + \frac{1}{(2\pi)^2}\sum_{|k|>M}|k|^{-2}\cdot |k|^2|\widehat{f}(k)|
  \le C M\|f\|_{L^2} + C M^{-1}\|f\|_{H^2},
\]
since \(\sum_{|k|\le M} 1 \le C M^2\) and \(\sum_{|k|>M}|k|^{-4}\le C M^{-2}\) in \(\Z^2\). Choosing \(M=(\|f\|_{H^2}/\|f\|_{L^2})^{1/2}\ge 1\) then yields \eqref{eq:agmon-2d}.
\end{proof}

Finally, we record the standard smoothing estimates on Besov spaces for the biharmonic semigroup \(T_t=e^{-\frac{1}{2}t\Delta^2}\); see \cite[Lemma~A.7]{GIP15} and \cite[Lemma~2.2]{RYZ}.

\begin{lemma}[Biharmonic semigroup estimates]\label{lem:prelim-schauder}
Fix a finite time horizon \(T_0\in(0,\infty)\). For all \(\alpha\in\R\), \(p,q\in[1,\infty]\), and \(\delta\ge 0\), there exists \(C=C(T_0,\alpha,\delta)>0\) such that
\begin{equation}\label{eq:Schauder-basic}
  \|T_t f\|_{\cB^{\alpha+\delta}_{p,q}} \le C t^{-\delta/4}\|f\|_{\cB^\alpha_{p,q}},
  \qquad 0<t\le T_0.
\end{equation}
Moreover, \(t\mapsto T_t f\) belongs to \(C([0,\infty);\cB^\alpha_{p,q})\) whenever \(f\in\cB^\alpha_{p,q}\), and for \(0<\delta<4\),
\begin{equation}\label{eq:Schauder-time}
  \|(T_t-I)f\|_{\cB^{\alpha-\delta}_{p,q}} \le C t^{\delta/4}\|f\|_{\cB^\alpha_{p,q}},
  \qquad 0\le t\le T_0.
\end{equation}
Combining \eqref{eq:Schauder-basic} with \eqref{eq:prelim-derivative-bound}, for all \(\gamma,\eta\in\R\) with \(\eta+\gamma+2\ge 0\),
\begin{equation}\label{eq:Schauder-with-Lap}
  \|T_t\Delta f\|_{\cB^\eta_{p,q}} \le C t^{-(\eta+\gamma+2)/4}\|f\|_{\cB^{-\gamma}_{p,q}},
  \qquad 0<t\le T_0.
\end{equation}
\end{lemma}

\subsection{Canonical Wiener space and stationary Wick powers}\label{subsec:stationary-wick}

To construct a random dynamical system, we realize the driving noise and its stationary Wick powers on a canonical metric dynamical system whose \(\sigma\)-field is not completed, ensuring that the shift group \((t,\omega)\mapsto\theta_t\omega\) is jointly measurable (see \cite[Appendix~A]{Arn98}).

Let \(\Z^2_+:=\{k=(k_1,k_2)\in\Z^2\setminus\{0\} : k_1>0 \text{ or } (k_1=0,\,k_2>0)\}\), so that \(\Z^2\setminus\{0\}=\Z^2_+\sqcup(-\Z^2_+)\). A real orthonormal basis of \(L^2_0(\T^2)\) is given by \(e_{k,+}(x)=\frac{1}{\sqrt{2}\pi}\cos(k\cdot x)\) and \(e_{k,-}(x)=\frac{1}{\sqrt{2}\pi}\sin(k\cdot x)\) for \(k\in\Z^2_+\). Let \(\Omega_1:=C_0(\R;\R^2)=\{\varpi\in C(\R;\R^2) : \varpi(0)=0\}\) endowed with the topology of uniform convergence on compact intervals, its Borel \(\sigma\)-field, and the two-dimensional two-sided Wiener measure. Setting the countable product
\[
  \Omega := \prod_{k\in\Z^2_+,\,\sigma\in\{+,-\}} \Omega_1,
\]
equipped with the product Polish topology, the Borel \(\sigma\)-field \(\cF:=\mathcal{B}(\Omega)\), and the product Wiener measure \(\PP\), the coordinate processes \(\beta_{k,\sigma}(t,\omega)=\omega_{k,\sigma}(t)\in\R^2\) form an independent family of standard two-sided \(\R^2\)-valued Brownian motions. The canonical Wiener shift group \(\theta_h:\Omega\to\Omega\) (\(h\in\R\)), defined coordinatewise by
\[
  (\theta_h\omega)_{k,\sigma}(t) := \omega_{k,\sigma}(t+h) - \omega_{k,\sigma}(h),
  \qquad t,h\in\R,
\]
is continuous in \((h,\omega)\) and preserves \(\PP\); hence \((\Omega,\cF,\PP,(\theta_h)_{h\in\R})\) is an ergodic metric dynamical system \cite{Arn98}. Rewriting in complex Fourier modes via \(\widehat{W}_t(k):=\sqrt{2}\pi(\beta_{k,+}(t)-\mathrm{i}\beta_{k,-}(t))\) and \(\widehat{W}_t(-k):=\overline{\widehat{W}_t(k)}\) for \(k\in\Z^2_+\) defines the canonical two-sided \(L^2_0(\T^2;\R^2)\)-cylindrical Wiener process \(W=(W_t)_{t\in\R}\) satisfying \(W_t(\theta_h\omega)=W_{t+h}(\omega)-W_h(\omega)\). Here \(\dot W\) represents the nonzero spatial Fourier modes of \(\xi\) in \eqref{eq:intro-spde}, as the spatially constant mode vanishes under the divergence.

Following \cite[Section~3 and~(6.10)]{RYZ}, for any \(r\in\R\) and \(t\ge r\), we denote the stochastic convolution started from zero at time \(r\) by
\begin{equation}\label{eq:zero-initial-Z}
  Z_{r,t} := \int_r^t T_{t-u}\operatorname{div}\dd W_u,
  \qquad t\ge r.
\end{equation}
Fix a smooth, even, radial function \(\chi\in C^\infty_c(\R^2)\) with \(\chi(0)=1\), and define the Fourier cutoff mollifier \(\rho_\varepsilon\) (\(\varepsilon>0\)) by \(\widehat{\rho}_\varepsilon(k):=\chi(\varepsilon k)\) for \(k\in\Z^2\). Note that \(\rho_\varepsilon * f\) is a finite trigonometric polynomial for every \(f\in\mathcal{D}'(\T^2)\). Setting \(Z_{0,t,\varepsilon}:=\rho_\varepsilon * Z_{0,t}\), its spatial variance at time \(t\ge 0\) is independent of \(y\in\T^2\) and given by
\begin{equation}\label{eq:c-eps-t}
  c_\varepsilon(t) := \E\bigl[Z_{0,t,\varepsilon}(y)^2\bigr]
  = \frac{1}{(2\pi)^2}\sum_{k\in\Z^2\setminus\{0\}}\bigl(1-e^{-t|k|^4}\bigr)\frac{|\chi(\varepsilon k)|^2}{|k|^2}.
\end{equation}
Normalizing the Hermite polynomials by \(\exp(sz-cs^2/2)=\sum_{k\ge 0}H_k(z;c)s^k/k!\) (with \(H_0(z;c)={:}Z^0{:}=1\)), denote by \({:}Z_{0,t,\varepsilon}^k{:}_t := H_k(Z_{0,t,\varepsilon}; c_\varepsilon(t))\) the \(k\)-th Wick power with respect to this time-dependent variance (specifically, \(z\), \(z^2-c_\varepsilon(t)\), and \(z^3-3c_\varepsilon(t)z\) for \(k=1,2,3\)). By \cite[Lemmas~3.1 and~3.3]{RYZ}, as \(\varepsilon\downarrow 0\) these regularized fields converge to limits \(t\mapsto {:}Z_{0,t}^k{:}_t\) in \(L^p(\Omega; C([0,T];\cC^{-\kappa}))\) for every \(T>0\), \(p\ge 1\), and \(\kappa>0\); in particular,
\begin{equation}\label{eq:RYZ-Wick-regularity}
  \E\left[\sum_{k=1}^3 \sup_{0\le t\le T}\|{:}Z_{0,t}^k{:}_t\|_{\cC^{-\kappa}}^p\right] < \infty.
\end{equation}
Comparing \eqref{eq:c-eps-t} with the stationary variance \eqref{eq:intro-c-eps}, namely \(c_\varepsilon = (2\pi)^{-2}\sum_{k\in\Z^2\setminus\{0\}}|\chi(\varepsilon k)|^2/|k|^2\), we observe that for every \(t>0\), the variance difference converges as \(\varepsilon\downarrow 0\) to a finite deterministic function with a logarithmic singularity at \(t=0\) (cf.\ \cite[Section~5]{MW}):
\begin{equation}\label{eq:fixed-Wick-variance}
  \mathfrak{c}(t) := \lim_{\varepsilon\downarrow 0}\bigl(c_\varepsilon - c_\varepsilon(t)\bigr)
  = \frac{1}{(2\pi)^2}\sum_{k\in\Z^2\setminus\{0\}}\frac{e^{-t|k|^4}}{|k|^2}
  = \frac{1}{|\T^2|}\operatorname{Tr}_0\bigl(T_{2t}(-\Delta)^{-1}\bigr)
  \le C\bigl(1+\log_+(1/t)\bigr),
\end{equation}
where \(\operatorname{Tr}_0\) denotes the trace on \(L^2_0(\T^2)\) and \(\log_+ s:=(\log s)\vee 0\). Indeed, partitioning \(\Z^2\setminus\{0\}\) into dyadic annuli \(\{2^j\le |k|<2^{j+1}\}\) (\(j\ge 0\)), each annulus contains \(O(2^{2j})\) lattice points of weight \(|k|^{-2}\asymp 2^{-2j}\), contributing at most \(C e^{-c t 2^{4j}}\); summing over \(2^j\le t^{-1/4}\) (at most \(C(1+\log_+(1/t))\) annuli) and \(2^j>t^{-1/4}\) yields \eqref{eq:fixed-Wick-variance}, with the same upper bound holding uniformly in \(\varepsilon>0\).

Using \eqref{eq:RYZ-Wick-regularity}, we now construct the stationary Ornstein--Uhlenbeck process \(Z\) from \eqref{eq:intro-Z} and its stationary Wick powers pathwise on a \(\theta\)-invariant Borel set of full measure. For any compact interval \(I\subset\R\), \(\kappa>0\), and Wick triple \(\uZ=(Z,{:}Z^2{:},{:}Z^3{:})\in C(I;\cC^{-\kappa})^3\) (and analogously for its regularized approximations \(\uZ_{(N)}\) below), we set
\begin{equation}\label{eq:triple-norm-def}
  \|\uZ\|_{C(I;\cC^{-\kappa})}
  := \max_{k=1,2,3}\|{:}Z^k{:}\|_{C(I;\cC^{-\kappa})}.
\end{equation}

\begin{lemma}[Stationary Wick powers and shift covariance]\label{lem:stationary-wick}
There exists a \(\theta\)-invariant Borel set \(\Omega_*\in\cF\) with \(\PP(\Omega_*)=1\) and a triple of stochastic processes
\[
  \uZ(t,\omega) := \bigl(Z(t,\omega),\, {:}Z^2{:}(t,\omega),\, {:}Z^3{:}(t,\omega)\bigr),
  \qquad (t,\omega)\in\R\times\Omega,
\]
such that for every \(\omega\in\Omega_*\) and every \(\kappa>0\), the sample paths satisfy \(Z(\cdot,\omega)\in C(\R;\cC^{-\kappa}_0(\T^2))\) and \({:}Z^2{:}(\cdot,\omega),\,{:}Z^3{:}(\cdot,\omega)\in C(\R;\cC^{-\kappa}(\T^2))\), and the shift-covariance identity
\begin{equation}\label{eq:stationary-shift-covariance}
  {:}Z^k{:}(t,\theta_h\omega) = {:}Z^k{:}(t+h,\omega)
  \qquad \text{for all } t,h\in\R \text{ and } k=1,2,3
\end{equation}
holds identically on \(\Omega_*\) (with the convention \({:}Z^1{:}:=Z\)). In particular, since \(\cC^{-\kappa}_0(\T^2)\hookrightarrow H^{-1}_0(\T^2)\) for \(\kappa\in(0,1)\), we have \(Z(\cdot,\omega)\in C(\R;H^{-1}_0(\T^2))\) for every \(\omega\in\Omega_*\).
\end{lemma}

\begin{proof}
We divide the construction into two steps: first establishing \(L^2(\Omega;C(I;\cC^{-\kappa}))\) convergence on compact intervals, and then extracting a Borel, strictly \(\theta\)-invariant full-measure set via modewise integration by parts.

\emph{Step 1.} We first establish the convergence of the regularized stationary Wick powers on compact time intervals. Let \(\Omega_0\in\cF\) be the set of all \(\omega\in\Omega\) such that every coordinate path exhibits sublinear growth at infinity:
\[
  \Omega_0 := \bigcap_{k\in\Z^2_+}\bigcap_{\sigma\in\{+,-\}}\left\{\omega\in\Omega : \lim_{|t|\to\infty}\frac{|\omega_{k,\sigma}(t)|}{1+|t|} = 0\right\}.
\]
By the law of the iterated logarithm for Brownian motion, \(\PP(\Omega_0)=1\). Moreover, \(\Omega_0\) is manifestly a Borel subset of \(\Omega\) (expressible through rational times) and is strictly invariant under \(\theta_h\) for every \(h\in\R\), because \(|\omega_{k,\sigma}(t+h)-\omega_{k,\sigma}(h)|/(1+|t|)\to 0\) as \(|t|\to\infty\) whenever \(\omega\in\Omega_0\).

For \(\omega\in\Omega_0\) and each nonzero mode \(k\in\Z^2\setminus\{0\}\), we define the stationary Fourier mode pathwise via integration by parts:
\begin{equation}\label{eq:modewise-ibp}
  \widehat{Z}(t,k)(\omega)
  := \frac{\mathrm{i}}{2}|k|^4 k\cdot \int_0^\infty e^{-\frac{1}{2}s|k|^4}\bigl(\widehat{W}_t(k)(\omega)-\widehat{W}_{t-s}(k)(\omega)\bigr)\dd s,
  \qquad t\in\R.
\end{equation}
Notice that the integral converges absolutely and locally uniformly in \(t\in\R\) for every \(\omega\in\Omega_0\), defines a continuous function of \(t\), and agrees almost surely with the stochastic integral \(\mathrm{i}k\cdot\int_{-\infty}^t e^{-\frac{1}{2}(t-u)|k|^4}\dd\widehat{W}_u(k)\). Crucially, under \(\theta_h\) the increment satisfies \(\widehat{W}_t(k)(\theta_h\omega)-\widehat{W}_{t-s}(k)(\theta_h\omega) = \widehat{W}_{t+h}(k)(\omega)-\widehat{W}_{t+h-s}(k)(\omega)\), so the term \(-\widehat{W}_h(k)(\omega)\) cancels in \eqref{eq:modewise-ibp}, yielding exact shift covariance for every mode:
\begin{equation}\label{eq:mode-shift-cov}
  \widehat{Z}(t,k)(\theta_h\omega) = \widehat{Z}(t+h,k)(\omega)
  \qquad \text{for all } \omega\in\Omega_0,\ t,h\in\R,\ k\in\Z^2\setminus\{0\}.
\end{equation}
Because \(\widehat{\rho}_\varepsilon(k)=\chi(\varepsilon k)\) has finite support in \(\Z^2\), the regularized field
\[
  Z_\varepsilon(t,x)(\omega)
  := \frac{1}{(2\pi)^2}\sum_{k\in\Z^2\setminus\{0\}}\chi(\varepsilon k)\widehat{Z}(t,k)(\omega)e^{\mathrm{i}k\cdot x}
\]
is a well-defined smooth trigonometric polynomial for every \(\omega\in\Omega_0\). Defining the regularized stationary Wick powers
\[
  {:}Z_\varepsilon^1{:} := Z_\varepsilon, \qquad
  {:}Z_\varepsilon^2{:} := Z_\varepsilon^2 - c_\varepsilon, \qquad
  {:}Z_\varepsilon^3{:} := Z_\varepsilon^3 - 3c_\varepsilon Z_\varepsilon,
\]
and using that \(c_\varepsilon\) is independent of \(t\), we see that \({:}Z_\varepsilon^k{:}(t,\theta_h\omega) = {:}Z_\varepsilon^k{:}(t+h,\omega)\) for all \(\omega\in\Omega_0\), \(t,h\in\R\), and \(k=1,2,3\).

Now fix a compact interval \(I=[a_0,b_0]\subset\R\), a regularity index \(\kappa>0\), and pick a reference time \(r<a_0\). For \(t\in I\), setting \(Z_{r,t,\varepsilon}:=\rho_\varepsilon * Z_{r,t}\) (with \(Z_{r,t}\) as in \eqref{eq:zero-initial-Z}) and splitting the stochastic integral at time \(r\) gives almost surely
\begin{equation}\label{eq:new-stationary-split}
  Z_\varepsilon(t) = T_{t-r}Z_\varepsilon(r) + Z_{r,t,\varepsilon}.
\end{equation}
Since \(t-r\ge a_0-r>0\) for all \(t\in I\), the exponential damping \(e^{-\frac{1}{2}(a_0-r)|k|^4}\) ensures that \(t\mapsto T_{t-r}Z(r)\) belongs almost surely to \(C(I;C^m(\T^2))\) for every \(m\in\N\), and \(T_{t-r}Z_\varepsilon(r)\to T_{t-r}Z(r)\) almost surely in \(C(I;C^m(\T^2))\) as \(\varepsilon\downarrow 0\). Both this regularity and the convergence also hold in \(L^p(\Omega;C(I;C^m(\T^2)))\) for every \(p\in[1,\infty)\), since \(\E|\widehat{Z}(r,k)|^p\le C_p|k|^{-p}\) and \(\sum_{k\neq 0}|k|^{m-1}e^{-(a_0-r)|k|^4/2}<\infty\). Moreover, \(T_{t-r}Z_\varepsilon(r)\) and \(Z_{r,t,\varepsilon}\) are independent Gaussian fields, where \(Z_{r,t,\varepsilon}\) has the same law as \(Z_{0,t-r,\varepsilon}\) with variance \(c_\varepsilon(t-r)\), while \(T_{t-r}Z_\varepsilon(r)\) has spatial variance \(c_\varepsilon-c_\varepsilon(t-r)\to\mathfrak{c}(t-r)\) uniformly for \(t\in I\) by \eqref{eq:fixed-Wick-variance}. Denoting the time-dependent Wick powers of \(Z_{r,t,\varepsilon}\) by \({:}Z_{r,t,\varepsilon}^k{:}_{t-r}:=H_k(Z_{r,t,\varepsilon};c_\varepsilon(t-r))\) and applying the algebraic Hermite binomial identities for \(c_\varepsilon = \bigl(c_\varepsilon-c_\varepsilon(t-r)\bigr) + c_\varepsilon(t-r)\), namely
\begin{align*}
  {:}Z_\varepsilon^2{:}(t)
  &= \bigl((T_{t-r}Z_\varepsilon(r))^2 - (c_\varepsilon-c_\varepsilon(t-r))\bigr)
     + 2\bigl(T_{t-r}Z_\varepsilon(r)\bigr)Z_{r,t,\varepsilon}
     + {:}Z_{r,t,\varepsilon}^2{:}_{t-r},\\
  {:}Z_\varepsilon^3{:}(t)
  &= \bigl((T_{t-r}Z_\varepsilon(r))^3 - 3(c_\varepsilon-c_\varepsilon(t-r))T_{t-r}Z_\varepsilon(r)\bigr)\\
  &\quad + 3\bigl((T_{t-r}Z_\varepsilon(r))^2 - (c_\varepsilon-c_\varepsilon(t-r))\bigr)Z_{r,t,\varepsilon}
     + 3\bigl(T_{t-r}Z_\varepsilon(r)\bigr){:}Z_{r,t,\varepsilon}^2{:}_{t-r}
     + {:}Z_{r,t,\varepsilon}^3{:}_{t-r},
\end{align*}
we combine the uniform smooth convergence of \(T_{t-r}Z_\varepsilon(r)\) and \(c_\varepsilon-c_\varepsilon(t-r)\) on \(I\) with the convergence of \({:}Z_{r,t,\varepsilon}^k{:}_{t-r}\) in \(L^p(\Omega;C(I;\cC^{-\kappa}))\) (which follows by time translation from the convergence preceding \eqref{eq:RYZ-Wick-regularity}) and Lemma~\ref{lem:prelim-paraproduct} for the smooth-rough products to conclude by H\"older's inequality in \(\omega\) that \({:}Z_\varepsilon^k{:}\) (\(k=1,2,3\)) converges in \(L^2(\Omega;C(I;\cC^{-\kappa}))\) as \(\varepsilon\downarrow 0\).

\emph{Step 2.} We now extract a Borel, strictly \(\theta\)-invariant full-measure set \(\Omega_*\). By diagonal extraction over \(I=[-n,n]\) (\(n\in\N\)) and \(\kappa=1/m\) (\(m\in\N\)), there exists a deterministic sequence \(\varepsilon_\ell\downarrow 0\) such that for every \(n,m\in\N\) and \(k\in\{1,2,3\}\), the sequence \(({:}Z_{\varepsilon_\ell}^k{:})_{\ell\ge 1}\) is almost surely Cauchy in the separable Banach space \(C([-n,n];\cC^{-1/m}(\T^2))\). Define
\[
  \Omega_* := \left\{\omega\in\Omega_0 : \forall n,m\in\N,\ \forall k\in\{1,2,3\},\ \bigl({:}Z_{\varepsilon_\ell}^k{:}(\cdot,\omega)\bigr)_{\ell\ge 1} \text{ is Cauchy in } C\bigl([-n,n];\cC^{-1/m}\bigr)\right\}.
\]
Since each \(\omega\mapsto {:}Z_{\varepsilon_\ell}^k{:}(\cdot,\omega)\) is Borel measurable from \(\Omega_0\) into the separable space \(C([-n,n];\cC^{-1/m})\), the set \(\Omega_*\) is Borel (\(\Omega_*\in\cF\)) with \(\PP(\Omega_*)=1\). To verify that \(\theta_h(\Omega_*)=\Omega_*\) for every \(h\in\R\), fix \(\omega\in\Omega_*\), \(h\in\R\), and \(n,m\in\N\), and pick an integer \(N\ge n+|h|\). Because \({:}Z_{\varepsilon_\ell}^k{:}(t,\theta_h\omega)={:}Z_{\varepsilon_\ell}^k{:}(t+h,\omega)\) and \([-n+h,n+h]\subset[-N,N]\), we have
\[
  \bigl\|{:}Z_{\varepsilon_\ell}^k{:}(\cdot,\theta_h\omega) - {:}Z_{\varepsilon_{\ell'}}^k{:}(\cdot,\theta_h\omega)\bigr\|_{C([-n,n];\cC^{-1/m})}
  \le \bigl\|{:}Z_{\varepsilon_\ell}^k{:}(\cdot,\omega) - {:}Z_{\varepsilon_{\ell'}}^k{:}(\cdot,\omega)\bigr\|_{C([-N,N];\cC^{-1/m})} \longrightarrow 0
\]
as \(\ell,\ell'\to\infty\). Hence \(\theta_h\omega\in\Omega_*\) for all \(h\in\R\).

Finally, for \(\omega\in\Omega_*\) and \(k\in\{1,2,3\}\), define \({:}Z^k{:}(t,\omega):=\lim_{\ell\to\infty}{:}Z_{\varepsilon_\ell}^k{:}(t,\omega)\) (which lies in \(C(\R;\cC^{-\kappa})\) for every \(\kappa>0\) by embedding \eqref{eq:prelim-smooth-embed}, with \(Z(t,\omega)\) having zero spatial mean because each \(Z_{\varepsilon_\ell}\) has zero mean), and set \({:}Z^k{:}(t,\omega):=0\) for \(\omega\in\Omega\setminus\Omega_*\). Passing to the limit \(\ell\to\infty\) in \({:}Z_{\varepsilon_\ell}^k{:}(t,\theta_h\omega)={:}Z_{\varepsilon_\ell}^k{:}(t+h,\omega)\) establishes \eqref{eq:stationary-shift-covariance}.
\end{proof}

Throughout the remainder of the paper, we fix this deterministic sequence \((\varepsilon_N)_{N\ge 1}\) (relabeling \(\varepsilon_\ell\) as \(\varepsilon_N\)), so that on \(\Omega_*\) the smooth mollified Wick triples \(\uZ_{(N)}:=(Z_{\varepsilon_N},{:}Z_{\varepsilon_N}^2{:},{:}Z_{\varepsilon_N}^3{:})\) converge to \(\uZ(\cdot,\omega)\) in \(C(I;\cC^{-\kappa})^3\) on every compact interval \(I\subset\R\) and for every \(\kappa>0\).

\section{Pathwise Well-Posedness and the Random Dynamical System}\label{sec:rds}

In this section we study the Cauchy problem for \eqref{eq:intro-spde} initialized at an arbitrary time \(r\in\R\) and state \(\phi_0\in H^{-1}_0(\T^2)\), construct pathwise energy solutions on \(\Omega_*\), and verify that they generate a continuous cocycle. For a fixed realization \(\omega\in\Omega_*\), the \(H^{-1}_0\) energy-compactness scheme follows \cite[Section~4]{RYZ}; we therefore streamline the overlapping Galerkin and uniqueness arguments and focus on the ingredients required for our RDS framework: explicit dissipation bounds without initial time singularities for general \((a,b,\lambda)\), locally Lipschitz dependence in \(H^{-1}_0(\T^2)\), joint measurability and cocycle identities, and consistency with the non-stationary decomposition of \cite{RYZ}.

\subsection{The shifted equation and a priori \texorpdfstring{\(H^{-1}\)}{H\^{}\{-1\}} energy inequality}

Fix \(\omega\in\Omega_*\) from Lemma~\ref{lem:stationary-wick}, an initial time \(r\in\R\), a terminal time \(T>r\), and an initial condition \(\phi(r)=\phi_0\in H^{-1}_0(\T^2)\). Setting \(I:=[r,T]\), we decompose \(\phi(t)=Y(t)+Z(t,\omega)\), so that \(Y(r)=\phi_0-Z(r,\omega)\in H^{-1}_0(\T^2)\) has zero spatial mean. Expanding the Wick powers \({:}(Y+Z)^3{:}\) and \({:}(Y+Z)^2{:}\) with respect to the stationary covariance \((-\Delta)^{-1}\) yields the shifted PDE for the remainder \(Y\):
\begin{equation}\label{eq:shifted-pde}
  \partial_t Y
  = -\frac{1}{2}\Delta^2 Y
    +\frac{1}{2}\Delta\Bigl(Y^3 - a Y^2 - b Y + \Psi(Y,\uZ) + \lambda\Bigr),
  \qquad Y(r) = \phi_0 - Z(r,\omega),
\end{equation}
where \(\uZ=(Z,{:}Z^2{:},{:}Z^3{:})\) is the stationary Wick triple from Lemma~\ref{lem:stationary-wick}, and \(\Psi(Y,\uZ)\) collects the stochastic Wick interactions:
\begin{equation}\label{eq:Psi-def}
  \Psi(Y,\uZ)
  := 3Y^2 Z + 3Y{:}Z^2{:} + {:}Z^3{:}
     - a\bigl(2Y Z + {:}Z^2{:}\bigr) - b Z.
\end{equation}

\begin{definition}[Pathwise energy solution]\label{def:energy-solution}
Let \(\omega\in\Omega_*\), \(I=[r,T]\) (\(r<T\)), and \(Y_r\in H^{-1}_0(\T^2)\). A function \(Y\) is called an \emph{energy solution} of \eqref{eq:shifted-pde} on \(I\) with initial datum \(Y(r)=Y_r\) if
\[
  Y \in C\bigl(I; H^{-1}_0(\T^2)\bigr) \cap L^2\bigl(I; H^1_0(\T^2)\bigr) \cap L^4(I\times\T^2),
\]
\(Y(r)=Y_r\), and for every test function \(\psi\in C^\infty(\T^2)\) and every \(t\in I\),
\begin{equation}\label{eq:weak-formulation}
\begin{aligned}
  \langle Y(t),\psi\rangle - \langle Y_r,\psi\rangle
  &= -\frac{1}{2}\int_r^t \langle Y(u),\Delta^2\psi\rangle\dd u\\
  &\quad +\frac{1}{2}\int_r^t \bigl\langle Y(u)^3 - a Y(u)^2 - b Y(u) + \Psi(Y(u),\uZ(u,\omega)) + \lambda,\, \Delta\psi\bigr\rangle\dd u.
\end{aligned}
\end{equation}
\end{definition}

Note that all integrals in \eqref{eq:weak-formulation} are well defined: for \(Y\in L^2(I;H^1_0)\cap L^4(I\times\T^2)\) and \(\kappa\in(0,1/8)\), we have \(Y,Y^2\in L^{4/3}(I;W^{1,1})\hookrightarrow L^{4/3}(I;\cB^\kappa_{1,1})\), so the pairings with \({:}Z^k{:}(u,\omega)\in\cC^{-\kappa}\) against \(\Delta\psi\in C^\infty(\T^2)\) are integrable by Lemma~\ref{lem:prelim-duality} and \eqref{eq:prelim-B11-interpolation}.

For any \(N\in\N\), let \(P_N\) denote the orthogonal Fourier projection onto the finite-dimensional mean-zero subspace \(H_N:=\operatorname{span}\{e_{k,+},e_{k,-} : k\in\Z^2_+,\,|k|\le N\}\subset C^\infty_0(\T^2)\), and let \(\uZ_{(N)}:=(Z_{\varepsilon_N},{:}Z_{\varepsilon_N}^2{:},{:}Z_{\varepsilon_N}^3{:})\) denote the smooth approximating Wick triple from Lemma~\ref{lem:stationary-wick}. Note that \(P_N\) is self-adjoint in \(L^2(\T^2)\) and commutes with \(\Delta\) and \((-\Delta)^{-1}\). Consider the spectral Galerkin approximation \(Y_N:I\to H_N\) solving the finite-dimensional ODE
\begin{equation}\label{eq:galerkin-ode}
  \partial_t Y_N
  = -\frac{1}{2}\Delta^2 Y_N
    +\frac{1}{2}\Delta P_N\Bigl(Y_N^3 - a Y_N^2 - b Y_N + \Psi(Y_N,\uZ_{(N)}) + \lambda\Bigr),
  \qquad Y_N(r) = P_N Y_r.
\end{equation}
We now derive the fundamental \(H^{-1}\) dissipative energy inequality for \eqref{eq:galerkin-ode} (and subsequently for energy solutions of \eqref{eq:shifted-pde}).

\begin{proposition}[Dissipative \(H^{-1}\) energy estimate]\label{prop:Hminus1-energy}
Fix \(\kappa\in(0,1/2)\). For any compact interval \(I=[r,R]\subset\R\), define for \(\uZ_{(N)}=(Z_{\varepsilon_N},{:}Z_{\varepsilon_N}^2{:},{:}Z_{\varepsilon_N}^3{:})\) (and analogously for \(\uZ(\cdot,\omega)\))
\begin{equation}\label{eq:M-I-def}
  M_I(\uZ_{(N)})
  := C\left(1 + \|\lambda\|_{H^1}^{4/3} + \sum_{k=1}^3 \|{:}Z_{\varepsilon_N}^k{:}\|_{C(I;\cC^{-\kappa})}^{\frac{4}{k-\kappa}}\right).
\end{equation}
There exist deterministic constants \(c,C>0\), depending only on \(a,b,\kappa\) and \(\T^2\), such that every Galerkin solution \(Y_N\) of \eqref{eq:galerkin-ode} satisfies, for all \(t\in I\),
\begin{equation}\label{eq:new-raw-energy}
  \frac{\dd}{\dd t}\|Y_N(t)\|_{H^{-1}}^2 + c\bigl(\|Y_N(t)\|_{H^1}^2 + \|Y_N(t)\|_{L^4}^4\bigr)
  \le M_I(\uZ_{(N)}).
\end{equation}
In particular, \(Y_N\) exists globally on \(I\) and satisfies
\begin{equation}\label{eq:finite-horizon-energy}
  \sup_{u\in I}\|Y_N(u)\|_{H^{-1}}^2 + c\int_r^R \bigl(\|Y_N(u)\|_{H^1}^2 + \|Y_N(u)\|_{L^4}^4\bigr)\dd u
  \le 2\|Y_N(r)\|_{H^{-1}}^2 + 2(R-r)M_I(\uZ_{(N)}).
\end{equation}
Moreover, the integrated form of \eqref{eq:new-raw-energy} on every subinterval \([s_1,s_2]\subset I\) (hence \eqref{eq:new-raw-energy} almost everywhere on \(I\)) and the bound \eqref{eq:finite-horizon-energy} also hold for every energy solution \(Y\) of \eqref{eq:shifted-pde}, with \(M_I(\omega):=M_I(\uZ(\cdot,\omega))\).
\end{proposition}

\begin{proof}
Testing \eqref{eq:galerkin-ode} against \(2(-\Delta)^{-1}Y_N\in H_N\) and using self-adjointness of \(P_N\) together with \(\|Y_N\|_{H^1}^2=\|\nabla Y_N\|_{L^2}^2\) gives the exact \(H^{-1}\) energy balance
\begin{equation}\label{eq:Hminus1-identity}
\begin{aligned}
  \frac{\dd}{\dd t}\|Y_N\|_{H^{-1}}^2 + \|Y_N\|_{H^1}^2 + \|Y_N\|_{L^4}^4
  &= -3\langle Z_{\varepsilon_N},Y_N^3\rangle - 3\langle {:}Z_{\varepsilon_N}^2{:},Y_N^2\rangle - \langle {:}Z_{\varepsilon_N}^3{:},Y_N\rangle\\
  &\quad + a\int_{\T^2}Y_N^3\dd x + 2a\langle Z_{\varepsilon_N},Y_N^2\rangle + a\langle {:}Z_{\varepsilon_N}^2{:},Y_N\rangle\\
  &\quad + b\|Y_N\|_{L^2}^2 + b\langle Z_{\varepsilon_N},Y_N\rangle - \langle\lambda,Y_N\rangle.
\end{aligned}
\end{equation}
Following the Besov-duality approach of \cite{MW} (cf.\ \cite[Theorem~4.1]{RYZ}), for \(k\in\{1,2,3\}\) and \(h\in\{1,2,3\}\) with \(k+h\le 4\), Lemma~\ref{lem:prelim-duality}, \eqref{eq:prelim-B11-interpolation}, and H\"older's inequality (\(\|Y_N^h\|_{L^1}\le C\|Y_N\|_{L^4}^h\) and \(\|\nabla(Y_N^h)\|_{L^1}\le C\|Y_N\|_{L^4}^{h-1}\|Y_N\|_{H^1}\)) yield
\[
  \bigl|\langle {:}Z_{\varepsilon_N}^k{:},Y_N^h\rangle\bigr|
  \le C\|{:}Z_{\varepsilon_N}^k{:}\|_{\cC^{-\kappa}}\Bigl(\|Y_N\|_{L^4}^h + \|Y_N\|_{L^4}^{h-\kappa}\|Y_N\|_{H^1}^\kappa\Bigr).
\]
For the full range \(\kappa\in(0,1/2)\), the leading terms \(h=4-k\) satisfy \(\frac{h-\kappa}{4}+\frac{\kappa}{2}=1-\frac{k-\kappa}{4}<1\), so the three-factor Young inequality with exponents \(\frac{4}{k-\kappa}\), \(\frac{4}{4-k-\kappa}\), and \(\frac{2}{\kappa}\) (and two-factor Young for the first term, noting \(\frac{4}{k}<\frac{4}{k-\kappa}\)) bounds each pairing by \(\eta(\|Y_N\|_{L^4}^4+\|Y_N\|_{H^1}^2)+C_\eta(1+\|{:}Z_{\varepsilon_N}^k{:}\|_{\cC^{-\kappa}}^{4/(k-\kappa)})\) for any \(\eta>0\). The lower-order stochastic pairings (\(k+h\le 3\)) produce strictly smaller exponents on \(\|{:}Z_{\varepsilon_N}^k{:}\|_{\cC^{-\kappa}}\), while the deterministic terms satisfy \(|a\int_{\T^2}Y_N^3\dd x+b\|Y_N\|_{L^2}^2-\langle\lambda,Y_N\rangle|\le\eta\|Y_N\|_{L^4}^4+C_{\eta,a,b}(1+\|\lambda\|_{H^1}^{4/3})\). Taking \(\eta>0\) sufficiently small yields \eqref{eq:new-raw-energy}, which rules out finite-time blow-up on \(H_N\) and integrates directly to \eqref{eq:finite-horizon-energy}. The corresponding balance for energy solutions \(Y\) of \eqref{eq:shifted-pde} follows from Step~2 of Theorem~\ref{thm:cocycle} below.
\end{proof}

\subsection{Pathwise existence, uniqueness, and generation of the cocycle}

We now prove pathwise global well-posedness of the shifted equation \eqref{eq:shifted-pde} for every \(\omega\in\Omega_*\) and show that the reconstructed field \(\phi=Y+Z\) defines a continuous random dynamical system on \(H^{-1}_0(\T^2)\).

\begin{theorem}[Pathwise well-posedness and continuous cocycle]\label{thm:cocycle}
For every \(\omega\in\Omega_*\), \(r\in\R\), \(T>r\), and \(\phi_0\in H^{-1}_0(\T^2)\), the shifted equation \eqref{eq:shifted-pde} admits a unique energy solution \(Y\in C([r,T];H^{-1}_0)\cap L^2(r,T;H^1_0)\cap L^4((r,T)\times\T^2)\) in the sense of Definition~\ref{def:energy-solution}. Moreover, \(Y\) satisfies the energy estimate of Proposition~\ref{prop:Hminus1-energy}, and for any radius \(R_0>0\), there exists \(C=C([r,T],R_0,\omega)>0\) such that any two energy solutions \(Y,\widetilde{Y}\) on \([r,T]\) with \(\|Y(r)\|_{H^{-1}},\,\|\widetilde{Y}(r)\|_{H^{-1}}\le R_0\) satisfy
\begin{equation}\label{eq:lip-stability}
  \sup_{t\in[r,T]}\|Y(t)-\widetilde{Y}(t)\|_{H^{-1}} \le C\|Y(r)-\widetilde{Y}(r)\|_{H^{-1}}.
\end{equation}
Defining the two-parameter evolution map \(U(t,r;\omega)\phi_0 := Y(t)+Z(t,\omega)\) for \(r\le t\) on \(\Omega_*\) (and \(U(t,r;\omega)\phi_0:=\phi_0\) for \(\omega\in\Omega\setminus\Omega_*\)), and setting \(\varphi(t,\omega)\phi_0:=U(t,0;\omega)\phi_0\) for \(t\ge 0\), the map \(\varphi:[0,\infty)\times\Omega\times H^{-1}_0(\T^2)\to H^{-1}_0(\T^2)\) is a continuous random dynamical system over \((\Omega,\cF,\PP,(\theta_t)_{t\in\R})\). Simultaneously for all \(\omega\in\Omega_*\), \(r\in\R\), \(s,t\ge 0\), and \(\phi_0\in H^{-1}_0(\T^2)\), one has
\begin{equation}\label{eq:cocycle-and-pullback}
  \varphi(0,\theta_r\omega)\phi_0 = \phi_0, \quad
  \varphi(t+s,\theta_r\omega)\phi_0 = \varphi(t,\theta_{r+s}\omega)\bigl(\varphi(s,\theta_r\omega)\phi_0\bigr), \quad
  \varphi(t,\theta_{-t}\omega)\phi_0 = U(0,-t;\omega)\phi_0.
\end{equation}
\end{theorem}

\begin{proof}
Fix \(\omega\in\Omega_*\), \(I=[r,T]\) (\(r<T\)), and \(\kappa\in(0,1/8)\). We structure the proof into four steps: Galerkin compactness and existence, the energy identity and strong \(H^{-1}_0\)-continuity, uniqueness and locally Lipschitz continuous dependence, and finally measurability and the cocycle identities.

\emph{Step 1.} We first construct a weak limit of the spectral Galerkin approximations via compactness, following \cite[Lemma~4.2 and Theorem~4.3]{RYZ}. Given \(\phi_0\in H^{-1}_0(\T^2)\), set \(Y_r:=\phi_0-Z(r,\omega)\) and let \(Y_N\in C^1(I;H_N)\) solve \eqref{eq:galerkin-ode} with \(Y_N(r)=P_N Y_r\). Since \(\uZ_{(N)}\to\uZ(\cdot,\omega)\) in \(C(I;\cC^{-\kappa})^3\) by Lemma~\ref{lem:stationary-wick}, Proposition~\ref{prop:Hminus1-energy} yields
\begin{equation}\label{eq:galerkin-uniform-apriori}
  \sup_{N\ge 1}\Bigl(\|Y_N\|_{C(I;H^{-1}_0)} + \|Y_N\|_{L^2(I;H^1_0)} + \|Y_N\|_{L^4(I\times\T^2)}\Bigr) < \infty.
\end{equation}
Pairing \eqref{eq:galerkin-ode} with \(\psi\in H^5_0(\T^2)\), using \(H^3(\T^2)\hookrightarrow W^{1,\infty}(\T^2)\) (so \(\|P_N\Delta\psi\|_{W^{1,\infty}}\le C\|\psi\|_{H^5}\)), Besov duality \eqref{eq:prelim-duality}, and \eqref{eq:prelim-B11-interpolation} with \(\|Y_N^2\|_{W^{1,1}}\le C(\|Y_N\|_{L^4}^2+\|Y_N\|_{L^4}\|Y_N\|_{H^1})\in L^{4/3}(I)\), we obtain
\begin{equation}\label{eq:time-deriv-bound}
  \sup_{N\ge 1}\|\partial_t Y_N\|_{L^{4/3}(I;H^{-5}_0)} < \infty.
\end{equation}
By the Aubin--Lions lemma (\(H^1_0\Subset L^2_0\hookrightarrow H^{-5}_0\)), a subsequence \(Y_N\) converges weak-\(*\) in \(L^\infty(I;H^{-1}_0)\), weakly in \(L^2(I;H^1_0)\) and \(L^4(I\times\T^2)\), and strongly in \(L^2(I\times\T^2)\) (hence \(Y_N^3\rightharpoonup Y^3\) weakly in \(L^{4/3}(I\times\T^2)\)). Moreover, since \(Y_N^2\to Y^2\) strongly in \(L^1(I\times\T^2)\) while \(\|\nabla(Y_N^2)\|_{L^1(I\times\T^2)}\) is uniformly bounded by \(2\|Y_N\|_{L^2(I;L^2)}\|Y_N\|_{L^2(I;H^1)}\), \eqref{eq:prelim-B11-interpolation} and H\"older's inequality in time imply \(Y_N^2\to Y^2\) (and similarly \(Y_N\to Y\)) strongly in \(L^1(I;\cB^\kappa_{1,1})\). Combined with \(\uZ_{(N)}\to\uZ(\cdot,\omega)\) in \(C(I;\cC^{-\kappa})^3\), this passes \eqref{eq:galerkin-ode} to the weak formulation \eqref{eq:weak-formulation}, with \(Y\) weakly continuous in \(H^{-1}_0(\T^2)\). Indeed, \eqref{eq:time-deriv-bound} gives equicontinuity of every Fourier coordinate on \(I\), so diagonal extraction together with \eqref{eq:galerkin-uniform-apriori} yields weak convergence in \(H^{-1}_0(\T^2)\) at every time along a common subsequence.

\emph{Step 2.} We next verify the \(H^{-1}\) energy identity and strong time continuity in \(H^{-1}_0(\T^2)\). To establish Proposition~\ref{prop:Hminus1-energy} for arbitrary \(\kappa\in(0,1/2)\), note that \(\uZ\in C(I;\cC^{-\kappa})^3\) by Lemma~\ref{lem:stationary-wick}. Applying \eqref{eq:weak-formulation} to the Littlewood--Paley truncation \(S_L\psi\) (\(L\ge 1\)) and pairing \(\partial_t(S_L Y)\in L^{4/3}(I;C^\infty_0(\T^2))\) with \(2(-\Delta)^{-1}S_L Y\) over any \([s_1,s_2]\subset I\) yields
\begin{align*}
  \|S_L Y(s_2)\|_{H^{-1}}^2 - \|S_L Y(s_1)\|_{H^{-1}}^2
  &+ \int_{s_1}^{s_2}\bigl(\|S_L Y\|_{H^1}^2 + \langle Y^3, S_L^2 Y\rangle\bigr)\dd u\\
  &= -\int_{s_1}^{s_2}\bigl\langle -a Y^2 - b Y + \Psi(Y,\uZ) + \lambda,\, S_L^2 Y\bigr\rangle\dd u.
\end{align*}
As \(L\to\infty\), \(S_L Y\to Y\) in \(L^2(I;H^1_0)\cap L^4(I\times\T^2)\) and \(\|S_L Y(s_i)\|_{H^{-1}}\to\|Y(s_i)\|_{H^{-1}}\). For each stochastic pairing \(\langle {:}Z^k{:}, Y^h S_L^2 Y\rangle\) (\(0\le h\le 2\)), \eqref{eq:prelim-B11-interpolation} gives \(\|Y^h S_L^2 Y\|_{\cB^\kappa_{1,1}}\le C(\|Y\|_{L^4}^{h+1}+\|Y\|_{L^4}^{h+1-\kappa}\|Y\|_{H^1}^\kappa)\in L^1(I)\) uniformly in \(L\) (since \((h+1-\kappa)/4+\kappa/2=(h+1+\kappa)/4<1\) for \(\kappa<1/2\)), while \(S_L^2 Y\to Y\) in \(H^1\cap L^4\) gives \(Y^h S_L^2 Y\to Y^{h+1}\) in \(W^{1,1}\) for almost every time. Dominated convergence therefore passes the identity to the limit. Thus \(t\mapsto\|Y(t)\|_{H^{-1}}^2\) is absolutely continuous and satisfies \eqref{eq:new-raw-energy} almost everywhere; together with weak continuity in \(H^{-1}_0(\T^2)\), this yields strong continuity \(Y\in C(I;H^{-1}_0(\T^2))\).

\emph{Step 3.} We now establish uniqueness and locally Lipschitz continuous dependence \eqref{eq:lip-stability}, sharpening \cite[Theorem~4.4]{RYZ}. Let \(Y,\widetilde{Y}\) be two energy solutions on \(I=[r,T]\) for the same \(\omega\in\Omega_*\) and put \(w:=Y-\widetilde{Y}\). Repeating the \(S_L\)-truncation of Step~2 for the difference equation gives, almost everywhere on \(I\),
\begin{equation}\label{eq:diff-test-identity}
\begin{aligned}
  \frac{\dd}{\dd t}\|w\|_{H^{-1}}^2 + \|w\|_{H^1}^2
  &+ \int_{\T^2}w^2\bigl[Y^2+Y\widetilde{Y}+\widetilde{Y}^2-a(Y+\widetilde{Y})-b\bigr]\dd x\\
  &= -3\bigl\langle Z, (Y+\widetilde{Y})w^2\bigr\rangle - \bigl\langle 3{:}Z^2{:}-2a Z, w^2\bigr\rangle.
\end{aligned}
\end{equation}
Completing the square gives \(Y^2+Y\widetilde{Y}+\widetilde{Y}^2-a(Y+\widetilde{Y})-b\ge -(a^2/2+|b|)\), so the deterministic integral on the left-hand side is bounded below by \(-\frac{1}{8}\|w\|_{H^1}^2-C_{a,b}\|w\|_{H^{-1}}^2\) via \(\|w\|_{L^2}^2\le\|w\|_{H^1}\|w\|_{H^{-1}}\). Setting \(M:=\|\uZ(\cdot,\omega)\|_{C(I;\cC^{-\kappa})}\) and \(f\in\{1,Y+\widetilde{Y}\}\), the embeddings \(H^{1/4}\hookrightarrow L^{8/3}\) and \(H^{1/2}\hookrightarrow L^4\) with \(H^{-1}_0\)--\(H^1_0\) interpolation yield
\begin{align*}
  \|fw^2\|_{L^1} &\le C\|f\|_{L^4}\|w\|_{H^{-1}}^{3/4}\|w\|_{H^1}^{5/4},\\
  \|\nabla(fw^2)\|_{L^1} &\le C\|f\|_{H^1}\|w\|_{H^{-1}}^{1/2}\|w\|_{H^1}^{3/2} + C\|f\|_{L^4}\|w\|_{H^{-1}}^{1/4}\|w\|_{H^1}^{7/4}.
\end{align*}
Inserting these into \eqref{eq:prelim-B11-interpolation} gives three terms in \(M\|fw^2\|_{\cB^\kappa_{1,1}}\) with \(\|w\|_{H^1}\)-exponents \(\frac{5}{4}\), \(\frac{5+\kappa}{4}\), and \(\frac{5+2\kappa}{4}\) (all strictly below \(2\)). Applying Young's inequality to absorb \(\|w\|_{H^1}^2\) into \(\eta\|w\|_{H^1}^2\)---noting for the middle term that \(\kappa\in(0,1/8)\) ensures \(\frac{1}{4}\cdot\frac{8(1-\kappa)}{3-\kappa}+\frac{1}{2}\cdot\frac{8\kappa}{3-\kappa}=\frac{2+2\kappa}{3-\kappa}<1\), while \(\frac{8}{3-2\kappa}<4\) for the third---yields, for every \(\eta>0\),
\begin{equation}\label{eq:diff-rough-key}
  M\|fw^2\|_{\cB^\kappa_{1,1}}
  \le \eta\|w\|_{H^1}^2 + C_{\eta,M}\bigl(1 + \|f\|_{L^4}^4 + \|f\|_{H^1}^2\bigr)\|w\|_{H^{-1}}^2.
\end{equation}
Substituting \eqref{eq:diff-rough-key} into \eqref{eq:diff-test-identity} with \(\eta>0\) small enough gives
\[
  \frac{\dd}{\dd t}\|w(t)\|_{H^{-1}}^2
  \le C_{a,b,M}\Bigl(1 + \|Y(t)\|_{L^4}^4 + \|\widetilde{Y}(t)\|_{L^4}^4 + \|Y(t)\|_{H^1}^2 + \|\widetilde{Y}(t)\|_{H^1}^2\Bigr)\|w(t)\|_{H^{-1}}^2,
\]
whose Gronwall factor is controlled uniformly on \(\|Y(r)\|_{H^{-1}},\|\widetilde{Y}(r)\|_{H^{-1}}\le R_0\) by Proposition~\ref{prop:Hminus1-energy}, proving \eqref{eq:lip-stability} and uniqueness.

\emph{Step 4.} Finally, we verify measurability, joint continuity, and the cocycle identities. For \(\omega\in\Omega_*\), \(r\le t\), and \(\phi_0\in H^{-1}_0\), set \(U(t,r;\omega)\phi_0 := Y(t)+Z(t,\omega)\), where \(Y\) is the unique energy solution of \eqref{eq:shifted-pde} with \(Y(r)=\phi_0-Z(r,\omega)\). At \(r=0\), each Galerkin solution \(Y_N(t;\omega,\phi_0)\) solves a smooth ODE with measurable coefficients, so \((t,\omega,\phi_0)\mapsto Y_N(t;\omega,\phi_0)\in H^{-1}_0\) is jointly measurable. For each fixed \((\omega,\phi_0)\in\Omega_*\times H^{-1}_0\), uniqueness of the limit \(Y\) implies that the \emph{entire} sequence \(Y_N(\cdot;\omega,\phi_0)\) (not merely a subsequence) converges weakly in \(H^{-1}_0\) at every \(t\ge 0\), that is, \(\langle Y_N(t;\omega,\phi_0),e_{k,\sigma}\rangle\to\langle Y(t;\omega,\phi_0),e_{k,\sigma}\rangle\) for every basis element \(e_{k,\sigma}\). Since \(H^{-1}_0\) is separable, its Borel \(\sigma\)-field is generated by these coordinate projections (Pettis' measurability theorem), and adding the measurable process \(Z(t,\omega)\) (while setting \(\varphi(t,\omega)\phi_0:=\phi_0\) on the Borel set \(\Omega\setminus\Omega_*\)) shows that \(\varphi(t,\omega)\phi_0:=U(t,0;\omega)\phi_0\) is \((\mathcal{B}([0,\infty))\otimes\cF\otimes\mathcal{B}(H^{-1}_0),\mathcal{B}(H^{-1}_0))\)-measurable.

For each fixed \(\omega\in\Omega_*\) (and trivially for \(\omega\in\Omega\setminus\Omega_*\)), joint continuity of \((t,\phi_0)\mapsto\varphi(t,\omega)\phi_0\) on \([0,\infty)\times H^{-1}_0\) follows directly from strong time continuity \(t\mapsto\varphi(t,\omega)\phi_0\in C([0,T];H^{-1}_0)\) combined with the uniform Lipschitz stability bound \eqref{eq:lip-stability} on bounded balls of \(H^{-1}_0\).

Finally, let \(\omega\in\Omega_*\). If \(r\le u\le t\), restricting the energy solution \(Y\) on \([r,t]\) to the subinterval \([u,t]\) produces an energy solution of \eqref{eq:shifted-pde} on \([u,t]\) with initial condition \(Y(u)=U(u,r;\omega)\phi_0-Z(u,\omega)\); pathwise uniqueness therefore yields the evolution property
\[
  U(t,u;\omega)\bigl(U(u,r;\omega)\phi_0\bigr) = U(t,r;\omega)\phi_0, \qquad r\le u\le t.
\]
Next, for any shift \(h\in\R\) and \(r\le t\), let \(Y\) solve \eqref{eq:shifted-pde} on \([r+h,t+h]\) for \(\omega\) with \(Y(r+h)=\phi_0-Z(r+h,\omega)\). By the shift covariance \eqref{eq:stationary-shift-covariance} of Lemma~\ref{lem:stationary-wick}, \(\uZ(\tau+h,\omega)=\uZ(\tau,\theta_h\omega)\) for all \(\tau\in[r,t]\), so \(\tau\mapsto Y(\tau+h)\) solves \eqref{eq:shifted-pde} on \([r,t]\) for the shifted sample path \(\theta_h\omega\in\Omega_*\) with initial datum \(\phi_0-Z(r,\theta_h\omega)\). Pathwise uniqueness gives
\[
  U(t+h,r+h;\omega)\phi_0 = U(t,r;\theta_h\omega)\phi_0, \qquad h\in\R,\ r\le t.
\]
Combining these two identities for \(s,t\ge 0\) and \(r\in\R\) (noting \(\theta_r\omega\in\Omega_*\)), we obtain
\begin{align*}
  \varphi(t+s,\theta_r\omega)\phi_0
  &= U(t+s,0;\theta_r\omega)\phi_0
   = U(t+s,s;\theta_r\omega)\bigl(U(s,0;\theta_r\omega)\phi_0\bigr)\\
  &= U(t,0;\theta_{r+s}\omega)\bigl(\varphi(s,\theta_r\omega)\phi_0\bigr)
   = \varphi(t,\theta_{r+s}\omega)\bigl(\varphi(s,\theta_r\omega)\phi_0\bigr),
\end{align*}
and setting \(r=0\), \(h=-t\) in \(U(0,-t;\omega)\phi_0=U(t,0;\theta_{-t}\omega)\phi_0=\varphi(t,\theta_{-t}\omega)\phi_0\) gives the pullback relation in \eqref{eq:cocycle-and-pullback}.
\end{proof}

\subsection{Comparison with the non-stationary decomposition}

In \cite{RYZ}, R\"ockner, Yang, and Zhu studied the Cauchy problem on \([0,T]\) by subtracting the stochastic convolution \(Z_{0,t}=\int_0^t T_{t-u}\operatorname{div}\dd W_u\) started from zero in \eqref{eq:zero-initial-Z}. Before turning to the long-time analysis, we record how the cocycle \(\varphi(t,\omega)\phi_0\) constructed in Theorem~\ref{thm:cocycle} relates to the non-stationary decomposition \(\phi(t) = \widetilde{Y}(t) + Z_{0,t}\). Even under this decomposition, equation \eqref{eq:intro-spde} retains the fixed stationary counterterm \(c_\varepsilon\); re-expressing the Wick powers of \(Z_{0,t}\) with respect to their own time-dependent variance \(c_\varepsilon(t)\) introduces a logarithmic linear drift into the remainder equation. Specifically, writing \(\uZ_{0,t}:=(Z_{0,t},{:}Z_{0,t}^2{:}_t,{:}Z_{0,t}^3{:}_t)\) for the Wick triple renormalized with respect to \(c_\varepsilon(t)\), the remainder equation with stationary Wick renormalization reads
\begin{equation}\label{eq:zero-start-remainder}
  \partial_t \widetilde{Y}
  = -\frac{1}{2}\Delta^2 \widetilde{Y}
    + \frac{1}{2}\Delta\bigl(\widetilde{Y}^3 - a \widetilde{Y}^2 - b \widetilde{Y} + \Psi(\widetilde{Y},\uZ_{0,t}) + \lambda\bigr)
    - \frac{3}{2}\mathfrak{c}(t)\Delta(\widetilde{Y}+Z_{0,t}),
  \qquad \widetilde{Y}(0)=\phi_0,
\end{equation}
understood in the weak energy sense of Definition~\ref{def:energy-solution}.
Now we show the consistency with the non-stationary decomposition.

\begin{proposition}\label{prop:zero-initial-comparison}
Fix \(T\in(0,\infty)\). For almost every \(\omega\in\Omega\) and every initial state \(\phi_0\in H^{-1}_0(\T^2)\), let \(\phi(t):=\varphi(t,\omega)\phi_0\) (\(t\in[0,T]\)). Then \(\widetilde{Y}(t):=\phi(t)-Z_{0,t}\) belongs to \(C([0,T];H^{-1}_0)\cap L^2(0,T;H^1_0)\cap L^4((0,T)\times\T^2)\) with \(\widetilde{Y}(0)=\phi_0\), and represents the unique energy solution of \eqref{eq:zero-start-remainder}. Moreover, there exists an almost surely finite random variable \(C_{T,\omega}>0\), independent of \(\phi_0\), such that
\begin{equation}\label{eq:zero-initial-apriori}
  \sup_{0\le t\le T}\|\phi(t)-Z_{0,t}\|_{H^{-1}}^2
  + \int_0^T\bigl(\|\phi(t)-Z_{0,t}\|_{H^1}^2 + \|\phi(t)-Z_{0,t}\|_{L^4}^4\bigr)\dd t
  \le C_{T,\omega}\bigl(1 + \|\phi_0\|_{H^{-1}}^2\bigr).
\end{equation}
\end{proposition}

\begin{proof}
Splitting \(Z(t)=T_t Z(0)+Z_{0,t}\) as in \eqref{eq:new-stationary-split} with \(r=0\), we see that \(\widetilde{Y}(t)=\phi(t)-Z_{0,t}=Y(t)+T_t Z(0)\) satisfies \(\widetilde{Y}(0)=Y(0)+Z(0)=\phi_0\). Let \(\phi_\varepsilon\) solve \eqref{eq:intro-spde} with initial state \(\rho_\varepsilon*\phi_0\), noise \(\rho_\varepsilon*\xi\), and stationary Wick polynomials \(H_k(\phi_\varepsilon;c_\varepsilon)\). Converting from the time-dependent Hermite polynomials \({:}\phi_\varepsilon^k(t){:}_t = H_k(\phi_\varepsilon(t); c_\varepsilon(t))\) to the stationary Wick polynomials \(H_k(\phi_\varepsilon(t); c_\varepsilon)\) introduces inside \(\frac{1}{2}\Delta(\cdots)\) the correction
\[
  \bigl(\phi_\varepsilon^3 - 3c_\varepsilon\phi_\varepsilon\bigr) - a\bigl(\phi_\varepsilon^2 - c_\varepsilon\bigr)
  - \Bigl[\bigl(\phi_\varepsilon^3 - 3c_\varepsilon(t)\phi_\varepsilon\bigr) - a\bigl(\phi_\varepsilon^2 - c_\varepsilon(t)\bigr)\Bigr]
  = \bigl(c_\varepsilon - c_\varepsilon(t)\bigr)\bigl(a - 3\phi_\varepsilon\bigr).
\]
The spatial constant \(a(c_\varepsilon-c_\varepsilon(t))\) vanishes under \(\Delta\), leaving only the linear drift \(-\frac{3}{2}(c_\varepsilon-c_\varepsilon(t))\Delta\phi_\varepsilon\). Writing \(\widetilde{Y}_\varepsilon(t):=\phi_\varepsilon(t)-Z_{0,t,\varepsilon}\), testing the regularized equation for \(\widetilde{Y}_\varepsilon\) against \(2(-\Delta)^{-1}\widetilde{Y}_\varepsilon\) produces the same pairings with the bounded time-dependent Wick powers \({:}Z_{0,t,\varepsilon}^k{:}_t\) (\(k=1,2,3\)) controlled by \eqref{eq:RYZ-Wick-regularity} and Proposition~\ref{prop:Hminus1-energy}, plus one additional term coming from \(-\frac{3}{2}(c_\varepsilon-c_\varepsilon(t))\Delta(\widetilde{Y}_\varepsilon+Z_{0,t,\varepsilon})\), namely
\[
  3\bigl(c_\varepsilon - c_\varepsilon(t)\bigr)\bigl(\|\widetilde{Y}_\varepsilon\|_{L^2}^2 + \langle Z_{0,t,\varepsilon}, \widetilde{Y}_\varepsilon\rangle\bigr).
\]
For \(\kappa\in(0,1/8)\), using \(\|\widetilde{Y}_\varepsilon\|_{L^2}^2\le\|\widetilde{Y}_\varepsilon\|_{L^4}^2|\T^2|^{1/2}\), Besov duality with \(H^1(\T^2)\hookrightarrow\cB^\kappa_{1,1}(\T^2)\), Young's inequality, and the uniform logarithmic bound \eqref{eq:fixed-Wick-variance}, this extra contribution is bounded by
\[
  \eta\bigl(\|\widetilde{Y}_\varepsilon\|_{L^4}^4 + \|\widetilde{Y}_\varepsilon\|_{H^1}^2\bigr)
  + C_\eta\bigl(1 + \log_+(1/t)\bigr)^2\bigl(1 + \|Z_{0,t,\varepsilon}\|_{\cC^{-\kappa}}^2\bigr).
\]
Passing to a deterministic subsequence \(\varepsilon\downarrow 0\) along which \({:}Z_{0,\cdot,\varepsilon}^k{:}_t\) converges almost surely in \(C([0,T];\cC^{-\kappa})\), we note that \((1+\log_+(1/t))^2\in L^1(0,T)\), while \(c_\varepsilon-c_\varepsilon(t)\to\mathfrak{c}(t)\) in \(L^q(0,T)\) for every \(q\in[1,\infty)\) by \eqref{eq:fixed-Wick-variance} and dominated convergence. Similarly, in the \(H^{-1}\) difference estimate for two solutions \(\widetilde{Y}_1,\widetilde{Y}_2\) with \(w:=\widetilde{Y}_1-\widetilde{Y}_2\), the logarithmic drift \(-\frac{3}{2}\mathfrak{c}(t)\Delta w\) contributes
\[
  3\mathfrak{c}(t)\|w\|_{L^2}^2
  \le 3\mathfrak{c}(t)\|w\|_{H^{-1}}\|w\|_{H^1}
  \le \eta\|w\|_{H^1}^2 + C_\eta\bigl(1+\log_+(1/t)\bigr)^2\|w\|_{H^{-1}}^2,
\]
whose Gronwall factor \((1+\log_+(1/t))^2\) is integrable on \([0,T]\). In the Galerkin scheme of Theorem~\ref{thm:cocycle}, the extra linear term passes to the limit against smooth test functions by strong \(L^2(0,T;L^2)\) convergence of the remainders and \(L^2(0,T)\) convergence of \(c_\varepsilon-c_\varepsilon(t)\to\mathfrak{c}(t)\), while the difference estimate above yields uniqueness of the energy solution to \eqref{eq:zero-start-remainder}. To identify \(\widetilde{Y}(t)=Y(t)+T_t Z(0)\) with this unique solution, fix \(\delta\in(0,1/8)\) so that \(Z(0)\in\cC^{-\delta}_0\cap H^{-2\delta}_0\) almost surely; biharmonic smoothing gives \(\|T_t Z(0)\|_{H^1}\le C_T t^{-(1+2\delta)/4}\|Z(0)\|_{H^{-2\delta}}\) and \(\|T_t Z(0)\|_{L^4}\le C_T t^{-\delta/2}\|Z(0)\|_{\cC^{-\delta}}\) for \(t\in(0,T]\), whence \(T_\cdot Z(0)\) belongs to the energy class on \([0,T]\). Applying the fixed-variance Hermite binomial formula to \(Z(t)=Z_{0,t}+T_t Z(0)\) verifies \eqref{eq:zero-start-remainder} on intervals bounded away from \(0\), and the energy bounds together with \eqref{eq:fixed-Wick-variance} extend the weak formulation to \(t=0\). Combining \eqref{eq:finite-horizon-energy} for \(Y(0)=\phi_0-Z(0)\) with these bounds on \(T_\cdot Z(0)\) yields \eqref{eq:zero-initial-apriori} with a random constant \(C_{T,\omega}\) independent of \(\phi_0\).
\end{proof}

\section{Construction of the Random Pullback Attractor}\label{sec:attractor}

In this section we apply the compact absorption criterion of Subsection~\ref{subsec:rds-criterion} to the continuous cocycle constructed in Theorem~\ref{thm:cocycle}: we first derive an initial-data-independent ``coming down from infinity'' bound in \(H^{-1}_0(\T^2)\), and then prove compact absorption directly via Fatou's lemma and the continuity of the flow, establishing Theorem~\ref{thm:random-attractor}.

\subsection{Coming down from infinity and pullback absorption in \texorpdfstring{\(H^{-1}_0\)}{H\_0\^{}\{-1\}}}

Because Proposition~\ref{prop:Hminus1-energy} retains the quartic dissipation \(\|Y\|_{L^4}^4\), we can close a superlinear differential inequality for \(\|Y(t)\|_{H^{-1}}^2\) and obtain pullback bounds at time \(0\) that are completely independent of the initial condition \(\phi_0\in H^{-1}_0\) at \(-t\).

\begin{proposition}\label{prop:pullback-absorption}
Fix \(\kappa\in(0,1/8)\) and let \(\omega\in\Omega_*\). There exists a deterministic constant \(c_0>0\), depending only on \(a,b,\kappa\) and \(\T^2\), such that for every compact interval \(I=[r,R]\subset\R\) and every energy solution \(Y\) of \eqref{eq:shifted-pde} on \(I\), one has
\begin{equation}\label{eq:new-coming-down}
  \|Y(u)\|_{H^{-1}}^2 \le \sqrt{\frac{2M_I(\omega)}{c_0}} \vee \frac{2}{c_0(u-r)},
  \qquad r < u \le R,
\end{equation}
where \(M_I(\omega)=M_I(\uZ(\cdot,\omega))\) is defined in \eqref{eq:M-I-def}. In particular, for every pullback starting time \(-t\) with \(t\ge 3\) and every initial state \(\phi_0\in H^{-1}_0(\T^2)\), the remainder \(Y(u):=U(u,-t;\omega)\phi_0-Z(u,\omega)\) satisfies
\begin{align}
  \|Y(-2)\|_{H^{-1}}^2 &\le \frac{2}{c_0} \vee \sqrt{\frac{2M_{[-3,0]}(\omega)}{c_0}}, \notag\\
  \sup_{-2\le u\le 0}\|Y(u)\|_{H^{-1}}^2 + c\int_{-2}^0 \bigl(\|Y(u)\|_{H^1}^2 + \|Y(u)\|_{L^4}^4\bigr)\dd u
  &\le 2\left(\frac{2}{c_0} \vee \sqrt{\frac{2M_{[-3,0]}(\omega)}{c_0}}\right) + 4M_{[-3,0]}(\omega),
  \label{eq:new-absorption}
\end{align}
uniformly over all \(t\ge 3\) and all \(\phi_0\in H^{-1}_0(\T^2)\).
\end{proposition}

\begin{proof}
For any mean-zero function \(Y\in L^4(\T^2)\), we have \(\|Y\|_{H^{-1}}\le\|Y\|_{L^2}\le |\T^2|^{1/4}\|Y\|_{L^4} = (2\pi)^{1/2}\|Y\|_{L^4}\), so \(\|Y\|_{L^4}^4 \ge (2\pi)^{-2}\|Y\|_{H^{-1}}^4\). Setting \(c_0:=c/(2\pi)^2>0\) and \(q(\tau):=\|Y(\tau)\|_{H^{-1}}^2\), the differential energy inequality \eqref{eq:new-raw-energy} implies that the absolutely continuous function \(q:I\to[0,\infty)\) satisfies
\begin{equation}\label{eq:riccati-ode}
  q'(\tau) + c_0 q(\tau)^2 \le M_I(\omega) \qquad \text{for almost every } \tau\in I.
\end{equation}

Set \(L:=\sqrt{2M_I(\omega)/c_0}>0\) (note \(M_I(\omega)\ge C>0\)), fix \(u\in(r,R]\), and suppose that \(q(u)>L\); otherwise \eqref{eq:new-coming-down} already holds. Define
\[
  r_* := \inf\bigl\{s\in[r,u] : q(\tau)>L \text{ for all } \tau\in[s,u]\bigr\}.
\]
For almost every \(\tau\in[r_*,u]\), we have \(q(\tau)\ge L\), hence \(M_I(\omega)=\frac{1}{2}c_0 L^2\le \frac{1}{2}c_0 q(\tau)^2\), and \eqref{eq:riccati-ode} gives
\begin{equation}\label{eq:strict-decrease}
  q'(\tau) \le -\frac{c_0}{2}q(\tau)^2 < 0 \qquad \text{for almost every } \tau\in[r_*,u].
\end{equation}
If \(r_*>r\), continuity of \(q\) would imply \(q(r_*)=L\), and integrating \eqref{eq:strict-decrease} over \([r_*,u]\) would give \(q(u)\le q(r_*)=L\), contradicting \(q(u)>L\). Therefore \(r_*=r\), meaning that \(q(\tau)>L>0\) for all \(\tau\in(r,u]\) (and \(q(r)\ge L>0\) by continuity). Consequently, \(1/q\) is absolutely continuous on \([r,u]\), and dividing \eqref{eq:strict-decrease} by \(q(\tau)^2\) yields \((1/q)'(\tau)=-q'(\tau)/q(\tau)^2\ge c_0/2\) almost everywhere on \([r,u]\). Integrating from \(r\) to \(u\) gives
\[
  \frac{1}{q(u)} \ge \frac{1}{q(u)} - \frac{1}{q(r)}
  = \int_r^u \left(\frac{1}{q}\right)'(\tau)\dd\tau \ge \frac{c_0}{2}(u-r),
\]
which rearranges to \(q(u)\le\frac{2}{c_0(u-r)}\) and proves \eqref{eq:new-coming-down}.

Now consider any solution initialized at time \(-t\le -3\) with state \(\phi_0\in H^{-1}_0\). Restricting \(Y\) to the fixed interval \(I=[-3,0]\subset[-t,0]\) and applying \eqref{eq:new-coming-down} with \(r=-3\) and \(u=-2\) (so \(u-r=1\)) gives the stated bound on \(\|Y(-2)\|_{H^{-1}}^2\), independent of \(\|Y(-3)\|_{H^{-1}}\), \(t\), and \(\phi_0\). Applying the finite-horizon bound \eqref{eq:finite-horizon-energy} on the subinterval \([-2,0]\) (of length \(2\), noting \(M_{[-2,0]}(\omega)\le M_{[-3,0]}(\omega)\)) immediately yields \eqref{eq:new-absorption}.
\end{proof}

\subsection{Compact absorption and proof of Theorem~\ref{thm:random-attractor}}

\begin{proof}[Proof of Theorem~\ref{thm:random-attractor}]
Theorem~\ref{thm:cocycle} already proves that \(\varphi\) is a continuous random dynamical system on \(H^{-1}_0(\T^2)\) over \((\Omega,\cF,\PP,(\theta_t)_{t\in\R})\) and establishes part~\textup{(i)} on the \(\theta\)-invariant Borel set \(\Omega_*\in\cF\) of full measure from Lemma~\ref{lem:stationary-wick}. Fix \(\omega\in\Omega_*\).

\emph{Step 1.} We first construct the nested family of compact absorbing sets \(K_\tau(\omega)\) via Fatou's lemma and flow continuity. For each \(\tau\ge 3\), define the closed subset of \(H^{-1}_0(\T^2)\) by
\[
  K_\tau(\omega) := \overline{U(0,-\tau;\omega)H^{-1}_0}^{\,H^{-1}_0}
  = \overline{\varphi(\tau,\theta_{-\tau}\omega)H^{-1}_0}^{\,H^{-1}_0}.
\]
For \(3\le\tau_1\le\tau_2\), the evolution identity
\[
  U(0,-\tau_2;\omega)H^{-1}_0
  = U(0,-\tau_1;\omega)\bigl(U(-\tau_1,-\tau_2;\omega)H^{-1}_0\bigr)
  \subset U(0,-\tau_1;\omega)H^{-1}_0
\]
shows that the family \((K_\tau(\omega))_{\tau\ge 3}\) is nested and decreasing: \(K_{\tau_2}(\omega)\subset K_{\tau_1}(\omega)\). In particular, \(K_3(\omega)\) contains the entire pullback image \(\varphi(t,\theta_{-t}\omega)H^{-1}_0\) for every \(t\ge 3\).

To prove that \(K_3(\omega)\) is compact in \(H^{-1}_0(\T^2)\), take an arbitrary sequence \((\phi_{0,j})_{j\ge 1}\subset H^{-1}_0(\T^2)\) and set \(Y_j(u):=U(u,-3;\omega)\phi_{0,j} - Z(u,\omega)\) for \(u\in[-3,0]\). By \eqref{eq:new-absorption} and Fatou's lemma,
\[
  \int_{-2}^{-1}\liminf_{j\to\infty}\|Y_j(u)\|_{H^1}^2\dd u
  \le \liminf_{j\to\infty}\int_{-2}^{-1}\|Y_j(u)\|_{H^1}^2\dd u
  < \infty.
\]
Hence there exists a single intermediate time \(r\in[-2,-1]\) at which \(\liminf_{j\to\infty}\|Y_j(r)\|_{H^1}<\infty\). Extracting a subsequence along which \((Y_j(r))\) is bounded in \(H^1_0(\T^2)\), the compact embedding \(H^1_0(\T^2)\hookrightarrow H^{-1}_0(\T^2)\) (Lemma~\ref{lem:prelim-embeddings}) yields a further subsequence converging strongly in \(H^{-1}_0(\T^2)\) to some \(\bar{Y}\in H^{-1}_0(\T^2)\). By the evolution property and continuity of \(U(0,r;\omega)\) on \(H^{-1}_0(\T^2)\) (Theorem~\ref{thm:cocycle}), we obtain along this subsequence
\[
  U(0,-3;\omega)\phi_{0,j}
  = U(0,r;\omega)\bigl(Y_j(r)+Z(r,\omega)\bigr)
  \longrightarrow U(0,r;\omega)\bigl(\bar{Y}+Z(r,\omega)\bigr)
  \qquad \text{in } H^{-1}_0(\T^2).
\]
Thus \(U(0,-3;\omega)H^{-1}_0\) is precompact in \(H^{-1}_0(\T^2)\), so \(K_3(\omega)\) is compact, and every \(K_\tau(\omega)\) (\(\tau\ge 3\)) is a nonempty closed (hence compact) subset of \(K_3(\omega)\).

\emph{Step 2.} We next define \(\cA(\omega)\) and verify its \(\cF\)-measurability. Set \(K_\tau(\omega):=\{0\}\) for \(\omega\in\Omega\setminus\Omega_*\), and define
\[
  \cA(\omega) := \begin{cases}
    \displaystyle\bigcap_{n=3}^\infty K_n(\omega) = \bigcap_{\tau\ge 3} K_\tau(\omega), & \omega\in\Omega_*,\\[8pt]
    \{0\}, & \omega\in\Omega\setminus\Omega_*.
  \end{cases}
\]
Because \((K_n(\omega))_{n\ge 3}\) is a decreasing sequence of nonempty compact subsets of \(H^{-1}_0\), Cantor's intersection theorem ensures that \(\cA(\omega)\) is a nonempty compact subset of \(H^{-1}_0\) for every \(\omega\in\Omega\).

Let us verify that \(K_n\) and \(\cA\) are random compact sets in \(H^{-1}_0\) (Definition~\ref{def:rds-attractor}\textup{(b)}). Fix \(\phi\in H^{-1}_0\) and let \(D\subset H^{-1}_0\) be a countable dense subset of the separable space \(H^{-1}_0\). For each integer \(n\ge 3\) and \(\omega\in\Omega_*\), continuity of \(\phi_0\mapsto\varphi(n,\theta_{-n}\omega)\phi_0\) on \(H^{-1}_0\) implies that \(\varphi(n,\theta_{-n}\omega)D\) is dense in \(K_n(\omega)\), so
\[
  \inf_{v\in K_n(\omega)}\|\phi - v\|_{H^{-1}}
  = \inf_{\phi_0\in D}\bigl\|\phi - \varphi(n,\theta_{-n}\omega)\phi_0\bigr\|_{H^{-1}},
\]
which is \(\cF\)-measurable as the countable infimum of \(\cF\)-measurable functions. In particular, \(K_3\) is a compact random absorbing set for \(\varphi\), so the hypotheses of Theorem~\ref{thm:cf-criterion} are satisfied; we denote by \(\cA_{\mathrm{CF}}\) the resulting attractor on the completed probability space. Next, we claim that \(\inf_{v\in K_n(\omega)}\|\phi-v\|_{H^{-1}}\uparrow\inf_{v\in\cA(\omega)}\|\phi-v\|_{H^{-1}}\) as \(n\to\infty\) for every \(\omega\in\Omega_*\). Clearly \(\inf_{v\in K_n(\omega)}\|\phi-v\|_{H^{-1}}\) is nondecreasing in \(n\) and bounded above by \(\inf_{v\in\cA(\omega)}\|\phi-v\|_{H^{-1}}\). Conversely, pick \(z_n\in K_n(\omega)\) attaining \(\|\phi-z_n\|_{H^{-1}}=\inf_{v\in K_n(\omega)}\|\phi-v\|_{H^{-1}}\). Since \((z_n)_{n\ge 3}\subset K_3(\omega)\) and \(K_3(\omega)\) is compact, there is a subsequence \(z_{n_k}\to z_*\) in \(H^{-1}_0\); for every \(m\ge 3\), \(z_{n_k}\in K_m(\omega)\) for all \(n_k\ge m\), so closedness of \(K_m(\omega)\) implies \(z_*\in\bigcap_{m\ge 3}K_m(\omega)=\cA(\omega)\), whence \(\lim_{n\to\infty}\inf_{v\in K_n(\omega)}\|\phi-v\|_{H^{-1}}=\|\phi-z_*\|_{H^{-1}}\ge\inf_{v\in\cA(\omega)}\|\phi-v\|_{H^{-1}}\). Extending to the Borel null set \(\Omega\setminus\Omega_*\) proves that \(\omega\mapsto\inf_{v\in\cA(\omega)}\|\phi-v\|_{H^{-1}}\) is \(\cF\)-measurable for every \(\phi\in H^{-1}_0\).

\emph{Step 3.} We now verify uniform pullback attraction of the entire phase space \eqref{eq:global-pullback-attraction} and strict invariance. Suppose by contradiction that for some \(\omega\in\Omega_*\) there exist \(\varepsilon_0>0\), times \(t_k\to\infty\) (\(t_k\ge 3\)), and initial states \(\phi_{0,k}\in H^{-1}_0\) satisfying
\[
  \inf_{v\in\cA(\omega)}\bigl\|\varphi(t_k,\theta_{-t_k}\omega)\phi_{0,k} - v\bigr\|_{H^{-1}}\ge\varepsilon_0
  \qquad \text{for all } k\ge 1.
\]
Setting \(\phi_k:=U(0,-t_k;\omega)\phi_{0,k}\in K_{t_k}(\omega)\subset K_3(\omega)\), compactness of \(K_3(\omega)\) yields a subsequence \(\phi_{k_j}\to \phi_*\) in \(H^{-1}_0\). For every integer \(n\ge 3\), we have \(t_{k_j}\ge n\) for all sufficiently large \(j\), so \(\phi_{k_j}\in K_{t_{k_j}}(\omega)\subset K_n(\omega)\); closedness of \(K_n(\omega)\) gives \(\phi_*\in\bigcap_{n\ge 3}K_n(\omega)=\cA(\omega)\), contradicting \(\inf_{v\in\cA(\omega)}\|\phi_{k_j}-v\|_{H^{-1}}\ge\varepsilon_0\).

To prove strict invariance \(\varphi(h,\omega)\cA(\omega)=\cA(\theta_h\omega)\) for \(h\ge 0\) and \(\omega\in\Omega_*\), observe first that for each integer \(n\ge 3\), continuity of \(\varphi(h,\omega):H^{-1}_0\to H^{-1}_0\), compactness of \(K_n(\omega)\), and the cocycle identity \eqref{eq:cocycle-and-pullback} give
\begin{align*}
  \varphi(h,\omega)K_n(\omega)
  &= \varphi(h,\omega)\overline{\varphi(n,\theta_{-n}\omega)H^{-1}_0}^{\,H^{-1}_0}
   = \overline{\varphi(h,\omega)\varphi(n,\theta_{-n}\omega)H^{-1}_0}^{\,H^{-1}_0}\\
  &= \overline{\varphi(n+h,\theta_{-(n+h)}\theta_h\omega)H^{-1}_0}^{\,H^{-1}_0}
   = K_{n+h}(\theta_h\omega),
\end{align*}
where the second equality uses that the continuous image of the closure of a set coincides with the closure of its image whenever the closure is compact. Moreover, for any continuous map \(F:H^{-1}_0\to H^{-1}_0\) and any decreasing sequence of nonempty compact sets \((K_n)_{n\ge 3}\), one has \(F\bigl(\bigcap_{n\ge 3}K_n\bigr)=\bigcap_{n\ge 3}F(K_n)\) (if \(z\in\bigcap_{n\ge 3}F(K_n)\), pick \(w_n\in K_n\) with \(F(w_n)=z\); any cluster point \(w_*\in\bigcap_{n\ge 3}K_n\) in \(K_3\) satisfies \(F(w_*)=z\)). Therefore, using the monotonicity of \(\tau\mapsto K_\tau(\theta_h\omega)\),
\[
  \varphi(h,\omega)\cA(\omega)
  = \bigcap_{n=3}^\infty \varphi(h,\omega)K_n(\omega)
  = \bigcap_{n=3}^\infty K_{n+h}(\theta_h\omega)
  = \bigcap_{\tau\ge 3} K_\tau(\theta_h\omega)
  = \cA(\theta_h\omega).
\]

\emph{Step 4.} Finally, we verify that \(\cA(\omega)=\cA_{\mathrm{CF}}(\omega)\) almost surely, so that \(\cA\) is an \(\cF\)-measurable version of the Crauel--Flandoli attractor. Strict invariance of \(\cA_{\mathrm{CF}}\) at integer times gives \(\cA_{\mathrm{CF}}(\omega)=\varphi(n,\theta_{-n}\omega)\cA_{\mathrm{CF}}(\theta_{-n}\omega)\subset K_n(\omega)\) for all \(n\ge 3\) almost surely, whence \(\cA_{\mathrm{CF}}(\omega)\subset\cA(\omega)\) almost surely. Conversely, let \(B_m:=\{\phi\in H^{-1}_0 : \|\phi\|_{H^{-1}}\le m\}\) (\(m\in\N\)). Since \(\cA(\omega)\) is compact, the \(\cF\)-measurable events \(\{\omega:\cA(\omega)\subset B_m\}\) cover \(\Omega\). By Poincar\'e recurrence for the measure-preserving map \(\theta_{-1}\), almost every \(\omega\) admits an \(m\in\N\) and integers \(n_j\uparrow\infty\) such that \(\cA(\theta_{-n_j}\omega)\subset B_m\). Strict invariance yields \(\cA(\omega)=\varphi(n_j,\theta_{-n_j}\omega)\cA(\theta_{-n_j}\omega)\subset\varphi(n_j,\theta_{-n_j}\omega)B_m\) for every \(j\). Since \(\cA_{\mathrm{CF}}(\omega)\) is closed and pullback attracts each of the countably many balls \(B_m\), letting \(j\to\infty\) yields \(\cA(\omega)\subset\cA_{\mathrm{CF}}(\omega)\) almost surely. This completes the proof of Theorem~\ref{thm:random-attractor}.
\end{proof}

\section{Spatial Regularity of the Translated Attractor}\label{sec:regularity}

Having constructed the random pullback attractor \(\cA(\omega)\) in \(H^{-1}_0(\T^2)\), we now prove Theorem~\ref{thm:translated-regularity} by establishing a fractional \(H^{-s}\) Stroock--Varopoulos estimate and a linear--nonlinear decomposition and regularity bootstrap into \(\cC^\gamma_0(\T^2)\) (\(\gamma\in(0,2)\)).

\subsection{Fractional \texorpdfstring{\(H^{-s}\)}{H\^{}\{-s\}} energy estimate}

In the remainder of this section, we work on a time-translated interval \([0,T]\) (\(0<T\le T_0\)) for an energy solution \(Y\) of the shifted equation
\begin{equation}\label{eq:translated-Y-pde}
  \partial_t Y = -\frac{1}{2}\Delta^2 Y + \frac{1}{2}\Delta\Bigl(Y^3 - a Y^2 - b Y + \Psi(Y,\uZ) + \lambda\Bigr),
  \qquad Y(0) = Y_0 \in H^{-1}_0(\T^2),
\end{equation}
where \(\uZ=(Z,{:}Z^2{:},{:}Z^3{:})\in C([0,T];\cC^{-\kappa})^3\) denotes a time-translated stationary Wick triple on \(\Omega_*\) (so \(Z\) has zero spatial mean), with norm \(\|\uZ\|_{C([0,T];\cC^{-\kappa})}\) defined by \eqref{eq:triple-norm-def}.

Our first regularization step upgrades an \(H^{-s}_0\) initial condition (\(0<s<1/2\)) to \(L^\infty(0,T;H^{-s}_0)\cap L^2(0,T;H^{2-s}_0)\). Because the operator \((-\Delta)^{1-s}\) is nonlocal when \(s\in(0,1/2)\), testing \eqref{eq:translated-Y-pde} against \(\Lambda^{-2s}Y=(-\Delta)^{-s}Y\) requires showing that the cubic term \(\langle Y^3, \Lambda^{2(1-s)}Y\rangle\) is nonnegative and, together with \(\|Y\|_{L^4}^4\), controls \(\|Y^2\|_{H^{1-s}}^2\); we achieve this via the periodic nonlocal kernel formula \cite{RS16} and the fractional Stroock--Varopoulos inequality \cite{dPQRV12}. A related fractional \(\dot{H}^{-1+\alpha}\) energy estimate for the Cauchy problem with non-stationary stochastic convolution (\(a=b=0\), \(\lambda=0\)) was independently obtained in \cite[Proposition~3.3]{Yam26}.

\begin{proposition}[Fractional \(H^{-s}\) energy estimate]\label{prop:HminusS}
Let \(0<\kappa<s<1/2\) and \(0<T\le T_0\). There exist a finite exponent \(q_0=q_0(\kappa,s)\ge 2\) and a constant \(C=C(T_0,a,b,\kappa,s)>0\) such that for every energy solution \(Y\) of \eqref{eq:translated-Y-pde} with \(Y_0\in H^{-s}_0(\T^2)\), one has \(Y\in L^\infty(0,T;H^{-s}_0)\cap L^2(0,T;H^{2-s}_0)\), \(Y^2\in L^2(0,T;H^{1-s})\), and
\begin{align}
  &\sup_{0\le u\le T}\|Y(u)\|_{H^{-s}}^2
   + \|Y\|_{L^2(0,T;H^{2-s})}^2 + \|Y^2\|_{L^2(0,T;H^{1-s})}^2 \notag\\
  &\qquad \le C\Bigl(1 + \|Y_0\|_{H^{-s}}^2 + \bigl(1 + \|\lambda\|_{H^1} + \|\uZ\|_{C([0,T];\cC^{-\kappa})}\bigr)^{q_0}\bigl(1 + \|Y_0\|_{H^{-1}}^2\bigr)\Bigr),
  \label{eq:HminusS}\\
  &\|Y\|_{L^4(0,T;H^{1-s})}^4 + \|Y\|_{L^4(0,T;L^{2/s})}^4 \notag\\
  &\qquad \le C\Bigl(1 + \|Y_0\|_{H^{-s}}^4 + \bigl(1 + \|\lambda\|_{H^1} + \|\uZ\|_{C([0,T];\cC^{-\kappa})}\bigr)^{2q_0}\bigl(1 + \|Y_0\|_{H^{-1}}^4\bigr)\Bigr).
  \label{eq:HminusS-L4H}
\end{align}
\end{proposition}

\begin{proof}
Consider the Galerkin approximations \(Y_N\) of \eqref{eq:galerkin-ode} on \([0,T]\) with \(Y_N(0)=P_N Y_0\) and smooth approximating Wick triple \(\uZ_{(N)}\); we suppress the subscript \(N\) in the differential calculation below and write \(D_N:=1+\|\lambda\|_{H^1}+\|\uZ_{(N)}\|_{C([0,T];\cC^{-\kappa})}\). Pairing \eqref{eq:galerkin-ode} with \(2\Lambda^{-2s}Y\in H_N\) (where \(\Lambda=(-\Delta)^{1/2}\)) and noting that \(-\Delta\Lambda^{-2s}Y = \Lambda^{2(1-s)}Y\) and \(\|\Lambda^{-s}Y\|_{L^2}=\|Y\|_{H^{-s}}\), \(\|\Lambda^{2-s}Y\|_{L^2}=\|Y\|_{H^{2-s}}\), we obtain
\begin{equation}\label{eq:Hs-raw-balance}
  \frac{\dd}{\dd t}\|Y\|_{H^{-s}}^2 + \|Y\|_{H^{2-s}}^2 + \bigl\langle Y^3, \Lambda^{2(1-s)}Y\bigr\rangle
  = -\bigl\langle -a Y^2 - b Y + \Psi(Y,\uZ_{(N)}) + \lambda,\, \Lambda^{2(1-s)}Y\bigr\rangle.
\end{equation}

\emph{Step 1.} We first establish nonlocal coercivity for the cubic term via the periodic Stroock--Varopoulos inequality. Since \(\alpha:=2(1-s)\in(1,2)\), by \cite[Theorem~1.5]{RS16} the fractional Laplacian \(\Lambda^\alpha=(-\Delta)^{\alpha/2}\) acting on smooth periodic functions admits the singular integral representation
\[
  \Lambda^\alpha f(x) = \operatorname{p.v.}\int_{\T^2}\bigl(f(x)-f(y)\bigr)K_\alpha(x-y)\dd y,
  \qquad
  K_\alpha(z) = c_\alpha\sum_{\ell\in 2\pi\Z^2}\frac{1}{|z+\ell|^{2+\alpha}},
\]
where \(c_\alpha>0\) and \(K_\alpha\) is positive and even on \(\T^2\setminus\{0\}\) with \(K_\alpha(z)\asymp |z|^{-2-\alpha}\) near \(z=0\). Symmetrizing in \((x,y)\) yields, for smooth real-valued functions \(f,g\) on \(\T^2\), the exact bilinear Dirichlet form
\[
  \langle f, \Lambda^{2(1-s)}g\rangle
  = \frac{1}{2}\iint_{\T^2\times\T^2}\bigl(f(x)-f(y)\bigr)\bigl(g(x)-g(y)\bigr)K_{2(1-s)}(x-y)\dd y\dd x.
\]
Using the elementary algebraic inequality \((z_1^3-z_2^3)(z_1-z_2) - \frac{3}{4}(z_1^2-z_2^2)^2 = \frac{1}{4}(z_1-z_2)^4 \ge 0\) for all \(z_1,z_2\in\R\) and the positivity of \(K_{2(1-s)}\), we obtain the periodic Stroock--Varopoulos inequality (cf.\ \cite[Lemma~5.1]{dPQRV12}):
\[
  \bigl\langle Y^3, \Lambda^{2(1-s)}Y\bigr\rangle
  \ge \frac{3}{8}\iint_{\T^2\times\T^2}\bigl(Y(x)^2-Y(y)^2\bigr)^2 K_{2(1-s)}(x-y)\dd y\dd x
  = \frac{3}{4}\bigl\|\Lambda^{1-s}(Y^2)\bigr\|_{L^2}^2.
\]
Although \(Y\) has zero spatial mean, \(Y^2\) is nonnegative and does not have zero mean; its full \(H^{1-s}\) norm is controlled by adding its \(L^2\) norm \(\|Y^2\|_{L^2}^2=\|Y\|_{L^4}^4\):
\begin{equation}\label{eq:SV-coercivity}
  \|Y\|_{L^4}^4 + \bigl\langle Y^3, \Lambda^{2(1-s)}Y\bigr\rangle
  \ge c_s\|Y^2\|_{H^{1-s}}^2.
\end{equation}

\emph{Step 2.} We next estimate the stochastic and deterministic pairings on the right-hand side of \eqref{eq:Hs-raw-balance}. Put \(g:=\Lambda^{2(1-s)}Y\), and notice that on mean-zero functions \(\|g\|_{H^s}=\|Y\|_{H^{2-s}}\) and \(\|g\|_{L^2}=\|Y\|_{H^{2-2s}}\le\|Y\|_{H^{2-s}}\) (since \(2-2s<2-s\)). Fix an intermediate exponent \(\kappa_2\in(\kappa,s)\). We claim that for every \(f\in H^{\kappa_2}(\T^2)\),
\begin{equation}\label{eq:Hs-product-rule}
  \|fg\|_{\cB^\kappa_{1,1}} \le C\bigl(\|f\|_{L^2}\|g\|_{H^s} + \|f\|_{H^{\kappa_2}}\|g\|_{L^2}\bigr).
\end{equation}
Indeed, decomposing \(fg = f\prec g + g\prec f + f\circ g\) via Lemma~\ref{lem:prelim-paraproduct} with \(\frac{1}{1}=\frac{1}{2}+\frac{1}{2}\) and using the embeddings \(H^s=\cB^s_{2,2}\hookrightarrow\cB^\kappa_{2,1}\) and \(H^{\kappa_2}=\cB^{\kappa_2}_{2,2}\hookrightarrow\cB^\kappa_{2,1}\) (since \(s>\kappa_2>\kappa\)), \eqref{eq:para-low-high} gives \(\|f\prec g\|_{\cB^\kappa_{1,1}}\le C\|f\|_{L^2}\|g\|_{\cB^\kappa_{2,1}}\le C\|f\|_{L^2}\|g\|_{H^s}\) and \(\|g\prec f\|_{\cB^\kappa_{1,1}}\le C\|g\|_{L^2}\|f\|_{\cB^\kappa_{2,1}}\le C\|f\|_{H^{\kappa_2}}\|g\|_{L^2}\), while \eqref{eq:para-res} with \(s_1=\kappa_2>0\) and \(s_2=0\) gives \(\|f\circ g\|_{\cB^\kappa_{1,1}}\le C\|f\circ g\|_{\cB^{\kappa_2}_{1,1}}\le C\|f\|_{\cB^{\kappa_2}_{2,2}}\|g\|_{\cB^0_{2,2}} = C\|f\|_{H^{\kappa_2}}\|g\|_{L^2}\), proving \eqref{eq:Hs-product-rule}.

We now apply Besov duality \eqref{eq:prelim-duality} and \eqref{eq:Hs-product-rule} to the terms in \(\Psi(Y,\uZ_{(N)})\). For \(f=1\) and \(f=Y\) (noting \(\|Y\|_{H^{\kappa_2}}\le\|Y\|_{H^1}\) since \(\kappa_2<s<1\)), the pure and linear Wick terms satisfy
\begin{align*}
  \bigl|\bigl\langle 3Y{:}Z_{\varepsilon_N}^2{:} + {:}Z_{\varepsilon_N}^3{:} - a(2Y Z_{\varepsilon_N}+{:}Z_{\varepsilon_N}^2{:}) - b Z_{\varepsilon_N},\, g\bigr\rangle\bigr|
  &\le C D_N\bigl(1 + \|Y\|_{H^1}\bigr)\|Y\|_{H^{2-s}}\\
  &\le \eta\|Y\|_{H^{2-s}}^2 + C_\eta D_N^2\bigl(1 + \|Y\|_{H^1}^2\bigr).
\end{align*}

For the quadratic-in-\(Y\) term \(3\langle Z_{\varepsilon_N}, Y^2 g\rangle\), we set \(f=Y^2\). Since \(0<\kappa_2<s<1-s\), interpolating \(H^{\kappa_2}\) between \(L^2\) and \(H^{1-s}\) with weight \(\vartheta:=\frac{\kappa_2}{1-s}\in(0,1)\) gives \(\|Y^2\|_{H^{\kappa_2}}\le\|Y^2\|_{L^2}^{1-\vartheta}\|Y^2\|_{H^{1-s}}^\vartheta = \|Y\|_{L^4}^{2(1-\vartheta)}\|Y^2\|_{H^{1-s}}^\vartheta\). Hence \eqref{eq:Hs-product-rule} yields
\[
  \bigl|\langle Z_{\varepsilon_N}, Y^2 g\rangle\bigr|
  \le C D_N\|Y\|_{H^{2-s}}\Bigl(\|Y\|_{L^4}^2 + \|Y\|_{L^4}^{2(1-\vartheta)}\|Y^2\|_{H^{1-s}}^\vartheta\Bigr).
\]
Applying Young's inequality with exponents \(2\), \(\frac{2}{\vartheta}\), and \(\frac{2}{1-\vartheta}\) (satisfying \(\frac{1}{2}+\frac{\vartheta}{2}+\frac{1-\vartheta}{2}=1\)) to the second product gives
\[
  \bigl|\langle Z_{\varepsilon_N}, Y^2 g\rangle\bigr|
  \le \eta\bigl(\|Y\|_{H^{2-s}}^2 + \|Y^2\|_{H^{1-s}}^2\bigr)
      + C_\eta D_N^{\frac{2}{1-\vartheta}}\|Y\|_{L^4}^4.
\]

Finally, for the deterministic lower-order terms, Cauchy--Schwarz gives
\begin{align*}
  \bigl|\langle -a Y^2 - b Y + \lambda,\, g\rangle\bigr|
  &\le C\bigl(\|Y\|_{L^4}^2 + \|Y\|_{L^2} + \|\lambda\|_{L^2}\bigr)\|g\|_{L^2}\\
  &\le \eta\|Y\|_{H^{2-s}}^2 + C_{\eta,a,b}\bigl(\|Y\|_{L^4}^4 + \|Y\|_{H^1}^2 + \|\lambda\|_{H^1}^2\bigr).
\end{align*}

\emph{Step 3.} We now integrate the differential estimate and pass to the limit in \(N\). Combining \eqref{eq:Hs-raw-balance} with \eqref{eq:SV-coercivity} and the three bounds of Step~2, and choosing \(\eta>0\) sufficiently small, we obtain uniformly in \(N\):
\begin{equation}\label{eq:HminusS-differential}
  \frac{\dd}{\dd t}\|Y_N\|_{H^{-s}}^2 + c\bigl(\|Y_N\|_{H^{2-s}}^2 + \|Y_N^2\|_{H^{1-s}}^2\bigr)
  \le C D_N^{\frac{2}{1-\vartheta}}\bigl(1 + \|Y_N\|_{H^1}^2 + \|Y_N\|_{L^4}^4\bigr).
\end{equation}
Integrating \eqref{eq:HminusS-differential} over \([0,t]\) (\(t\in[0,T]\)), estimating \(\int_0^T(\|Y_N\|_{H^1}^2+\|Y_N\|_{L^4}^4)\dd u\) via \eqref{eq:finite-horizon-energy} (note that the exponents \(\frac{4}{k-\kappa}\) in \(M_{[0,T]}(\uZ_{(N)})\) are bounded by \(\frac{4}{1-\kappa}\) since \(\kappa<1/2<1\)), and collecting powers of \(D_N\) into a single finite exponent \(q_0=q_0(\kappa,s)\) proves \eqref{eq:HminusS} uniformly for the Galerkin sequence \(Y_N\). By Step~1 of the proof of Theorem~\ref{thm:cocycle}, \(Y_N\to Y\) weakly in \(H^{-1}_0\) at every time and strongly in \(L^2(0,T;L^2)\), while \(Y_N^2\to Y^2\) strongly in \(L^1(0,T;L^1)\); weak and weak-\(*\) lower semicontinuity therefore transfer \eqref{eq:HminusS} to the unique energy solution \(Y\), and continuity of \(Y\) in \(H^{-1}_0\) together with weak lower semicontinuity of \(\|\cdot\|_{H^{-s}}\) on \(H^{-1}_0\) ensures that \(\sup_{0\le u\le T}\|Y(u)\|_{H^{-s}}^2\) holds pointwise for every \(u\in[0,T]\) (not merely almost everywhere). Finally, Sobolev interpolation \(\|Y\|_{H^{1-s}}\le\|Y\|_{H^{-s}}^{1/2}\|Y\|_{H^{2-s}}^{1/2}\) together with the two-dimensional Sobolev embedding \(H^{1-s}(\T^2)\hookrightarrow L^{2/s}(\T^2)\) immediately yields \eqref{eq:HminusS-L4H}.
\end{proof}

\subsection{Linear--nonlinear decomposition and H\"older--Besov smoothing}

Suppose now that on our translated interval \([0,T]\) (\(0<T\le 2\)), the initial condition satisfies \(Y_0\in\cC^{1/4}_0(\T^2)\cap H^{-s}_0(\T^2)\). Define the quantity
\begin{equation}\label{eq:raw-restart-amplitude}
  N_T(Y_0,\uZ) := 1 + \|\lambda\|_{H^1} + \|\uZ\|_{C([0,T];\cC^{-\kappa})} + \|Y_0\|_{\cC^{1/4}} + \|Y_0\|_{H^{-s}}.
\end{equation}
Even with Proposition~\ref{prop:HminusS} in hand, \(Y\) is controlled only in \(L^\infty(0,T;H^{-s}_0)\cap L^2(0,T;H^{2-s}_0)\), which does not directly place \(Y^3\) or \(Y^2 Z\) in a space where a one-step mild estimate closes in \(\cC^{1/4}\). To overcome this, we decompose \(Y = Y_1 + Y_2\) into a linear component driven by the singular forcing and a nonlinear component with zero initial data:
\begin{equation}\label{eq:Y1-energy-mild-definition}
  Y_1(t) := T_t Y_0 + \frac{1}{2}\int_0^t T_{t-u}\Delta\Psi\bigl(Y(u),\uZ(u)\bigr)\dd u,
  \qquad
  Y_2(t) := Y(t) - Y_1(t),
  \qquad t\in[0,T].
\end{equation}
Note that both \(T_t Y_0\) and \(T_{t-u}\Delta\Psi(Y(u),\uZ(u))\) have vanishing spatial mean, so \(Y_1(t)\) and \(Y_2(t)\) have zero spatial mean for every \(t\in[0,T]\). By definition, \(Y_1\) solves the linear equation with singular forcing
\begin{equation}\label{eq:Y1}
  \partial_t Y_1 = -\frac{1}{2}\Delta^2 Y_1 + \frac{1}{2}\Delta\Psi(Y,\uZ),
  \qquad Y_1(0) = Y_0,
\end{equation}
and subtracting \eqref{eq:Y1} from \eqref{eq:translated-Y-pde} shows that \(Y_2\) solves the forced deterministic Cahn--Hilliard equation with zero initial data:
\begin{equation}\label{eq:Y2}
  \partial_t Y_2 = -\frac{1}{2}\Delta^2 Y_2 + \frac{1}{2}\Delta\bigl(Y_2^3 - a Y_2^2 - b Y_2 + \cR\bigr),
  \qquad Y_2(0) = 0,
\end{equation}
where the algebraic perturbation \(\cR\) contains no singular Wick distributions:
\begin{equation}\label{eq:R-def}
  \cR := Y_1^3 + 3Y_1^2 Y_2 + 3Y_1 Y_2^2 - a\bigl(Y_1^2 + 2Y_1 Y_2\bigr) - b Y_1 + \lambda.
\end{equation}
This decomposition isolates the remaining negative-regularity Wick products \(\Psi(Y,\uZ)\) (together with the initial datum \(Y_0\)) in the linear Duhamel component \(Y_1\), which can be controlled via biharmonic semigroup estimates and Young's convolution inequality. Consequently, the cubic nonlinearity is left in the deterministic Cahn--Hilliard equation \eqref{eq:Y2} with zero initial data for \(Y_2\), making higher-order energy estimates accessible and enabling us to bootstrap the regularity of \(Y = Y_1 + Y_2\).

We first establish time-integrated spatial H\"older--Besov bounds for the linear component \(Y_1\) using Proposition~\ref{prop:HminusS}, paraproduct estimates, and biharmonic semigroup estimates.

\begin{lemma}[Estimates for \(Y_1\)]\label{lem:Y1-estimates}
Let \(0<\kappa<s<1/8\), \(\varrho\in(\kappa,1/6)\), and \(p\in(8,1/s)\) be chosen so that \(\Gamma:=\varrho+\frac{2}{p}<\frac{4}{9}\). Fix \(T_0>0\). For every \(r\in[2,\infty)\) and \(\eta\ge 0\) satisfying \(\eta+\Gamma<\frac{4}{r}\), there exists a locally bounded, increasing deterministic function \(C_{T_0,r,\eta}:[0,\infty)\to[0,\infty)\) such that whenever \(0<T\le T_0\),
\begin{equation}\label{eq:Y1-flexible-C}
  \|Y_1\|_{L^r(0,T;\cC^\eta)} \le C_{T_0,r,\eta}\bigl(N_T(Y_0,\uZ)\bigr).
\end{equation}
\end{lemma}

\begin{proof}
By Proposition~\ref{prop:HminusS} (noting \(\|Y_0\|_{H^{-1}}\le\|Y_0\|_{H^{-s}}\)), both \(Y\) and \(Y^2\) are bounded in the space \(L^2(0,T;H^{1-s}(\T^2))\) by an increasing polynomial function of \(N_T(Y_0,\uZ)\). Since \(p<1/s\) and \(s<1/8\), we have \(2/p > 2s\), hence \(2/p - s > s > \kappa > 0\). By Besov embeddings \eqref{eq:prelim-besov-embed} and \eqref{eq:prelim-Lp-Besov},
\[
  H^{1-s}(\T^2) = \cB^{1-s}_{2,2}(\T^2)
  \hookrightarrow \cB^{2/p-s}_{p,2}(\T^2)
  \hookrightarrow \cB^0_{p,1}(\T^2)
  \hookrightarrow L^p(\T^2).
\]
Take \(f\in\{Y,Y^2\}\subset L^2(0,T;\cB^{2/p-s}_{p,2})\) and \(g\in\{Z,{:}Z^2{:}\}\subset C([0,T];\cC^{-\kappa})\), and decompose \(fg = f\prec g + g\prec f + f\circ g\). Applying Lemma~\ref{lem:prelim-paraproduct}, the low-high paraproduct estimate \eqref{eq:para-low-high} gives \(\|f\prec g\|_{\cB^{-\kappa}_p}\le C\|f\|_{L^p}\|g\|_{\cC^{-\kappa}}\le C\|f\|_{H^{1-s}}\|g\|_{\cC^{-\kappa}}\), while \eqref{eq:para-neg-low} (since \(-\kappa<0\)) and the resonant estimate \eqref{eq:para-res} (since \((2/p-s)-\kappa>0\)) yield
\[
  \|g\prec f\|_{\cB^{2/p-s-\kappa}_{p,2}} + \|f\circ g\|_{\cB^{2/p-s-\kappa}_{p,2}}
  \le C\|g\|_{\cC^{-\kappa}}\|f\|_{\cB^{2/p-s}_{p,2}}
  \le C\|f\|_{H^{1-s}}\|g\|_{\cC^{-\kappa}}.
\]
Because \(\varrho>\kappa\), both \(\cB^{-\kappa}_p\) and \(\cB^{2/p-s-\kappa}_{p,2}\) embed continuously into \(\cB^{-\varrho}_{p,2}\) by \eqref{eq:prelim-smooth-embed}, while the pure Wick terms \({:}Z^k{:}\) (\(k=1,2,3\)) satisfy \(\|{:}Z^k{:}\|_{\cB^{-\varrho}_{p,2}}\le C\|{:}Z^k{:}\|_{\cC^{-\kappa}}\) by Lemma~\ref{lem:prelim-embeddings}. Hence \(\Psi(Y,\uZ)\) is bounded in \(L^2(0,T;\cB^{-\varrho}_{p,2})\) by an increasing locally bounded function of \(N_T(Y_0,\uZ)\).

Next, since \(\eta+\Gamma = \eta+\frac{2}{p}+\varrho < \frac{4}{r}\), we can choose an intermediate regularity index \(\alpha\) satisfying \(\eta + \frac{2}{p} < \alpha < \frac{4}{r} - \varrho\). By \eqref{eq:prelim-besov-embed} and \eqref{eq:prelim-smooth-embed}, \(\cB^\alpha_{p,2}(\T^2)\hookrightarrow\cB^{\alpha-2/p}_{\infty,2}(\T^2)\hookrightarrow\cC^\eta(\T^2)\), while the biharmonic semigroup estimate \eqref{eq:Schauder-with-Lap} gives, for \(0<t-u\le T\le T_0\),
\[
  \bigl\|T_{t-u}\Delta\Psi\bigl(Y(u),\uZ(u)\bigr)\bigr\|_{\cC^\eta}
  \le C\bigl\|T_{t-u}\Delta\Psi\bigl(Y(u),\uZ(u)\bigr)\bigr\|_{\cB^\alpha_{p,2}}
  \le C_{T_0}(t-u)^{-\frac{2+\alpha+\varrho}{4}}\|\Psi(Y(u),\uZ(u))\|_{\cB^{-\varrho}_{p,2}}.
\]
Let \(h\in[1,2)\) be defined by \(\frac{1}{h}=\frac{1}{2}+\frac{1}{r}\) (using \(r\ge 2\)). Because \(\alpha+\varrho<\frac{4}{r}\), we have \(\frac{2+\alpha+\varrho}{4} < \frac{1}{2}+\frac{1}{r} = \frac{1}{h}\), so the kernel \(\tau\mapsto\tau^{-(2+\alpha+\varrho)/4}\) belongs to \(L^h(0,T_0)\). Young's convolution inequality (\(L^h * L^2 \hookrightarrow L^r\), since \(1+\frac{1}{r}=\frac{1}{h}+\frac{1}{2}\)) therefore bounds the Duhamel integral in \eqref{eq:Y1-energy-mild-definition} in \(L^r(0,T;\cC^\eta)\). Finally, for the homogeneous term \(T_t Y_0\), \eqref{eq:Schauder-basic} gives \(\|T_t Y_0\|_{\cC^\eta}\le C_{T_0}t^{-((\eta-1/4)\vee 0)/4}\|Y_0\|_{\cC^{1/4}}\), which belongs to \(L^r(0,T_0)\) since \(r\cdot\frac{(\eta-1/4)\vee 0}{4} \le \frac{r\eta}{4} < 1\). Combining both bounds yields \eqref{eq:Y1-flexible-C}.
\end{proof}

For concreteness, for the remainder of this section we fix the admissible exponents
\begin{equation}\label{eq:fixed-exponents}
  \kappa := \frac{1}{64}, \qquad s := \frac{1}{32}, \qquad \varrho := \frac{1}{24}, \qquad p := 30,
  \qquad \text{so that} \qquad
  \Gamma = \varrho + \frac{2}{p} = \frac{13}{120} < \frac{4}{9}.
\end{equation}
In Propositions~\ref{prop:Y2-L2} and~\ref{prop:Y2-Htheta} below, we first perform the differential energy calculations for smooth classical solutions obtained by smoothing \(Y_0\), \(\lambda\), and \(\uZ\) in space while keeping the full nonlinearities; we justify global existence of these smooth approximations on \([0,T]\) and passage to the energy solution \(Y\) at the end of Proposition~\ref{prop:Y-holder}.

\begin{proposition}[\(L^2\) energy estimate for \(Y_2\)]\label{prop:Y2-L2}
With the exponents \eqref{eq:fixed-exponents}, there exists a locally bounded, increasing deterministic function \(C:[0,\infty)\to[0,\infty)\) such that for every \(0<T\le 2\) and every smooth solution \(Y=Y_1+Y_2\),
\begin{equation}\label{eq:Y2-L2}
  \sup_{0\le t\le T}\|Y_2(t)\|_{L^2}^2
  + \int_0^T\bigl(\|Y_2(t)\|_{H^2}^2 + \|Y_2(t)^2\|_{H^1}^2\bigr)\dd t
  \le C\bigl(N_T(Y_0,\uZ)\bigr).
\end{equation}
\end{proposition}

\begin{proof}
Interpolating \(Y\in L^\infty(0,T;H^{-s})\cap L^2(0,T;H^{2-s})\) from Proposition~\ref{prop:HminusS} with weights \(\frac{5}{8}\) and \(\frac{3}{8}\) gives \(Y\in L^{16/3}(0,T;H^{3/4-s})\); since \(\frac{3}{4}-s=\frac{23}{32}>\frac{1}{2}\) and \(H^{1/2}(\T^2)\hookrightarrow L^4(\T^2)\), we have \(\|Y\|_{L^{16/3}(0,T;L^4)}\le C(N_T)\). Applying Lemma~\ref{lem:Y1-estimates} with \(r=8\) and \(\eta=1/16\) (noting \(\frac{1}{16}+\Gamma=\frac{41}{240}<\frac{4}{8}\)) gives an \(L^8(0,T;\cC^{1/16})\) bound, and the embedding \(\cC^{1/16}\hookrightarrow L^\infty\) then yields \(\|Y_1\|_{L^8(0,T;L^\infty)}\le C(N_T)\). Hence \(Y_2=Y-Y_1\) also satisfies \(\|Y_2\|_{L^{16/3}(0,T;L^4)}\le C(N_T)\) for \(0<T\le 2\).

Using these bounds, we estimate \(\cR\) from \eqref{eq:R-def} in \(L^2(0,T;L^2(\T^2))\) via H\"older's inequality on \([0,T]\times\T^2\) (keeping \(T\le 2\)). Since \(\frac{1}{8}+2\cdot\frac{3}{16}=\frac{1}{2}\) and \(\frac{2}{8}+\frac{3}{16}=\frac{7}{16}<\frac{1}{2}\), we obtain
\begin{align*}
  \|Y_1 Y_2^2\|_{L^2(0,T;L^2)} &\le \|Y_1\|_{L^8(0,T;L^\infty)}\|Y_2\|_{L^{16/3}(0,T;L^4)}^2,\\
  \|Y_1^2 Y_2\|_{L^2(0,T;L^2)} &\le C\|Y_1\|_{L^8(0,T;L^\infty)}^2\|Y_2\|_{L^{16/3}(0,T;L^4)},
\end{align*}
while \(\|Y_1^3\|_{L^2(0,T;L^2)} \le C\|Y_1\|_{L^6(0,T;L^\infty)}^3 \le C\|Y_1\|_{L^8(0,T;L^\infty)}^3\), and the lower-degree terms \(-a(Y_1^2+2Y_1 Y_2)-b Y_1+\lambda\) satisfy the same bound. Therefore \(\|\cR\|_{L^2(0,T;L^2)}\le C(N_T)\).

Now take the \(L^2\) inner product of \eqref{eq:Y2} with \(2Y_2\). Integrating by parts via \(\langle\Delta(Y_2^3),Y_2\rangle = -3\int_{\T^2}Y_2^2|\nabla Y_2|^2\dd x = -\frac{3}{4}\|\nabla(Y_2^2)\|_{L^2}^2\) and recalling \(\|\Delta Y_2\|_{L^2}=\|Y_2\|_{H^2}\) and \(\|\nabla Y_2\|_{L^2}=\|Y_2\|_{H^1}\) on mean-zero functions gives
\[
  \frac{\dd}{\dd t}\|Y_2\|_{L^2}^2 + \|Y_2\|_{H^2}^2 + \frac{3}{4}\|\nabla(Y_2^2)\|_{L^2}^2
  = a\bigl\langle\nabla(Y_2^2),\nabla Y_2\bigr\rangle + b\|Y_2\|_{H^1}^2 + \langle\cR,\Delta Y_2\rangle.
\]
Using \(\|Y_2\|_{H^1}^2 = \langle -\Delta Y_2,Y_2\rangle \le \|Y_2\|_{L^2}\|Y_2\|_{H^2}\) and Cauchy--Schwarz with Young's inequality on the right-hand side, we absorb \(\|Y_2\|_{H^2}^2\) and \(\|\nabla(Y_2^2)\|_{L^2}^2\) to obtain
\[
  \frac{\dd}{\dd t}\|Y_2\|_{L^2}^2 + \frac{1}{2}\|Y_2\|_{H^2}^2 + \frac{1}{2}\|\nabla(Y_2^2)\|_{L^2}^2
  \le C_{a,b}\bigl(\|Y_2\|_{L^2}^2 + \|\cR\|_{L^2}^2\bigr).
\]
Since \(Y_2(0)=0\) and \(\|\cR\|_{L^2(0,T;L^2)}\le C(N_T)\), Gronwall's inequality on \([0,T]\) (\(T\le 2\)) bounds \(\sup_{0\le t\le T}\|Y_2(t)\|_{L^2}^2 + \int_0^T(\|Y_2\|_{H^2}^2+\|\nabla(Y_2^2)\|_{L^2}^2)\dd t \le C(N_T)\). Because the zero Fourier mode of \(Y_2(t)^2\) satisfies \(\widehat{Y_2(t)^2}(0)=\|Y_2(t)\|_{L^2}^2\), we have \(\|Y_2^2\|_{H^1}^2 = (2\pi)^{-2}\|Y_2\|_{L^2}^4 + \|\nabla(Y_2^2)\|_{L^2}^2\), completing the proof of \eqref{eq:Y2-L2}.
\end{proof}

\begin{proposition}[Fractional \(H^\zeta\) energy estimate for \(Y_2\)]\label{prop:Y2-Htheta}
Let \(\zeta:=\frac{7}{16}\) and keep the exponents \eqref{eq:fixed-exponents}. There exists a locally bounded, increasing deterministic function \(C:[0,\infty)\to[0,\infty)\) such that for every \(0<T\le 2\) and every smooth solution \(Y=Y_1+Y_2\),
\begin{equation}\label{eq:Y2-Htheta}
  \sup_{0\le t\le T}\|Y_2(t)\|_{H^\zeta}^2 + \int_0^T\|Y_2(t)\|_{H^{2+\zeta}}^2\dd t
  \le C\bigl(N_T(Y_0,\uZ)\bigr).
\end{equation}
\end{proposition}

\begin{proof}
Set \(\gamma_0:=\frac{9}{20}\). Notice that \(\gamma_0=\frac{9}{20}>\frac{7}{16}=\zeta\) and
\[
  \gamma_0 + \Gamma = \frac{9}{20} + \frac{13}{120} = \frac{67}{120}
  < (1-\zeta) \wedge \frac{2}{3} = \frac{9}{16} \wedge \frac{2}{3}.
\]
We first bound \(\|\cR\|_{L^2(0,T;H^\zeta)}\) using Proposition~\ref{prop:Y2-L2} and Lemma~\ref{lem:Y1-estimates}.
By the two-dimensional Agmon inequality \eqref{eq:agmon-2d} and Proposition~\ref{prop:Y2-L2}, we have
\[
  \int_0^T\|Y_2(t)\|_{L^\infty}^4\dd t
  \le C\left(\sup_{0\le t\le T}\|Y_2(t)\|_{L^2}^2\right)\int_0^T\|Y_2(t)\|_{H^2}^2\dd t
  \le C\bigl(N_T(Y_0,\uZ)\bigr).
\]
Interpolating \(Y_2\) between \(L^\infty(0,T;L^2)\) and \(L^2(0,T;H^2)\) from \eqref{eq:Y2-L2} with weights \(1-\frac{\zeta}{2}\) and \(\frac{\zeta}{2}\) gives \(\|Y_2\|_{L^{4/\zeta}(0,T;H^\zeta)}\le C(N_T)\). The fractional Leibniz rule \eqref{eq:fractional-polynomial-bound} and H\"older's inequality in time now give
\[
  \|Y_2^2\|_{L^{4/(1+\zeta)}(0,T;H^\zeta)}
  \le C\|Y_2\|_{L^4(0,T;L^\infty)}
       \|Y_2\|_{L^{4/\zeta}(0,T;H^\zeta)}
  \le C(N_T).
\]
Applying Lemma~\ref{lem:Y1-estimates} at \(\eta=\gamma_0\) with \(r=4/(1-\zeta)\) and \(r=6\) (admissible by the bound on \(\gamma_0+\Gamma\) above) gives
\[
  \|Y_1\|_{L^{4/(1-\zeta)}(0,T;\cC^{\gamma_0})} + \|Y_1\|_{L^6(0,T;\cC^{\gamma_0})} \le C(N_T).
\]
Because \(\gamma_0>\zeta>0\), the multiplier bound \eqref{eq:holder-on-sobolev} gives \(\|Y_1 Y_2^2\|_{H^\zeta}\le C\|Y_1\|_{\cC^{\gamma_0}}\|Y_2^2\|_{H^\zeta}\), and H\"older's inequality in time with \(\frac{1-\zeta}{4}+\frac{1+\zeta}{4}=\frac{1}{2}\) yields \(\|Y_1 Y_2^2\|_{L^2(0,T;H^\zeta)}\le C(N_T)\). Similarly, since \(\frac{2}{6}+\frac{\zeta}{4}=\frac{1}{3}+\frac{7}{64}=\frac{85}{192}<\frac{1}{2}\), we obtain \(\|Y_1^2 Y_2\|_{L^2(0,T;H^\zeta)}\le C(N_T)\), while \(\|Y_1^3\|_{L^2(0,T;H^\zeta)}\le C\|Y_1\|_{L^6(0,T;\cC^{\gamma_0})}^3\le C(N_T)\) and \(\|\lambda\|_{H^\zeta}\le\|\lambda\|_{H^1}\). Combining all terms in \eqref{eq:R-def} shows that \(\|\cR\|_{L^2(0,T;H^\zeta)}\le C(N_T)\).

Now pair \eqref{eq:Y2} with \(2\Lambda^{2\zeta}Y_2\). Integrating by parts via \(\langle\Delta F,\Lambda^{2\zeta}Y_2\rangle = -\langle\Lambda^\zeta F,\Lambda^{2+\zeta}Y_2\rangle\), using Cauchy--Schwarz and Young's inequality, and recalling \(\|\Lambda^\zeta Y_2\|_{L^2}=\|Y_2\|_{H^\zeta}\) and \(\|\Lambda^{2+\zeta}Y_2\|_{L^2}=\|Y_2\|_{H^{2+\zeta}}\) on the mean-zero function \(Y_2\), we find
\[
  \frac{\dd}{\dd t}\|Y_2\|_{H^\zeta}^2 + \frac{1}{2}\|Y_2\|_{H^{2+\zeta}}^2
  \le C\bigl(\|Y_2^3 - a Y_2^2 - b Y_2\|_{H^\zeta}^2 + \|\cR\|_{H^\zeta}^2\bigr).
\]
Iterating the fractional Leibniz inequality \eqref{eq:fractional-polynomial-bound} yields \(\|Y_2^3 - a Y_2^2 - b Y_2\|_{H^\zeta} \le C(1+\|Y_2\|_{L^\infty}^2)\|Y_2\|_{H^\zeta}\), whence
\[
  \frac{\dd}{\dd t}\|Y_2\|_{H^\zeta}^2 + \frac{1}{2}\|Y_2\|_{H^{2+\zeta}}^2
  \le C\bigl(1 + \|Y_2\|_{L^\infty}^4\bigr)\|Y_2\|_{H^\zeta}^2 + C\|\cR\|_{H^\zeta}^2.
\]
Since \(Y_2(0)=0\) and \(\|\cR\|_{L^2(0,T;H^\zeta)}\le C(N_T)\), Gronwall's inequality on \([0,T]\) (\(T\le 2\)) yields \eqref{eq:Y2-Htheta}.
\end{proof}

We now recombine \(Y=Y_1+Y_2\) in the mild formulation of \eqref{eq:translated-Y-pde} to obtain a uniform \(\cC^{1/4}\) bound for the energy solution \(Y\) on \([0,T]\).

\begin{proposition}[Uniform \(\cC^{1/4}\) bound on finite intervals]\label{prop:Y-holder}
Keep the exponents \eqref{eq:fixed-exponents} (in particular \(\kappa=1/64\) and \(s=1/32\)). There exists a locally bounded, increasing deterministic function \(C:[0,\infty)\to[0,\infty)\) such that for every \(0<T\le 2\) and every energy solution \(Y\) of \eqref{eq:translated-Y-pde} with \(Y_0\in\cC^{1/4}_0(\T^2)\cap H^{-s}_0(\T^2)\), one has \(Y\in C([0,T];\cC^{1/4}_0(\T^2))\) and
\begin{equation}\label{eq:needed-bound}
  \sup_{0\le u\le T}\|Y(u)\|_{\cC^{1/4}} \le C\bigl(N_T(Y_0,\uZ)\bigr),
\end{equation}
with the same deterministic function \(C(\cdot)\) for all interval lengths \(T\in(0,2]\).
\end{proposition}

\begin{proof}
We first establish \eqref{eq:needed-bound} for smooth classical solutions, and then justify global existence of smooth approximations and passage to the energy solution \(Y\).

\emph{Step 1.} We first derive the a priori \(\cC^{1/4}\) bound for smooth solutions. Let \(Y=Y_1+Y_2\) be a smooth solution of \eqref{eq:translated-Y-pde} on \([0,T]\) (\(0<T\le 2\)). Applying Lemma~\ref{lem:Y1-estimates} with \(r=10\) and \(\eta=\frac{1}{16}\) (noting \(\frac{1}{16}+\Gamma = \frac{1}{16}+\frac{13}{120} = \frac{41}{240} < \frac{96}{240} = \frac{4}{10}\)) gives \(\|Y_1\|_{L^{10}(0,T;\cC^{1/16})}\le C(N_T)\). Meanwhile, interpolating \eqref{eq:Y2-Htheta} (\(\zeta=\frac{7}{16}\)) between \(L^\infty(0,T;H^\zeta)\) and \(L^2(0,T;H^{2+\zeta})\) with weights \(\frac{3}{4}\) and \(\frac{1}{4}\) gives
\[
  \|Y_2\|_{L^8(0,T;H^{15/16})} \le C\bigl(N_T(Y_0,\uZ)\bigr),
\]
since \(\frac{3}{4}\cdot\frac{7}{16} + \frac{1}{4}\cdot\frac{39}{16} = \frac{15}{16}\). By Lemma~\ref{lem:prelim-embeddings} in dimension two, \(H^{15/16}(\T^2)\hookrightarrow L^{32}(\T^2)\) (as \(\frac{2}{1-15/16}=32\)) and \(H^{15/16}(\T^2)=\cB^{15/16}_{2,2}(\T^2)\hookrightarrow\cB^{1/16}_{16,2}(\T^2)\hookrightarrow\cB^{1/16}_{16}(\T^2)\) (as \(\frac{15}{16}-2(\frac{1}{2}-\frac{1}{16})=\frac{1}{16}\)). Combining \(Y_1\) and \(Y_2\) for \(T\le 2\) therefore yields
\[
  \|Y\|_{L^8(0,T;L^{32})} + \|Y\|_{L^8(0,T;\cB^{1/16}_{16})} \le C\bigl(N_T(Y_0,\uZ)\bigr).
\]

We now use this regularity to estimate \(Y^3-a Y^2-b Y\) and \(\Psi(Y,\uZ)+\lambda\). For the cubic polynomial, H\"older's inequality and the Besov embeddings \eqref{eq:prelim-Lp-Besov}--\eqref{eq:prelim-besov-embed} (\(L^{32/3}(\T^2)\hookrightarrow\cB^0_{32/3}(\T^2)\hookrightarrow\cC^{-3/16}(\T^2)\)) yield
\[
  \|Y^3-a Y^2-b Y\|_{L^{8/3}(0,T;\cC^{-3/16})}
  \le C\|Y^3-a Y^2-b Y\|_{L^{8/3}(0,T;L^{32/3})}
  \le C\bigl(N_T(Y_0,\uZ)\bigr).
\]
For the rough terms \(\Psi(Y,\uZ)+\lambda\), applying \eqref{eq:multiplication} to \(Y\in L^8(0,T;\cB^{1/16}_{16})\) gives \(\|Y^2\|_{L^4(0,T;\cB^{1/16}_8)}\le C\|Y\|_{L^8(0,T;\cB^{1/16}_{16})}^2\). Since \(\frac{1}{16}-\kappa = \frac{3}{64} > 0\), a second application of \eqref{eq:multiplication} with \(Z\in C([0,T];\cC^{-\kappa})\), combined with \(\cB^{-\kappa}_8(\T^2)\hookrightarrow\cC^{-1/4-\kappa}(\T^2)\) from \eqref{eq:prelim-besov-embed}, yields
\[
  \|Y^2 Z\|_{L^4(0,T;\cC^{-1/4-\kappa})}
  \le C\|Y^2 Z\|_{L^4(0,T;\cB^{-\kappa}_8)}
  \le C\|Y^2\|_{L^4(0,T;\cB^{1/16}_8)}\|Z\|_{C([0,T];\cC^{-\kappa})}.
\]
The linear and pure Wick terms in \(\Psi(Y,\uZ)\), as well as \(\lambda\in H^1(\T^2)\hookrightarrow\cC^0(\T^2)\hookrightarrow\cC^{-1/4-\kappa}(\T^2)\), obey the same bound, giving \(\|\Psi(Y,\uZ)+\lambda\|_{L^4(0,T;\cC^{-1/4-\kappa})}\le C(N_T(Y_0,\uZ))\).

In the mild representation
\begin{equation}\label{eq:Y-mild-representation}
  Y(t) = T_t Y_0 + \frac{1}{2}\int_0^t T_{t-u}\Delta\bigl(Y(u)^3-a Y(u)^2-b Y(u)\bigr)\dd u
         + \frac{1}{2}\int_0^t T_{t-u}\Delta\bigl(\Psi(Y(u),\uZ(u))+\lambda\bigr)\dd u,
\end{equation}
the biharmonic semigroup estimate \eqref{eq:Schauder-with-Lap} into \(\cC^{1/4}\) produces time-singularity exponents
\[
  \frac{2 + \frac{1}{4} + \frac{3}{16}}{4} = \frac{39}{64} < \frac{5}{8} = 1 - \frac{3}{8},
  \qquad
  \frac{2 + \frac{1}{4} + \frac{1}{4} + \kappa}{4} = \frac{161}{256} < \frac{3}{4} = 1 - \frac{1}{4}.
\]
Applying H\"older's inequality in time (with conjugate exponents for \(L^{8/3}\) and \(L^4\), respectively, uniformly for \(0<T\le 2\)) and adding \(\sup_{0\le t\le T}\|T_t Y_0\|_{\cC^{1/4}}\le C\|Y_0\|_{\cC^{1/4}}\) gives \eqref{eq:needed-bound} for smooth solutions.

\emph{Step 2.} We now approximate the data smoothly and pass to the energy solution \(Y\). Let \(Y\) be the unique energy solution of \eqref{eq:translated-Y-pde} on \([0,T]\) with \(Y_0\in\cC^{1/4}_0\cap H^{-s}_0\). Approximate the data smoothly via \(Y_{0,m}:=S_m Y_0\to Y_0\) in \(\cC^{1/4}_0\cap H^{-s}_0\) (recall \(\cC^{1/4}_0\) is the completion of \(C^\infty_0(\T^2)\)), \(\lambda_m:=S_m\lambda\to\lambda\) in \(H^1\), and \(\uZ_{(m)}\to\uZ\) in \(C([0,T];\cC^{-\kappa})^3\), discarding finitely many terms and relabeling so that \(\sup_{m\ge 1}N_T(Y_{0,m},\uZ_{(m)})\le N_T(Y_0,\uZ)+1\) (with \(\lambda_m\) in place of \(\lambda\)). For each fixed \(m\ge 1\), standard parabolic PDE theory (or Banach fixed point for the Duhamel map \eqref{eq:Y-mild-representation}, which is locally Lipschitz from \(C([0,h];\cC^{1/4}_0)\) into itself with contraction factor \(O(h^{1-(2+1/4+\kappa)/4})\) on bounded balls of \(\cC^{1/4}_0\)) provides a unique maximal smooth solution \(Y^{(m)}\) on \([0,T^*_m)\subset[0,T]\) satisfying the blow-up alternative: if \(T^*_m\le T\), then \(\limsup_{t\uparrow T^*_m}\|Y^{(m)}(t)\|_{\cC^{1/4}}=\infty\). On every closed subinterval \([0,T']\subset[0,T^*_m)\), Step~1 applies to \(Y^{(m)}\) and gives \(\sup_{0\le u\le T'}\|Y^{(m)}(u)\|_{\cC^{1/4}}\le C(N_T(Y_0,\uZ)+1)<\infty\) independently of \(T'\). This rules out blow-up before \(T\), so \(Y^{(m)}\) exists smoothly on the entire interval \([0,T]\) and satisfies \eqref{eq:needed-bound}, \eqref{eq:Y2-L2}, and \eqref{eq:Y2-Htheta} uniformly in \(m\).

Finally, \(Y^{(m)}\) also satisfies the uniform \(H^{-1}_0\) energy bound \eqref{eq:finite-horizon-energy} and time-derivative bound \eqref{eq:time-deriv-bound} on \([0,T]\). Repeating the Aubin--Lions compactness argument of Step~1 of Theorem~\ref{thm:cocycle} and invoking uniqueness of the energy solution \(Y\) of \eqref{eq:translated-Y-pde} shows that \(Y^{(m)}\to Y\) weakly in \(H^{-1}_0\) at every time and strongly in \(L^2((0,T)\times\T^2)\), while \(Y^{(m)}\) and \((Y^{(m)})^2\) converge strongly in \(L^1(0,T;\cB^\kappa_{1,1})\). At each time every Fourier coefficient converges, so passing to the limit in each dyadic block \(\Delta_j Y^{(m)}\) yields the uniform \(\cC^{1/4}\) bound in \eqref{eq:needed-bound} (in particular, \(Y\) is uniformly bounded in \(\cC^{1/8}\), hence in \(L^{32}\cap\cB^{1/16}_{16}\), on \([0,T]\)). Moreover, testing the weak formulation \eqref{eq:weak-formulation} of \(Y\) on \([0,t-\varepsilon]\) against the smooth time-dependent test function \(u\mapsto T_{t-u}\psi\) (\(\psi\in C^\infty(\T^2)\)) and letting \(\varepsilon\downarrow 0\) verifies that \(Y\) satisfies the mild identity \eqref{eq:Y-mild-representation} on \([0,T]\). Since \(t\mapsto T_t Y_0\) is continuous in \(\cC^{1/4}_0\) and the strict inequalities \(\frac{39}{64}<\frac{5}{8}\) and \(\frac{161}{256}<\frac{3}{4}\) allow one to truncate both Duhamel integrals near the upper endpoint \(t\), we conclude that \(Y\in C([0,T];\cC^{1/4}_0(\T^2))\) and \eqref{eq:needed-bound} holds at every \(u\in[0,T]\).
\end{proof}

\subsection{Proof of Theorem~\ref{thm:translated-regularity}}

\begin{proof}[Proof of Theorem~\ref{thm:translated-regularity}]
Fix \(\omega\in\Omega_*\) and keep the exponents \(\kappa=1/64\) and \(s=1/32\) from \eqref{eq:fixed-exponents}. For any pullback time \(t\ge 3\) and initial state \(\phi_0\in H^{-1}_0(\T^2)\), write
\[
  Y(u) := U(u,-t;\omega)\phi_0 - Z(u,\omega),
  \qquad u\in[-t,0],
\]
so that \(U(0,-t;\omega)\phi_0 = \varphi(t,\theta_{-t}\omega)\phi_0 = Y(0)+Z(0,\omega)\) by \eqref{eq:cocycle-and-pullback}.

\emph{Step 1.} We first prove uniform pullback absorption in \(H^{-s}_0(\T^2)\). By the pullback absorption bound \eqref{eq:new-absorption} of Proposition~\ref{prop:pullback-absorption}, the integral \(\int_{-2}^{-3/2}\|Y(u)\|_{H^1}^2\dd u\) on the subinterval \([-2,-3/2]\) (of length \(1/2\)) is uniformly bounded for all \(t\ge 3\) and \(\phi_0\in H^{-1}_0\). By averaging over this interval, there exists a trajectory-dependent time \(r_0=r_0(t,\phi_0,\omega)\in[-2,-3/2]\) such that
\[
  \|Y(r_0)\|_{H^1}^2 \le 2\int_{-2}^{-3/2}\|Y(u)\|_{H^1}^2\dd u
  \le C\bigl(1 + M_{[-3,0]}(\omega)\bigr).
\]
Notice that \(r_0\in[-2,-3/2]\) implies \([r_0,0]\subset[-3,0]\) has length \(-r_0\in[3/2,2]\le 2\), and \(\|Y(r_0)\|_{H^{-1}}\le\|Y(r_0)\|_{H^{-s}}\le\|Y(r_0)\|_{H^1}\). Translating \([r_0,0]\) to \([0,-r_0]\) and applying Proposition~\ref{prop:HminusS} with \(T_0=2\) (bounding the norm of \(\uZ\) on \([r_0,0]\) by its norm on the fixed window \([-3,0]\)), we obtain an \(\cF\)-measurable random variable \(R_s(\omega)>0\), expressed as a deterministic increasing function of \(\|\lambda\|_{H^1}\) and \(\|\uZ(\cdot,\omega)\|_{C([-3,0];\cC^{-\kappa})}\) and hence independent of \(r_0\), \(t\ge 3\), and \(\phi_0\in H^{-1}_0\), such that
\begin{equation}\label{eq:new-final-window-Hs}
  \sup_{r_0\le u\le 0}\|Y(u)\|_{H^{-s}}^2 + \int_{r_0}^0 \|Y(u)\|_{H^{2-s}}^2\dd u
  \le R_s(\omega).
\end{equation}

\emph{Step 2.} We next establish uniform \(\cC^{1/4}\) and \(\cC^\gamma\) bounds for the translated pullback trajectories. Recall that \(r_0\in[-2,-3/2]\) in \eqref{eq:new-final-window-Hs} satisfies \([-5/4,-1]\subset[r_0,0]\). By averaging \(\|Y(u)\|_{H^{2-s}}^2\) over \([-5/4,-1]\) (an interval of length \(1/4\)), there exists a second time \(r_1=r_1(t,\phi_0,\omega)\in[-5/4,-1]\) such that
\[
  \|Y(r_1)\|_{H^{2-s}}^2
  \le 4\int_{-5/4}^{-1}\|Y(u)\|_{H^{2-s}}^2\dd u
  \le 4R_s(\omega).
\]
Since \(s=1/32\), the two-dimensional Besov embedding \eqref{eq:prelim-besov-embed} yields \(H^{2-s}=\cB^{2-s}_{2,2}\hookrightarrow\cB^{1-s}_{\infty,2}\hookrightarrow\cC^{1/4}\) (as \(1-s=31/32>1/4\)), so \(\|Y(r_1)\|_{\cC^{1/4}}+\|Y(r_1)\|_{H^{-s}}\le C R_s(\omega)^{1/2}\). Translate the interval \([r_1,0]\) (whose length satisfies \(1\le -r_1\le 5/4\le 2\)) to \([0,-r_1]\) with initial condition \(Y_0:=Y(r_1)\). Because \([r_1,0]\subset[-3,0]\), the quantity \eqref{eq:raw-restart-amplitude} satisfies
\[
  N_{-r_1}\bigl(Y(r_1),\uZ(r_1+\cdot,\omega)\bigr)
  \le 1 + \|\lambda\|_{H^1} + \|\uZ(\cdot,\omega)\|_{C([-3,0];\cC^{-\kappa})} + C R_s(\omega)^{1/2},
\]
whose right-hand side is independent of \(r_1\), \(t\ge 3\), and \(\phi_0\in H^{-1}_0\). Applying Proposition~\ref{prop:Y-holder} on \([0,-r_1]\) and noting that \([-1/2,0]\subset[r_1,0]\) for every \(r_1\in[-5/4,-1]\), we obtain an \(\cF\)-measurable random variable \(R_{1/4}(\omega)>0\) such that
\begin{equation}\label{eq:new-final-window-holder}
  \sup_{t\ge 3}\sup_{\phi_0\in H^{-1}_0}\sup_{-1/2\le u\le 0}
    \bigl\|U(u,-t;\omega)\phi_0 - Z(u,\omega)\bigr\|_{\cC^{1/4}}
  \le R_{1/4}(\omega).
\end{equation}

Now let \(\gamma\in(0,2)\) be arbitrary, and choose \(\delta\in\bigl(0,\frac{1}{4}\wedge(2-\gamma)\bigr)\). By Lemma~\ref{lem:stationary-wick}, all three components of \(\uZ(\cdot,\omega)\) belong to \(C([-1/2,0];\cC^{-\delta}(\T^2))\) on \(\Omega_*\). Since \(\frac{1}{4}-\delta>0\), the Besov product bound \eqref{eq:multiplication} together with \(H^1(\T^2)\hookrightarrow\cC^{-\delta}(\T^2)\) (Lemma~\ref{lem:prelim-embeddings}) and \eqref{eq:new-final-window-holder} implies that on \([-1/2,0]\), the lower-order term \(G(u):=Y(u)^3-a Y(u)^2-b Y(u)+\Psi(Y(u),\uZ(u,\omega))+\lambda\) satisfies
\[
  \sup_{-1/2\le u\le 0}\|G(u)\|_{\cC^{-\delta}}
  \le C\bigl(1 + R_{1/4}(\omega)\bigr)^3\bigl(1 + \|\uZ(\cdot,\omega)\|_{C([-1/2,0];\cC^{-\delta})}\bigr)
      + C\|\lambda\|_{H^1}.
\]
Applying the mild formula on \([-1/2,0]\) at terminal time \(u=0\), namely
\[
  Y(0) = T_{1/2}Y(-1/2) + \frac{1}{2}\int_{-1/2}^0 T_{-u}\Delta G(u)\dd u,
\]
together with the biharmonic semigroup estimates \eqref{eq:Schauder-basic} and \eqref{eq:Schauder-with-Lap}, we obtain
\[
  \|Y(0)\|_{\cC^\gamma}
  \le C\|Y(-1/2)\|_{\cC^{1/4}}
      + C\left(\sup_{-1/2\le u\le 0}\|G(u)\|_{\cC^{-\delta}}\right)
        \int_0^{1/2}\tau^{-\frac{2+\gamma+\delta}{4}}\dd\tau.
\]
Since \(\delta<2-\gamma\), we have \(\frac{2+\gamma+\delta}{4}<1\), so the integral is finite. Setting \(R_\gamma(\omega)\) equal to the resulting measurable upper bound (and \(R_\gamma(\omega):=1\) on \(\Omega\setminus\Omega_*\)) proves \eqref{eq:new-shifted-bound}.

\emph{Step 3.} Finally, we deduce the compactness of \(\cA(\omega)-Z(0,\omega)\) in \(\cC^\gamma_0(\T^2)\) and of \(\cA(\omega)\) in \(\cC^{-\beta}_0(\T^2)\). Fix \(\gamma\in(0,2)\) and \(\omega\in\Omega_*\), and choose \(\gamma'\in(\gamma,2)\). By \eqref{eq:new-shifted-bound} applied with \(\gamma'\) at \(t=3\), the translated image \(B(\omega):=U(0,-3;\omega)H^{-1}_0 - Z(0,\omega)\) is bounded in \(\cC^{\gamma'}_0(\T^2)\) by \(R_{\gamma'}(\omega)\). By Lemma~\ref{lem:prelim-embeddings}, \(B(\omega)\) is precompact in \(\cC^\gamma_0(\T^2)\), so its \(\cC^\gamma_0\)-closure \(L_\gamma(\omega):=\overline{B(\omega)}^{\,\cC^\gamma_0}\) is compact in \(\cC^\gamma_0(\T^2)\). Since the canonical injection \(\iota:\cC^\gamma_0(\T^2)\hookrightarrow H^{-1}_0(\T^2)\) is continuous and injective, \(L_\gamma(\omega)\) is also compact (hence closed) in the Hausdorff space \(H^{-1}_0\), and \(\iota|_{L_\gamma(\omega)}:(L_\gamma(\omega),\|\cdot\|_{\cC^\gamma})\to(L_\gamma(\omega),\|\cdot\|_{H^{-1}})\) is a homeomorphism. Consequently, \(L_\gamma(\omega)=\overline{B(\omega)}^{\,H^{-1}_0}=K_3(\omega)-Z(0,\omega)\). Because \(\cA(\omega)-Z(0,\omega)\) is an \(H^{-1}_0\)-closed subset of \(K_3(\omega)-Z(0,\omega)=L_\gamma(\omega)\), it is closed in \((L_\gamma(\omega),\|\cdot\|_{\cC^\gamma})\) and therefore compact in \(\cC^\gamma_0(\T^2)\).
For \(t\ge 3\), both the translated pullback image and \(\cA(\omega)-Z(0,\omega)\) lie in \(L_\gamma(\omega)\). Since the inverse of \(\iota|_{L_\gamma(\omega)}\) is uniformly continuous on this compact set, translating \eqref{eq:global-pullback-attraction} by \(-Z(0,\omega)\) yields \eqref{eq:holder-pullback-attraction}.

Finally, for any \(\beta>0\), we have \(\cC^\gamma_0(\T^2)\hookrightarrow\cC^{-\beta}_0(\T^2)\) continuously and \(Z(0,\omega)\in\cC^{-\beta}_0(\T^2)\) by Lemma~\ref{lem:stationary-wick}. Since translation by \(Z(0,\omega)\) is an isometry of \(\cC^{-\beta}_0(\T^2)\), the image \(\cA(\omega) = \bigl(\cA(\omega)-Z(0,\omega)\bigr) + Z(0,\omega)\) is compact in \(\cC^{-\beta}_0(\T^2)\), and \eqref{eq:holder-pullback-attraction} immediately implies uniform pullback attraction in \(\cC^{-\beta}_0(\T^2)\) as well. This completes the proof of Theorem~\ref{thm:translated-regularity}.
\end{proof}

\section{Sample Measures and Pathwise Structure of the Canonical \texorpdfstring{\(\Phi^4_2\)}{Phi\_2\^{}4} Gibbs Measure}\label{sec:gibbs}

In \cite{RYZ}, R\"ockner, Yang, and Zhu showed via quasi-regular Dirichlet forms that in the symmetric case (\(a=b=0\), \(\lambda=0\)) the canonical (mean-zero) \(\Phi^4_2\) measure is the unique invariant measure of \eqref{eq:intro-spde}, with exponential mixing in total variation. Whereas Markovian ergodic theory describes the long-time convergence of the \emph{law} of solutions, the random pullback attractor \(\cA(\omega)\) from Theorem~\ref{thm:random-attractor} captures the \emph{quenched} (pathwise) structure for a fixed noise realization. In this section we prove Theorem~\ref{thm:gibbs-structure} for general \(a,b\in\R\) and \(\lambda\in H^1(\T^2)\): Subsection~\ref{subsec:feller-gibbs} establishes the Markov cocycle property and uniform tightness of the transition laws for \(t\ge 3\), and records the reversibility and invariance of \(\nu\) (proved via spectral Galerkin approximations in Appendix~\ref{app:gibbs-proof}), while Subsection~\ref{subsec:sample-coupling} derives the sample-measure disintegration on \(\cA(\omega)\) together with the stationary \(\cC^{2-}\) coupling with the Gaussian free field.

\subsection{Uniform tightness and invariance of the canonical \texorpdfstring{\(\Phi^4_2\)}{Phi\_2\^{}4} measure}\label{subsec:feller-gibbs}

For any interval \(J\subset\R\), let \(\cF_J\) denote the \(\PP\)-completion (within the \(\PP\)-completed Borel \(\sigma\)-field \(\overline{\cF}\)) of the \(\sigma\)-field generated by the Wiener increments \(\{W_u-W_v : u,v\in J\}\); in particular, we write \(\cF_{\le s}:=\cF_{(-\infty,s]}\) and \(\cF_{\ge s}:=\cF_{[s,\infty)}\), which are independent for every \(s\in\R\). For \(t\ge 0\) and any bounded Borel function \(f\in B_b(H^{-1}_0(\T^2))\), define the Feller semigroup
\begin{equation}\label{eq:markov-semigroup}
  \cP_t f(\phi) := \E\bigl[f\bigl(\varphi(t,\cdot)\phi\bigr)\bigr],
  \qquad \phi\in H^{-1}_0(\T^2),
\end{equation}
and write \(\cP_t(\phi,\cdot):=\operatorname{Law}(\varphi(t,\cdot)\phi)\) for the transition probability kernel on \(H^{-1}_0(\T^2)\).

\begin{proposition}\label{prop:feller-tightness}
The random dynamical system \(\varphi\) is a Markov cocycle. That is, for every \(s\in\R\) and \(t\ge 0\), there exists a full-measure set \(\widetilde{\Omega}_{s,t}\subset\Omega_*\) such that \((\phi,\omega)\mapsto U(s+t,s;\omega)\phi=\varphi(t,\theta_s\omega)\phi\) coincides on \(H^{-1}_0(\T^2)\times\widetilde{\Omega}_{s,t}\) with a \(\mathcal{B}(H^{-1}_0)\otimes\cF_{[s,s+t]}\)-measurable map, and is therefore independent of \(\cF_{\le s}\). Consequently, \((\cP_t)_{t\ge 0}\) is a Feller Markov semigroup on \(H^{-1}_0(\T^2)\). Moreover, for every \(\beta>0\), the family of transition probabilities
\begin{equation}\label{eq:global-uniform-tightness}
  \bigl\{\cP_t(\phi,\cdot) : t\ge 3,\ \phi\in H^{-1}_0(\T^2)\bigr\}
\end{equation}
is uniformly tight on \(\cC^{-\beta}_0(\T^2)\) (and hence on \(H^{-1}_0(\T^2)\)). In particular, every invariant probability measure of \((\cP_t)_{t\ge 0}\) on \(H^{-1}_0(\T^2)\) is concentrated on \(\bigcap_{\beta>0}\cC^{-\beta}_0(\T^2)\).
\end{proposition}

\begin{proof}
Fix \(s\in\R\) and \(t\ge 0\); by the shift relation \(U(s+t,s;\omega)\phi=\varphi(t,\theta_s\omega)\phi\), it suffices to verify \(\cF_{[0,t]}\)-measurability at \(s=0\). For each deterministic \(z\in H^{-1}_0(\T^2)\), Proposition~\ref{prop:zero-initial-comparison} identifies \(\varphi(t,\omega)z\) almost surely with \(\widetilde{Y}(t,\omega)+Z_{0,t}(\omega)\), where \(\widetilde{Y}(\cdot,\omega)\) is the unique energy solution of \eqref{eq:zero-start-remainder} with \(\widetilde{Y}(0)=z\), driven solely by the non-stationary Wick triple \(({:}Z_{0,\tau}^k{:}_\tau)_{\tau\in[0,t]}\) and the deterministic function \(\mathfrak{c}(\tau)\). Because \(({:}Z_{0,\tau}^k{:}_\tau)_{\tau\in[0,t]}\) is the \(L^2(\Omega;C([0,t];\cC^{-\kappa}))^3\) limit of smooth functionals of \((W_\tau-W_0)_{\tau\in[0,t]}\), Step~4 of the proof of Theorem~\ref{thm:cocycle} applied to the corresponding Galerkin scheme shows that \(\omega\mapsto\varphi(t,\omega)z\) agrees \(\PP\)-almost surely with an \(\cF_{[0,t]}\)-measurable map \(\widetilde{\Phi}_t(z,\omega)\). Fixing a countable dense subset \(D_0\subset H^{-1}_0(\T^2)\), we find a single set \(\widetilde{\Omega}_{0,t}\subset\Omega_*\) with \(\PP(\widetilde{\Omega}_{0,t})=1\) on which \(\varphi(t,\omega)z=\widetilde{\Phi}_t(z,\omega)\) holds simultaneously for all \(z\in D_0\). For an arbitrary \(\phi\in H^{-1}_0(\T^2)\), choosing \(z_m=z_m(\phi)\) as the first point in a fixed enumeration of \(D_0\) within \(1/m\) of \(\phi\) (a Borel map) and using pathwise continuity of \(\phi\mapsto\varphi(t,\omega)\phi\) on \(\Omega_*\), we obtain \(\varphi(t,\omega)\phi=\lim_{m\to\infty}\widetilde{\Phi}_t(z_m,\omega)\) for all \((\phi,\omega)\in H^{-1}_0\times\widetilde{\Omega}_{0,t}\); setting this limit to \(0\) where it fails to exist yields a jointly \(\mathcal{B}(H^{-1}_0)\otimes\cF_{[0,t]}\)-measurable version.

For \(s,t\ge 0\) and \(f\in B_b(H^{-1}_0)\), the cocycle identity \(\varphi(t+s,\omega)\phi=\varphi(t,\theta_s\omega)(\varphi(s,\omega)\phi)\), the \(\cF_{[0,s]}\)-measurability of \(\varphi(s,\cdot)\phi\), and the independence of \(\cF_{[s,s+t]}\) from \(\cF_{[0,s]}\) yield \(\cP_{t+s}f(\phi)=\E[(\cP_t f)(\varphi(s,\cdot)\phi)]=\cP_s(\cP_t f)(\phi)\) (and hence \(\cP_{t+s}=\cP_t\cP_s\) by symmetry of \(s\) and \(t\)). If \(f\in C_b(H^{-1}_0)\), continuity of \((t,\phi)\mapsto\varphi(t,\omega)\phi\) on \([0,\infty)\times H^{-1}_0\) for every \(\omega\in\Omega_*\) and dominated convergence imply that \(\cP_t f\in C_b(H^{-1}_0)\) and \(\cP_t f(\phi)\to f(\phi)\) as \(t\downarrow 0\), establishing the Feller property.

To prove uniform tightness \eqref{eq:global-uniform-tightness}, fix \(\beta>0\) and choose \(\gamma\in(0,2)\) and \(\beta'\in(0,\beta\wedge 1)\). Since \(\theta_{-t}\) preserves \(\PP\), for every \(t\ge 3\), \(\phi\in H^{-1}_0(\T^2)\), and Borel set \(B\subset H^{-1}_0(\T^2)\), we have
\[
  \cP_t(\phi,B)
  = \PP\bigl(\varphi(t,\omega)\phi\in B\bigr)
  = \PP\bigl(\varphi(t,\theta_{-t}\omega)\phi\in B\bigr).
\]
Given \(\varepsilon>0\), choose \(M>0\) large enough that \(\PP(R_\gamma\le M)\ge 1-\varepsilon/2\) and \(\PP(\|Z(0)\|_{\cC^{-\beta'}}\le M)\ge 1-\varepsilon/2\), where \(R_\gamma\) is the measurable radius from \eqref{eq:new-shifted-bound}. Choose \(\beta''\in(\beta',\beta\wedge 1)\) and define
\[
  \mathcal{K}_\varepsilon
  := \overline{\bigl\{v+z : v\in\cC^\gamma_0(\T^2),\ z\in\cC^{-\beta'}_0(\T^2),\ \|v\|_{\cC^\gamma}\le M,\ \|z\|_{\cC^{-\beta'}}\le M\bigr\}}^{\,\cC^{-\beta''}_0}.
\]
By Lemma~\ref{lem:prelim-embeddings}, both balls are relatively compact in \(\cC^{-\beta''}_0(\T^2)\), so \(\mathcal{K}_\varepsilon\) is compact in \(\cC^{-\beta''}_0(\T^2)\) and, by continuous embedding for \(\beta''<\beta\wedge 1\), also compact in \(\cC^{-\beta}_0(\T^2)\) and in \(H^{-1}_0(\T^2)\). By \eqref{eq:new-shifted-bound}, on the event \(\{R_\gamma\le M\}\cap\{\|Z(0)\|_{\cC^{-\beta'}}\le M\}\) of probability at least \(1-\varepsilon\), we have \(\varphi(t,\theta_{-t}\omega)\phi = (\varphi(t,\theta_{-t}\omega)\phi-Z(0,\omega))+Z(0,\omega)\in\mathcal{K}_\varepsilon\) simultaneously for all \(t\ge 3\) and all \(\phi\in H^{-1}_0(\T^2)\). Hence \(\inf_{t\ge 3,\,\phi\in H^{-1}_0}\cP_t(\phi,\mathcal{K}_\varepsilon)\ge 1-\varepsilon\). Finally, if \(\rho\) is any invariant probability measure of \((\cP_t)_{t\ge 0}\), then \(\rho(\mathcal{K}_\varepsilon)=\int_{H^{-1}_0}\cP_3(\phi,\mathcal{K}_\varepsilon)\,\rho(\dd\phi)\ge 1-\varepsilon\) for every \(\varepsilon>0\), so \(\rho(\cC^{-\beta}_0(\T^2))=1\) for all \(\beta>0\); intersecting over \(\beta=1/m\) (\(m\in\N\)) completes the proof.
\end{proof}

\begin{remark}
In \cite[Theorem~6.6]{RYZ}, existence of an invariant measure on \(H^{-1}_0(\T^2)\) was proved by applying Chebyshev's inequality to Ces\`aro time averages \(\frac{1}{t}\int_0^t \cP_s(\phi,\cdot)\dd s\), with an initial-state-dependent contribution of order \((1+\|\phi\|_{H^{-1}}^2)/t\) to the tail estimate (while \cite[(6.9)]{RYZ} bounds the \(H^{-1}\) second moment uniformly over initial states at positive times, tightness there uses time-integrated spatial regularity). Proposition~\ref{prop:feller-tightness} strengthens this to \emph{instantaneous} tightness at every fixed time \(t\ge 3\), uniformly over all \(\phi\in H^{-1}_0(\T^2)\) without any initial moment condition or time averaging, and directly in the H\"older--Besov topologies \(\cC^{-\beta}_0(\T^2)\) for all \(\beta>0\).
\end{remark}

We next recall the canonical \(\Phi^4_2\) Gibbs measure \(\nu\) in \eqref{eq:intro-gibbs}. Under the law \(\mu=\mathcal{N}(0,(-\Delta)^{-1})\) of the \(H^{-1}_0(\T^2)\)-valued mean-zero Gaussian free field, Mehler's Hermite covariance identity and Gaussian hypercontractivity \cite{Nel73,Sim74} imply that for every \(m\in\N\), \(p\in[1,\infty)\), and \(\kappa>0\), the mollified Hermite polynomials \(H_m(\rho_\varepsilon*\phi;c_\varepsilon)\) (with \(c_\varepsilon\) as in \eqref{eq:intro-c-eps}) converge as \(\varepsilon\downarrow 0\) in \(L^p(\mu;\cC^{-\kappa}(\T^2))\) to the \(m\)-th Wick power \({:}\phi^m{:}\) (see \cite[Chapter~V]{Sim74}, \cite[Lemma~3.2]{RYZ}, and \cite[Section~5]{MW}). For \(a,b\in\R\) and \(\lambda\in H^1(\T^2)\), define the renormalized Ginzburg--Landau interaction potential on \((H^{-1}_0(\T^2),\mu)\) by
\begin{equation}\label{eq:gibbs-potential}
  V(\phi) := \int_{\T^2}\Bigl(\frac{1}{4}{:}\phi^4{:} - \frac{a}{3}{:}\phi^3{:} - \frac{b}{2}{:}\phi^2{:} + \lambda\phi\Bigr)\dd x,
\end{equation}
and consider the associated canonical \(\Phi^4_2\) Gibbs measure \(\nu(\dd\phi):=\mathcal{Z}^{-1}e^{-V(\phi)}\,\mu(\dd\phi)\), where \(\mathcal{Z}:=\int_{H^{-1}_0}e^{-V(\phi)}\,\mu(\dd\phi)\).

\begin{proposition}\label{prop:gibbs-invariance}
We have \(e^{-V}\in\bigcap_{p\in[1,\infty)}L^p(\mu)\), so \(\mathcal{Z}\in(0,\infty)\) and \(\nu\) is a well-defined probability measure mutually absolutely continuous with respect to \(\mu\). Moreover, \(\nu\) is reversible and invariant for \((\cP_t)_{t\ge 0}\): for all \(t\ge 0\) and \(f,g\in B_b(H^{-1}_0(\T^2))\),
\begin{equation}\label{eq:gibbs-reversibility}
  \int_{H^{-1}_0} g(\phi)\,\cP_t f(\phi)\,\nu(\dd\phi)
  = \int_{H^{-1}_0} f(\phi)\,\cP_t g(\phi)\,\nu(\dd\phi),
  \qquad
  \int_{H^{-1}_0} \cP_t f(\phi)\,\nu(\dd\phi) = \int_{H^{-1}_0} f(\phi)\,\nu(\dd\phi).
\end{equation}
\end{proposition}

For the symmetric case \(a=b=0\) and \(\lambda=0\), reversibility and invariance (as well as uniqueness and exponential mixing) of \(\nu\) were proved in \cite[Sections~5--6]{RYZ} via quasi-regular Dirichlet forms; for general \(a,b\in\R\) and \(\lambda\in H^1(\T^2)\), a self-contained spectral Galerkin proof of Proposition~\ref{prop:gibbs-invariance} is provided in Appendix~\ref{app:gibbs-proof}.

\begin{remark}[Conserved mass sectors]\label{rem:mass-sectors}
Unlike the Dirichlet-form proof of \cite[Section~5]{RYZ} for \(a=b=0\) and \(\lambda=0\), Proposition~\ref{prop:gibbs-invariance} covers all \(a,b\in\R\) and \(\lambda\in H^1(\T^2)\). On any fixed-mass hyperplane \(H^{-1}_m(\T^2):=\{\phi\in H^{-1}(\T^2):\,(2\pi)^{-2}\langle\phi,1\rangle=m\}\), shifting \(\phi=m+\widetilde{\phi}\) changes \((a,b)\) to \((a-3m,b+2am-3m^2)\) modulo constants annihilated by \(\Delta\), yielding canonical \(\Phi^4_2\) Gibbs measures \((\nu_m)_{m\in\R}\) and fiberwise attractors \(\cA_m(\omega)=m+\widetilde{\cA}_m(\omega)\), where \(\widetilde{\cA}_m\) is the random pullback attractor of the mean-zero equation with the shifted parameters and the same \(\lambda\).
\end{remark}

\subsection{Sample measures, attractor support, and \texorpdfstring{\(\cC^{2-}\)}{C\^{}\{2-\}} coupling}\label{subsec:sample-coupling}

Recall that a map \(\rho_\bullet:\omega\mapsto\rho_\omega\) from \(\Omega\) into the Polish space \(\mathcal{P}(H^{-1}_0(\T^2))\) of Borel probability measures (equipped with the topology of weak convergence) is called a \emph{random probability measure} if \(\omega\mapsto\rho_\omega(B)\) is \(\overline{\cF}\)-measurable for every \(B\in\mathcal{B}(H^{-1}_0(\T^2))\); it is called \emph{cocycle-invariant} for \(\varphi\) if \(\varphi(t,\omega)_*\rho_\omega=\rho_{\theta_t\omega}\) \(\PP\)-almost surely for every \(t\ge 0\) \cite{CF94,Cra02}.

\begin{theorem}\label{thm:sample-measures}
Let \(\nu\) be the canonical \(\Phi^4_2\) Gibbs measure from Proposition~\ref{prop:gibbs-invariance} (or, more generally, any invariant probability measure of \((\cP_t)_{t\ge 0}\) on \(H^{-1}_0(\T^2)\)).
\begin{enumerate}[label=\textup{(\roman*)}]
\item There exists a unique (up to \(\PP\)-null sets) \(\cF_{\le 0}\)-measurable cocycle-invariant random probability measure \(\omega\mapsto\nu_\omega\in\mathcal{P}(H^{-1}_0(\T^2))\) satisfying the disintegration identity
  \begin{equation}\label{eq:gibbs-disintegration}
    \nu(B) = \int_\Omega \nu_\omega(B)\,\PP(\dd\omega)
    \qquad \text{for all } B\in\mathcal{B}\bigl(H^{-1}_0(\T^2)\bigr),
  \end{equation}
  such that along every deterministic sequence \(t_n\to\infty\), one has \(\PP\)-almost surely
  \begin{equation}\label{eq:sample-measure-limit}
    \varphi(t_n,\theta_{-t_n}\omega)_*\nu \longrightarrow \nu_\omega
    \qquad \text{weakly in } \cC^{-\beta}_0(\T^2) \text{ for every } \beta>0 \text{ (and in } H^{-1}_0(\T^2)\text{)}.
  \end{equation}
  In particular, the joint law \(\mathbf{Q}(\dd\omega,\dd\phi):=\PP(\dd\omega)\,\nu_\omega(\dd\phi)\) on \(\Omega\times H^{-1}_0(\T^2)\) has state marginal \(\nu\) and \(\cF_{\le 0}\)-measurable disintegration \(\nu_\omega\).
\item Every cocycle-invariant random probability measure \(\rho_\bullet\) for \(\varphi\) on \(H^{-1}_0(\T^2)\) is almost surely supported on the global random pullback attractor:
  \begin{equation}\label{eq:support-in-attractor}
    \operatorname{supp}(\rho_\omega) \subseteq \cA(\omega)
    \qquad \PP\text{-a.s.}
  \end{equation}
  In particular, \(\operatorname{supp}(\nu_\omega)\subseteq\cA(\omega)\) \(\PP\)-almost surely.
\end{enumerate}
\end{theorem}

\begin{proof}
We first prove~\textup{(i)}, adapting the martingale argument of Crauel \cite[Section~4]{CF94}, \cite[Chapter~6]{Cra02} and upgrading the topology via our compact absorbing sets from Sections~\ref{sec:attractor} and~\ref{sec:regularity}. For \(t\ge 0\), set \(\nu_t(\omega):=\varphi(t,\theta_{-t}\omega)_*\nu\) and \(\mathcal{G}_t:=\cF_{[-t,0]}\), so that \((\mathcal{G}_t)_{t\ge 0}\) is an increasing filtration with \(\bigvee_{t\ge 0}\mathcal{G}_t=\cF_{\le 0}\). By Proposition~\ref{prop:feller-tightness} (applied at \(s=-t\)), \(\langle\nu_t,f\rangle=\int_{H^{-1}_0}f(\varphi(t,\theta_{-t}\omega)\phi)\,\nu(\dd\phi)\) is \(\mathcal{G}_t\)-measurable for every \(f\in C_b(H^{-1}_0(\T^2))\). For \(h>0\), the cocycle identity gives \(\varphi(t+h,\theta_{-t-h}\omega)\phi = \varphi(t,\theta_{-t}\omega)\bigl(\varphi(h,\theta_{-t-h}\omega)\phi\bigr)\), where the map \(\phi'\mapsto\varphi(t,\theta_{-t}\omega)\phi'\) is \(\mathcal{G}_t\)-measurable while \(\varphi(h,\theta_{-t-h}\cdot)\phi\) is \(\cF_{[-t-h,-t]}\)-measurable and hence independent of \(\mathcal{G}_t\). Conditioning on \(\mathcal{G}_t\) and using the \(\cP_h\)-invariance of \(\nu\) yields
\[
  \E\bigl[\langle\nu_{t+h},f\rangle \bigm| \mathcal{G}_t\bigr](\omega)
  = \int_{H^{-1}_0} (\cP_h g_\omega)(\phi)\,\nu(\dd\phi)
  = \int_{H^{-1}_0} g_\omega(\phi)\,\nu(\dd\phi)
  = \langle\nu_t(\omega),f\rangle,
\]
where \(g_\omega(\phi'):=f(\varphi(t,\theta_{-t}\omega)\phi')\in C_b(H^{-1}_0)\). Thus \((\langle\nu_t,f\rangle)_{t\ge 0}\) is a bounded \(\mathcal{G}_t\)-martingale with constant expectation \(\E[\langle\nu_t,f\rangle]=\int\cP_t f\dd\nu=\int f\dd\nu\).

Recall from Sections~\ref{sec:attractor} and~\ref{sec:regularity} that for every \(\omega\in\Omega_*\) and \(t\ge 3\), the entire image \(\varphi(t,\theta_{-t}\omega)H^{-1}_0=U(0,-t;\omega)H^{-1}_0\) is contained in the compact set \(K_3(\omega)\subset H^{-1}_0(\T^2)\), which is also compact in \(\cC^{-\beta}_0(\T^2)\) for every \(\beta>0\). Consequently, \(\nu_t(\omega)(K_3(\omega))=1\) for all \(t\ge 3\) and \(\omega\in\Omega_*\). Let \(\mathcal{D}\subset C_b(H^{-1}_0(\T^2))\) be the countable \(\mathbb{Q}\)-algebra generated by \(1\) and \(\{\cos(q\langle\cdot,e_{k,\sigma}\rangle),\sin(q\langle\cdot,e_{k,\sigma}\rangle) : q\in\mathbb{Q},\,k\in\Z^2_+,\,\sigma\in\{+,-\}\}\). These functions separate points, so by the Stone--Weierstrass theorem, \(\mathcal{D}|_{K_3(\omega)}\) is dense in \(C(K_3(\omega))\) for every \(\omega\in\Omega_*\). Applying Doob's martingale convergence theorem first along \(n\in\N\) produces an \(\cF_{\le 0}\)-measurable limit \(L_f\) in \(L^1(\Omega)\) and \(\PP\)-almost surely simultaneously for all \(f\in\mathcal{D}\). For any deterministic sequence \(t_n\to\infty\), enumerating \(\N\cup\{t_n:n\ge 1\}\) in increasing order shows by Doob's theorem that the bounded martingale converges along this combined sequence, and its integer subsequence identifies the limit as \(L_f\); hence \(\langle\nu_{t_n},f\rangle\to L_f\) in \(L^1(\Omega)\) and \(\PP\)-almost surely for all \(f\in\mathcal{D}\). On the full-measure intersection where convergence holds for all \(f\in\mathcal{D}\), tightness of \((\nu_{t_n}(\omega))_{n\ge 1}\) on the compact metric space \(K_3(\omega)\) (both in \(H^{-1}_0\) and in \(\cC^{-\beta}_0\) for every \(\beta>0\), since both topologies induce the same compact Hausdorff topology on \(K_3(\omega)\)) and density of \(\mathcal{D}|_{K_3(\omega)}\) imply that \(\nu_{t_n}(\omega)\) converges weakly in \(H^{-1}_0(\T^2)\) and in \(\cC^{-\beta}_0(\T^2)\) (\(\forall\beta>0\)) to a unique probability measure \(\nu_\omega\) concentrated on \(K_3(\omega)\) (defining \(\nu_\omega\) as the integer-time weak limit wherever it exists and as \(\nu\) elsewhere yields an \(\cF_{\le 0}\)-measurable random probability measure). Taking expectations in \(\langle\nu_n,f\rangle\to\langle\nu_\bullet,f\rangle\) yields \eqref{eq:gibbs-disintegration}. For \(s\ge 0\), continuity of \(\varphi(s,\omega)\) on \(H^{-1}_0\) gives
\[
  \varphi(s,\omega)_*\nu_\omega
  = \lim_{n\to\infty}\varphi(s,\omega)_*\varphi(n,\theta_{-n}\omega)_*\nu
  = \lim_{n\to\infty}\varphi(n+s,\theta_{-(n+s)}\theta_s\omega)_*\nu
  = \nu_{\theta_s\omega}
  \qquad \PP\text{-a.s.},
\]
where the penultimate equality uses \(\theta_{-n}\omega=\theta_{-(n+s)}(\theta_s\omega)\) and the last equality applies \eqref{eq:sample-measure-limit} along \(t_n=n+s\) at \(\theta_s\omega\). If \(\widetilde{\nu}_\bullet\) is any other \(\cF_{\le 0}\)-measurable cocycle-invariant measure with \(\int_\Omega\widetilde{\nu}_\omega\dd\PP=\nu\), conditioning \(\varphi(n,\theta_{-n}\omega)_*\widetilde{\nu}_{\theta_{-n}\omega}=\widetilde{\nu}_\omega\) on \(\mathcal{G}_n\) and using independence of \(\widetilde{\nu}_{\theta_{-n}\cdot}\) (which is \(\cF_{\le -n}\)-measurable) from \(\mathcal{G}_n=\cF_{[-n,0]}\) gives \(\langle\nu_n,f\rangle=\E[\langle\widetilde{\nu}_\bullet,f\rangle\mid\mathcal{G}_n]\to\langle\widetilde{\nu}_\bullet,f\rangle\) \(\PP\)-a.s., whence \(\widetilde{\nu}_\omega=\nu_\omega\) \(\PP\)-a.s.

To prove~\textup{(ii)}, let \(\rho_\bullet\) be an arbitrary cocycle-invariant random probability measure on \(H^{-1}_0(\T^2)\). By cocycle invariance at integer steps \(n\in\N\), there is a full-measure set \(\Omega'\subset\Omega_*\) such that \(\rho_\omega=\varphi(n,\theta_{-n}\omega)_*\rho_{\theta_{-n}\omega}\) for all \(\omega\in\Omega'\) and \(n\in\N\). Fix \(\omega\in\Omega'\) and \(\varepsilon>0\), and let \(\mathcal{O}_\varepsilon(\cA(\omega)):=\{\phi\in H^{-1}_0 : \inf_{v\in\cA(\omega)}\|\phi-v\|_{H^{-1}}<\varepsilon\}\). By the uniform pullback attraction \eqref{eq:global-pullback-attraction} of the entire phase space in Theorem~\ref{thm:random-attractor}\textup{(ii)}, there exists \(N(\omega,\varepsilon)\in\N\) such that for every \(n\ge N(\omega,\varepsilon)\), we have \(\varphi(n,\theta_{-n}\omega)(H^{-1}_0(\T^2))\subseteq\mathcal{O}_\varepsilon(\cA(\omega))\), so that \(\varphi(n,\theta_{-n}\omega)^{-1}(\mathcal{O}_\varepsilon(\cA(\omega)))=H^{-1}_0(\T^2)\). Consequently, for \(n=N(\omega,\varepsilon)\),
\[
  \rho_\omega\Bigl(\overline{\mathcal{O}_\varepsilon(\cA(\omega))}^{\,H^{-1}_0}\Bigr)
  \ge \rho_\omega\bigl(\mathcal{O}_\varepsilon(\cA(\omega))\bigr)
  = \rho_{\theta_{-n}\omega}\Bigl(\varphi(n,\theta_{-n}\omega)^{-1}\bigl(\mathcal{O}_\varepsilon(\cA(\omega))\bigr)\Bigr)
  = \rho_{\theta_{-n}\omega}\bigl(H^{-1}_0(\T^2)\bigr) = 1.
\]
Intersecting over \(\varepsilon=1/k\) (\(k\in\N\)) and using closedness of the compact set \(\cA(\omega)\) in \(H^{-1}_0(\T^2)\) gives \(\rho_\omega(\cA(\omega))=1\) for every \(\omega\in\Omega'\), proving \eqref{eq:support-in-attractor}.
\end{proof}

Combining Theorem~\ref{thm:sample-measures} with the translated H\"older--Besov compactness of Theorem~\ref{thm:translated-regularity}, we obtain an explicit dynamical coupling between the canonical \(\Phi^4_2\) Gibbs measure \(\nu\) and the Gaussian free field \(\mu\).

\begin{theorem}\label{thm:gff-coupling}
On the product measurable space \(\widetilde{\Omega}:=\Omega\times H^{-1}_0(\T^2)\) endowed with the joint law \(\mathbf{Q}(\dd\omega,\dd\phi):=\PP(\dd\omega)\,\nu_\omega(\dd\phi)\) of Theorem~\ref{thm:sample-measures}, define the pair of random fields
\[
  \Phi(\omega,\phi) := \phi, \qquad
  \Psi_0(\omega,\phi) := Z(0,\omega).
\]
Then the following properties hold:
\begin{enumerate}[label=\textup{(\roman*)}]
\item One has \(\operatorname{Law}_{\mathbf{Q}}(\Phi)=\nu\) and \(\operatorname{Law}_{\mathbf{Q}}(\Psi_0)=\mu\). Moreover, \(\mathbf{Q}\)-almost surely, the nonlinear interaction remainder \(Y_*(\omega,\phi):=\Phi(\omega,\phi)-\Psi_0(\omega,\phi)\) belongs to the compact subset \(\cA(\omega)-Z(0,\omega)\) of \(\cC^\gamma_0(\T^2)\) for every \(\gamma\in(0,2)\), with
  \begin{equation}\label{eq:coupling-holder-bound}
    \|Y_*(\omega,\phi)\|_{\cC^\gamma} \le R_\gamma(\omega)
    \qquad \mathbf{Q}\text{-a.s.}
  \end{equation}
  In particular, \(Y_*\in C^1(\T^2)\cap H^1_0(\T^2)\) \(\mathbf{Q}\)-almost surely, strictly more regular than the Cameron--Martin space \(H^1_0(\T^2)\) of \(\mu\).
\item  For every \(\kappa\in(0,1/4)\), the Wick powers \({:}\Phi^2{:}\) and \({:}\Phi^3{:}\) (defined in \(L^p(\nu;\cC^{-\kappa}(\T^2))\) with respect to the covariance \((-\Delta)^{-1}\)) satisfy \(\mathbf{Q}\)-almost surely in \(\cC^{-\kappa}(\T^2)\) the exact pathwise identities
  \begin{equation}\label{eq:coupling-wick-binomial}
    {:}\Phi^2{:} = {:}Z^2{:}(0,\omega) + 2Y_*\Psi_0 + Y_*^2,
    \qquad
    {:}\Phi^3{:} = {:}Z^3{:}(0,\omega) + 3Y_*{:}Z^2{:}(0,\omega) + 3Y_*^2\Psi_0 + Y_*^3.
  \end{equation}
\end{enumerate}
\end{theorem}

\begin{proof}
By cocycle invariance of \(\nu_\omega\) and shift invariance of \(\PP\), for each \(h\ge 0\) the skew-product map \((\omega,\phi)\mapsto(\theta_h\omega,\varphi(h,\omega)\phi)\) preserves \(\mathbf{Q}\), and by \eqref{eq:stationary-shift-covariance} the pair \((\Phi,\Psi_0)\) evolves as \((\varphi(h,\omega)\phi,Z(h,\omega))\), establishing stationarity. By \eqref{eq:gibbs-disintegration}, the marginal law of \(\Phi\) under \(\mathbf{Q}\) is \(\int_\Omega\nu_\omega\,\PP(\dd\omega)=\nu\), while \(\Psi_0(\omega,\phi)=Z(0,\omega)\) depends only on \(\omega\) and therefore has law \(\operatorname{Law}_{\PP}(Z(0))=\mu\). By Theorem~\ref{thm:sample-measures}\textup{(ii)}, the event \(E_*:=\{(\omega,\phi)\in\widetilde{\Omega} : \omega\in\Omega_*,\,\phi\in\cA(\omega)\}\) satisfies \(\mathbf{Q}(E_*)=1\). For every \((\omega,\phi)\in E_*\), Theorem~\ref{thm:translated-regularity} implies that \(Y_*(\omega,\phi)=\phi-Z(0,\omega)\) lies in \(\cA(\omega)-Z(0,\omega)\subset\bigcap_{\gamma\in(0,2)}\cC^\gamma_0(\T^2)\) and satisfies \(\|Y_*(\omega,\phi)\|_{\cC^\gamma}\le R_\gamma(\omega)\). Taking \(\gamma=3/2\in(1,2)\) yields \(Y_*\in\cC^{3/2}_0(\T^2)\hookrightarrow C^1(\T^2)\cap H^1_0(\T^2)\), proving~\textup{(i)}.

To prove~\textup{(ii)}, fix \(\kappa\in(0,1/4)\) and let \((\varepsilon_N)_{N\ge 1}\) be the fixed deterministic sequence from Lemma~\ref{lem:stationary-wick}. Because \(H_m(\rho_{\varepsilon_N}*\phi;c_{\varepsilon_N})\to{:}\phi^m{:}\) in \(L^{2p}(\mu;\cC^{-\kappa})\) and \(\dd\nu/\dd\mu=\mathcal{Z}^{-1}e^{-V}\in L^2(\mu)\) by Proposition~\ref{prop:gibbs-invariance}, Cauchy--Schwarz implies \(H_m(\rho_{\varepsilon_N}*\Phi;c_{\varepsilon_N})\to{:}\Phi^m{:}\) in \(L^p(\mathbf{Q};\cC^{-\kappa})\) for \(m\in\{2,3\}\) and every \(p\in[1,\infty)\). On the other hand, for every \((\omega,\phi)\in E_*\), writing \(\rho_{\varepsilon_N}*\Phi=\rho_{\varepsilon_N}*Y_*+Z_{\varepsilon_N}(0,\omega)\) and applying the Hermite binomial formula with common variance \(c_{\varepsilon_N}\) gives
\[
  H_m(\rho_{\varepsilon_N}*\Phi;c_{\varepsilon_N})
  = \sum_{j=0}^m \binom{m}{j}(\rho_{\varepsilon_N}*Y_*)^{m-j}\,{:}Z_{\varepsilon_N}^j{:}(0,\omega),
  \qquad m\in\{2,3\}.
\]
Since \(Y_*(\omega,\phi)\in\cC^1_0(\T^2)\), standard mollifier estimates give \(\rho_{\varepsilon_N}*Y_*\to Y_*\) in \(\cC^{1/2}_0(\T^2)\) as \(N\to\infty\), while \({:}Z_{\varepsilon_N}^j{:}(0,\omega)\to{:}Z^j{:}(0,\omega)\) in \(\cC^{-\kappa}(\T^2)\) by construction of \(\Omega_*\). Because \(\frac{1}{2}-\kappa>0\), the Besov product bound \eqref{eq:multiplication} passes each term on the right-hand side to the limit in \(\cC^{-\kappa}(\T^2)\) pointwise on \(E_*\). Identifying the \(L^p(\mathbf{Q};\cC^{-\kappa})\) limit with this \(\mathbf{Q}\)-almost sure pointwise limit yields \eqref{eq:coupling-wick-binomial}.
\end{proof}

\begin{remark}[Significance of the \(\cC^{2-}\) coupling]
Whereas mutual absolute continuity \(\nu\sim\mu\) only reflects qualitative equivalence with the Gaussian free field (whose Cameron--Martin space \(H^1_0(\T^2)\) fails to embed into \(C(\T^2)\)), Theorem~\ref{thm:gff-coupling} shows that the \(\Phi^4_2\) interaction shifts the free field by a \(\cC^{2-}_0(\T^2)\) remainder lying in the compact translated fiber \(\cA(\omega)-Z(0,\omega)\), providing an autonomous dynamical counterpart to variational couplings with the Gaussian free field \cite{BG20}.
\end{remark}

\begin{remark}[Singleton attractor and synchronization]\label{rem:sync-open}
For non-conservative second-order \(\Phi^4_2/\Phi^4_3\) dynamics (Model~A), Gess and Tsatsoulis \cite[Theorem~1.1 and Corollary~1.2]{GT20} used the order-preserving comparison principle to prove uniform synchronization by noise and obtain a singleton weak attractor. For fourth-order conservative Model~B, no comparison principle holds, and whether \(\cA(\omega)\) reduces to a singleton, especially in the non-convex (double-well) regime, remains an open problem (cf.\ \cite{CF98,Cra02}). If it does, Theorem~\ref{thm:sample-measures}\textup{(ii)} implies that \(\nu_\omega\) is a Dirac mass almost surely.
\end{remark}

\appendix
\section{Proof of Proposition~\ref{prop:gibbs-invariance}}\label{app:gibbs-proof}

In this appendix we give a self-contained spectral Galerkin proof of Proposition~\ref{prop:gibbs-invariance} for general \(a,b\in\R\) and \(\lambda\in H^1(\T^2)\).

Under the mean-zero Gaussian free field \(\mu=\mathcal{N}(0,(-\Delta)^{-1})\), the coordinate projections \(\langle\phi,e_{k,\sigma}\rangle\) (\(k\in\Z^2_+\), \(\sigma\in\{+,-\}\)) are independent centered Gaussian variables of variance \(|k|^{-2}\). For the sharp spectral projection \(P_N\phi\) onto \(H_N\) with spatial variance
\[
  c_{[N]} := \E_\mu\bigl[(P_N\phi)(x)^2\bigr]
  = \frac{1}{(2\pi)^2}\sum_{0<|k|\le N}\frac{1}{|k|^2},
\]
independence of the low and high Fourier modes implies---by conditioning the mollified Hermite generating function on \(P_N\phi\) and letting \(\varepsilon\downarrow 0\)---that \(H_m(P_N\phi;c_{[N]})=\E_\mu[{:}\phi^m{:}\mid P_N\phi]\), which therefore converges to \({:}\phi^m{:}\) in \(L^p(\mu;\cC^{-\kappa}(\T^2))\) as \(N\to\infty\) for every \(m\in\N\), \(p\in[1,\infty)\), and \(\kappa>0\) by Banach-valued martingale convergence (since the Fourier coordinates generate \(\sigma(\phi)\)). Likewise, for any \(T,\kappa>0\), conditioning the mollified stationary Wick powers on the increasing \(\sigma\)-fields \(\cF^{(N)}:=\sigma(\beta_{k,\sigma}(s):0<|k|\le N,\,\sigma\in\{+,-\},\,s\in\R)\) and using the \(L^2\) convergence from the proof of Lemma~\ref{lem:stationary-wick} yields, for \(m=1,2,3\),
\[
  H_m(P_N Z;c_{[N]})
  = \E\bigl[{:}Z^m{:} \bigm| \cF^{(N)}\bigr]
  \longrightarrow {:}Z^m{:}
  \qquad \text{in } L^2\bigl(\Omega;C([0,T];\cC^{-\kappa})\bigr)
  \quad \text{as } N\to\infty,
\]
by martingale convergence in the separable path space \(C([0,T];\cC^{-\kappa})\), since \(\bigvee_{N\ge 1}\cF^{(N)}=\cF\).

\begin{proof}[Proof of Proposition~\ref{prop:gibbs-invariance}]
\emph{Step 1.} We first establish uniform exponential integrability of the spectrally truncated potentials and total-variation convergence \(\widetilde{\nu}_N\to\nu\). For each \(N\in\N\), define the truncated potential on \(H_N\) by
\[
  V_N(\phi) := \int_{\T^2}\Bigl(\frac{1}{4}H_4(\phi;c_{[N]}) - \frac{a}{3}H_3(\phi;c_{[N]}) - \frac{b}{2}H_2(\phi;c_{[N]}) + (P_N\lambda)\phi\Bigr)\dd x,
  \qquad \phi\in H_N,
\]
and write \(V_{N,0}(\phi):=V_N(\phi)-\langle P_N\lambda,\phi\rangle\). Since \(H_m(P_N\phi;c_{[N]})\to{:}\phi^m{:}\) in \(L^2(\mu;\cC^{-\kappa})\) and \(\lambda\in H^1(\T^2)\), pairing with \(1\in C^\infty(\T^2)\) gives \(V_N(P_N\phi)\to V(\phi)\) in \(L^2(\mu)\) as \(N\to\infty\).
Following Nelson's hypercontractivity argument \cite[Chapter~V]{Sim74}, we next prove uniform exponential integrability of \(-V_{N,0}(P_N\phi)\). Let \(Q_N(x):=(2\pi)^{-2}\sum_{0<|k|\le N}|k|^{-2}e^{\mathrm{i}k\cdot x}\) be the covariance kernel of \(P_N\phi\). For \(N\ge M\ge 1\), Parseval's identity gives \(\|Q_N-Q_M\|_{L^2}^2\le C\sum_{|k|>M}|k|^{-4}\le C M^{-2}\), and Hausdorff--Young gives \(\sup_N\|Q_N\|_{L^6}<\infty\) since \(\sum_{k\neq 0}|k|^{-12/5}<\infty\). The cross-covariance of \(P_N\phi\) and \(P_M\phi\) is \(Q_M\). Thus for \(m=2,3,4\) the Hermite covariance identity gives
\[
 \E_\mu\left|\int_{\T^2}
       \bigl(H_m(P_N\phi;c_{[N]})-H_m(P_M\phi;c_{[M]})\bigr)\dd x\right|^2 = m!|\T^2|\int_{\T^2}(Q_N^m-Q_M^m)\dd x \le C_m M^{-1},
\]
where the last bound follows by factoring out \(Q_N-Q_M\) and applying H\"older's inequality to the remaining \(m-1\le 3\) factors. Each integrated difference belongs to the \(m\)-th Wiener chaos, so Gaussian hypercontractivity bounds its \(L^q(\mu)\) norm by \((q-1)^{m/2}\) times its \(L^2(\mu)\) norm for \(q\ge 2\). Summing the three terms in \(V_{N,0}\) yields
\[
  \bigl\|V_{N,0}(P_N\phi)-V_{M,0}(P_M\phi)\bigr\|_{L^q(\mu)}
  \le C_{a,b}q^2 M^{-1/2}, \qquad q\ge 2,\quad N\ge M.
\]
Here \(C_{a,b}\) depends only on \(a,b\) and \(\T^2\). Expanding the Hermite polynomials and absorbing the lower powers into the positive quartic term by Young's inequality gives \(V_{N,0}(P_N\phi)\ge -C_{a,b}(1+c_{[N]}^2)\ge -C_{a,b}(1+\log(2+N))^2\). Choose \(n_0=n_0(a,b)\ge 2\) so that for every integer \(n\ge n_0\), taking \(M=n^4\) satisfies \(C_{a,b}(1+\log(2+M))^2\le n/2\). Then \(V_{N,0}(P_N\phi)\ge -n/2\) for every \(N\le M\). For \(N>M\), the event \(\{V_{N,0}(P_N\phi)<-n\}\) forces \(|V_{N,0}(P_N\phi)-V_{M,0}(P_M\phi)|>n/2\). Taking \(q=n\) in the preceding estimate gives \(q^2 M^{-1/2}=1\), so Markov's inequality yields
\[
  \sup_{N\ge 1}\mu\bigl(V_{N,0}(P_N\phi)<-n\bigr)
  \le (2C_{a,b}/n)^n, \qquad n\ge n_0.
\]
For each fixed \(p\ge 1\), this bound is summable in \(n\) after multiplication by \(e^{2p(n+1)}\). Summing over the unit intervals of the negative tail gives Nelson's estimate
\[
  \sup_{N\ge 1}\E_\mu\bigl[e^{-2p V_{N,0}(P_N\phi)}\bigr]
  < \infty \qquad \text{for every } p\in[1,\infty).
\]
Meanwhile, under \(\mu=\mathcal{N}(0,(-\Delta)^{-1})\), the linear functional \(\langle P_N\lambda,P_N\phi\rangle=\langle P_N\lambda,\phi\rangle\) is centered Gaussian with variance \(\|P_N\lambda\|_{H^{-1}}^2\le\|\lambda\|_{L^2}^2\), so
\[
  \E_\mu\bigl[e^{-2p\langle P_N\lambda,P_N\phi\rangle}\bigr]
  = \exp\bigl(2p^2\|P_N\lambda\|_{H^{-1}}^2\bigr)
  \le \exp\bigl(2p^2\|\lambda\|_{L^2}^2\bigr).
\]
Cauchy--Schwarz in \(\mu\) therefore yields
\[
  \sup_{N\ge 1}\E_\mu\bigl[e^{-p V_N(P_N\phi)}\bigr] < \infty
  \qquad \text{for every } p\in[1,\infty).
\]
Consequently, \((e^{-p V_N(P_N\phi)})_{N\ge 1}\) is uniformly integrable in \(L^1(\mu)\) for every \(p\in[1,\infty)\), which implies \(e^{-V}\in\bigcap_{p<\infty}L^p(\mu)\) and \(e^{-V_N(P_N\phi)}\to e^{-V(\phi)}\) strongly in \(L^1(\mu)\) as \(N\to\infty\). In particular, \(\widetilde{\mathcal{Z}}_N:=\E_\mu[e^{-V_N(P_N\phi)}]\to\mathcal{Z}>0\), and the probability measures \(\widetilde{\nu}_N(\dd\phi):=\widetilde{\mathcal{Z}}_N^{-1}e^{-V_N(P_N\phi)}\,\mu(\dd\phi)\) converge in total variation to \(\nu\).

\emph{Step 2.} We next construct reversible finite-dimensional spectral Galerkin approximations on \(H_N\). Identify \(H_N\) with \(\R^{2M_N}\) (\(M_N=\#\{k\in\Z^2_+ : |k|\le N\}\)) via the \(L^2\)-orthonormal basis \(\{e_{k,\sigma}\}\), and consider on \(H_N\) the finite-dimensional SDE
\begin{equation}\label{eq:galerkin-langevin}
  \dd\phi_N
  = \left[-\frac{1}{2}\Delta^2\phi_N + \frac{1}{2}\Delta P_N\Bigl(H_3(\phi_N;c_{[N]}) - a H_2(\phi_N;c_{[N]}) - b\phi_N + \lambda\Bigr)\right]\dd t
    + P_N\operatorname{div}\dd W_t.
\end{equation}
Define the finite-dimensional free energy \(\mathcal{E}_N(\phi):=\frac{1}{2}\|\nabla\phi\|_{L^2}^2+V_N(\phi)\) for \(\phi=\sum_{|k|\le N,\sigma}\phi_{k,\sigma}e_{k,\sigma}\in H_N\). Because \(\frac{\dd}{\dd s}H_m(s;c_{[N]})=m H_{m-1}(s;c_{[N]})\) and \(P_N\) is the orthogonal \(L^2\) projection onto \(H_N\), the \(L^2\)-gradient of \(\mathcal{E}_N\) on \(H_N\) is given identically by
\[
  \nabla_{L^2}\mathcal{E}_N(\phi)
  = -\Delta\phi + P_N\Bigl(H_3(\phi;c_{[N]}) - a H_2(\phi;c_{[N]}) - b\phi + \lambda\Bigr).
\]
Furthermore, for each basis element \(e_{k,\sigma}\), we have \(-\Delta e_{k,\sigma}=|k|^2 e_{k,\sigma}\) and \(\E[\langle P_N\operatorname{div}W_t,e_{k,\sigma}\rangle^2]=t\|\nabla e_{k,\sigma}\|_{L^2}^2=t|k|^2\). In coordinates \((\phi_{k,\sigma})\in\R^{2M_N}\), equation \eqref{eq:galerkin-langevin} thus takes the reversible overdamped Langevin form
\[
  \dd\phi_{k,\sigma} = -\frac{1}{2}|k|^2\frac{\partial\mathcal{E}_N}{\partial\phi_{k,\sigma}}(\phi)\dd t + |k|\dd B_{k,\sigma}(t),
\]
where \((B_{k,\sigma})\) are independent standard one-dimensional Brownian motions. Setting \(\widetilde{Y}_N(t):=\phi_N(t)-P_N Z(t)\) and \(\uZ_{[N]}:=(P_N Z,H_2(P_N Z;c_{[N]}),H_3(P_N Z;c_{[N]}))\), the Hermite binomial identity shows that \(\widetilde{Y}_N\) solves the Galerkin ODE \eqref{eq:galerkin-ode} with \(\uZ_{(N)}\) replaced by \(\uZ_{[N]}\), which is non-explosive on \([0,\infty)\) by Proposition~\ref{prop:Hminus1-energy}. On \(H_N\), the pushforward Gaussian measure \(\mu_N:=(P_N)_*\mu\) has density proportional to \(e^{-\frac{1}{2}\|\nabla\phi\|_{L^2}^2}\dd\phi\), so the finite-dimensional Gibbs measure \(\nu_N(\dd\phi):=\widetilde{\mathcal{Z}}_N^{-1}e^{-V_N(\phi)}\,\mu_N(\dd\phi)=(P_N)_*\widetilde{\nu}_N(\dd\phi)\) has density proportional to \(e^{-\mathcal{E}_N(\phi)}\dd\phi\). Because the generator \(\mathcal{L}_N F = \frac{1}{2}e^{\mathcal{E}_N}\sum_{k,\sigma}|k|^2\partial_{k,\sigma}(e^{-\mathcal{E}_N}\partial_{k,\sigma}F)\) is manifestly symmetric in \(L^2(H_N,\nu_N)\), standard finite-dimensional diffusion theory implies that for every \(t\ge 0\) and \(F,G\in C_b(H_N)\),
\begin{equation}\label{eq:finite-dim-symmetry}
  \int_{H^{-1}_0} G(P_N\phi)\,\E\bigl[F\bigl(\phi_N(t;\cdot,P_N\phi)\bigr)\bigr]\,\widetilde{\nu}_N(\dd\phi)
  = \int_{H^{-1}_0} F(P_N\phi)\,\E\bigl[G\bigl(\phi_N(t;\cdot,P_N\phi)\bigr)\bigr]\,\widetilde{\nu}_N(\dd\phi).
\end{equation}

\emph{Step 3.} Finally, we pass \eqref{eq:finite-dim-symmetry} to the infinite-dimensional limit. Since \(t=0\) is trivial, fix \(t>0\) and \(\kappa\in(0,1/8)\). By the conditional expectation argument for the stationary Wick powers above, \(\uZ_{[N]}\to\uZ\) in \(L^2(\Omega;C([0,t];\cC^{-\kappa}))^3\), so we may extract a deterministic subsequence \(N_j\to\infty\) along which \(\uZ_{[N_j]}(\cdot,\omega)\to\uZ(\cdot,\omega)\) in \(C([0,t];\cC^{-\kappa})^3\) for \(\PP\)-almost every \(\omega\in\Omega_*\). For every such \(\omega\) and every \(\phi\in H^{-1}_0(\T^2)\), we have \(P_{N_j}\phi-P_{N_j}Z(0,\omega)\to\phi-Z(0,\omega)\) strongly in \(H^{-1}_0(\T^2)\); hence Steps~1--3 of the proof of Theorem~\ref{thm:cocycle} (compactness together with uniqueness of the limit energy solution \(Y\)) imply that \(\widetilde{Y}_{N_j}(t;\omega,P_{N_j}\phi)\rightharpoonup Y(t;\omega,\phi)\) weakly in \(H^{-1}_0(\T^2)\), and thus \(\phi_{N_j}(t;\omega,P_{N_j}\phi)\rightharpoonup\varphi(t,\omega)\phi\) weakly in \(H^{-1}_0(\T^2)\). Let \(f,g\) be smooth bounded cylinder functions on \(H^{-1}_0(\T^2)\) of the form \(\psi(\langle\cdot,h_1\rangle,\dots,\langle\cdot,h_m\rangle)\) with \(\psi\in C^\infty_b(\R^m)\) and \(h_i\in C^\infty_0(\T^2)\). Because \(f\) and \(g\) are weakly continuous on \(H^{-1}_0(\T^2)\), bounded convergence in \(\omega\) gives \(\E[f(\phi_{N_j}(t;\cdot,P_{N_j}\phi))]\to\cP_t f(\phi)\) and \(g(P_{N_j}\phi)\to g(\phi)\) pointwise for every \(\phi\in H^{-1}_0(\T^2)\). Combining bounded pointwise convergence with total-variation convergence \(\widetilde{\nu}_{N_j}\to\nu\) passes \eqref{eq:finite-dim-symmetry} to the limit \(j\to\infty\), establishing the first identity in \eqref{eq:gibbs-reversibility} for all smooth cylinder functions \(f,g\). A monotone class argument extends symmetry to all \(f,g\in B_b(H^{-1}_0(\T^2))\), and setting \(g\equiv 1\) yields invariance.
\end{proof}

\section*{Acknowledgments}

\begingroup
\setlength{\emergencystretch}{3em}
The work of Qi Zhang is partially supported by a start-up grant from BIMSA.
Shuyuan Fan was partly supported by the Guangdong Provincial Key Laboratory of Mathematical and Neural Dynamical Systems (No.\ 2024B1212010004), the Dongguan Key Laboratory for Data Science and Intelligent Medicine, the Innovation Team Project for Higher Education Institutions in Guangdong Province, ``Cross-disciplinary Research Team on Data Science and Intelligent Medicine'' (No.\ 2023KCXTD054), the NSFC International Collaboration Fund for Creative Research Teams (Grant No.\ W2541005), and the Natural Science Foundation of Guangdong Province (No.\ 2025A1515011188).
\par\endgroup

\end{document}